\documentclass[11pt,reqno]{amsart}
\usepackage[T1]{fontenc}
\usepackage{lmodern}
\usepackage{amsmath,amssymb,mathtools,booktabs,array}
\usepackage[margin=1.08in]{geometry}
\usepackage[expansion=false]{microtype}
\usepackage{xcolor}
\usepackage[colorlinks=true,linkcolor=blue!45!black,citecolor=blue!45!black,urlcolor=blue!45!black]{hyperref}

\newtheorem{theorem}{Theorem}
\newtheorem{problem}{Problem}
\newtheorem{proposition}{Proposition}[section]
\newtheorem{lemma}{Lemma}[section]
\newtheorem{corollary}{Corollary}[section]

\theoremstyle{definition}

\theoremstyle{remark}
\newtheorem{remark}{Remark}[section]
\newcommand{\R}{\mathbb R}

\DeclareMathOperator{\EulerBeta}{B}

\numberwithin{equation}{section}
\allowdisplaybreaks[2]
\title[Stability of fractional Lawson cones]{Stability and exponent transitions for nonlocal Lawson cones}


\author[C. Gui]{Changfeng Gui}
\address{Department of Mathematics, University of Macau, Taipa,
	Macau SAR 519000, China.}
\email{changfenggui@um.edu.mo}

\author[Z. Qian]{Zhenye Qian}
\address{Department of Mathematics, The Chinese University of Hong Kong, Shatin, New Territories,
	Hong Kong.}
\email{zyqian@math.cuhk.edu.hk}

\author[J. Wei]{Juncheng Wei}
\address{Department of Mathematics, The Chinese University of Hong Kong, Shatin, New Territories,
	Hong Kong.}
\email{wei@math.cuhk.edu.hk}

\author[M. Zhao]{Mingfeng Zhao}
\address{School of Mathematics, Southwestern University of Finance
	and Economics, Chengdu 611130, China.}
\email{mingfengzhao@swufe.edu.cn}

\begin{document}
	\begin{abstract}
		The classical minimal Lawson cones $C_{m,n}$ in $\mathbb R^N$, where $N=m+n$, have been widely studied and are known to be stable for $m+n\geq 8$. In the seminal work of D\'avila, del Pino, and Wei \cite{DDW}, a stable nonlocal Lawson cone was constructed in the surprising dimension $\mathbb R^7$. In this paper, we classify the stability and instability of $s$-minimal Lawson cones in all dimensions, thereby also resolving a threshold conjecture proposed in \cite{DDW}. More precisely, we show that, on the one hand, all Lawson cones are \textit{unstable} for $3\leq N\leq 6$ and strictly \textit{stable} for $N\geq 8$; on the other hand, there are two types of unique stability \textit{thresholds}, denoted by $s_2$ and $\sigma_{m,n}$, in dimensions $N=2$ and $N=7$, respectively. Indeed, in $\mathbb R^2$, the cone is unstable for $s<s_2$, while in $\mathbb R^7$, all types of Lawson cones are stable for $s\leq \sigma_{m,n}$. Our proofs are based on a new analytic formula for the sharp Hardy gap, which provides a quantitative characterization of the stability of $s$-minimal Lawson cones.
	\end{abstract}
	\maketitle

	\tableofcontents

	\section{Introduction}\label{sec:1}

	\subsection{History and main results}
	\paragraph{\textbf{Classical minimal cones.}}
	Minimal cones play a fundamental role in the regularity theory of minimal surfaces and the Bernstein problem. The classical works of Fleming \cite{Fleming1962}, De Giorgi \cite{DeGiorgi1965}, Almgren \cite{Almgren1966}, and Simons \cite{Simons1968} established the dimensional thresholds: area-minimizing boundaries are smooth in ambient dimensions up to $7$, while entire minimal graphs are affine in ambient dimensions up to $8$. Bombieri, De Giorgi, and Giusti proved that both bounds are sharp \cite{BDGG1969}, by establishing the area-minimizing property of the Simons cone in $\R^8$ and constructing a nonaffine entire minimal graph in $\R^9$. Another important family is given by the Lawson cones, whose links are products of spheres. For positive integers $m,n$ with $N=m+n$, we consider
	\begin{equation}\label{eqn:1-1}
		C_{m,n}(\alpha)=\{(y,z)\in\R^m\times\R^n:
		|z|=\alpha|y|\},\qquad \alpha>0.
	\end{equation}
	Their minimality and area-minimizing properties have been extensively studied by Lawson \cite{Lawson1972}, Sim\~oes \cite{Simoes1973}, Hardt-Simon \cite{HS1985}, and Lawlor \cite{Lawlor1991}; see also \cite{Davini2004,Zhang2016,ES2023}. More recently, Mazet \cite{Mazet2017} classified smooth minimal hypersurfaces asymptotic to Simons cones, while Agudelo and Rizzi \cite{AgudeloRizzi2025,AgudeloRizzi2026} studied the Morse index, Jacobi fields, and nondegeneracy of minimal hypersurfaces with Lawson-type conical ends.
	\vspace{0.8em}
	
	\paragraph{\textbf{Nonlocal minimal surfaces and cones.}}
	The nonlocal counterpart of the classical theory was initiated by Caffarelli, Roquejoffre, and Savin \cite{CRS2010}. The connection with classical minimal surfaces as $s\nearrow1$ was established through $\Gamma$-convergence by Ambrosio, De Philippis, and Martinazzi \cite{ADPM2011}, together with uniform regularity estimates by Caffarelli and Valdinoci \cite{CV2011,CV2013}. Further developments concerning fractional mean curvature, asymptotic expansions, and the limit $s\searrow0$ can be found in \cite{AbatangeloValdinoci2014,Cozzi2015Curvature,CesaroniNovaga2020,DFiPV2013,DeLucaNovagaPonsiglione2021,CaselliGennaioli2026}. As in the classical setting, the classification of nonlocal minimal cones is closely related to regularity and Bernstein-type problems. Savin and Valdinoci \cite{SV2013} proved that minimizing cones in $\R^2$ are flat, and Caffarelli and Valdinoci \cite{CV2013} extended this result to dimensions $N\leq7$ for $s$ sufficiently close to $1$. Related regularity and Bernstein results were obtained by Barrios, Figalli, and Valdinoci \cite{BFV2014}, Figalli and Valdinoci \cite{FV2017}, Farina and Valdinoci \cite{FarinaValdinoci2019}, Cabr\'e and Cozzi \cite{CabreCozzi2019}, and Cozzi, Farina, and Lombardini \cite{CozziFarinaLombardini2021}. Most recently, del Pino and Wei \cite{DPW2026,DPW2026b} proved the minimality for the nonlocal Simons cone in $\R^8$ and constructed smooth nonaffine entire graphs in $\R^9$ with zero fractional mean curvature for all $0<s<1$. Beyond cone classification, the theory has developed in several directions, including almost minimizers and the fractional Plateau and Dirichlet problems \cite{Lombardini2018,CaputoGuillen2010,DipierroValdinociVilla2026,DSVV2026Almost,DSVMaximum2025,DFRV2026,CozziLombardini2021,Kim2026Removable,BorthagarayLiNochetto2019,BorthagarayLiNochetto2022}, boundary regularity and stickiness \cite{DSVBoundary2017,DSVSticky2020,BLV2019,DSVTrace2026}, calibrations and fractional isoperimetric inequalities \cite{Cabre2020Calibration,Pagliari2020Calibration,FuscoMillotMorini2011,FigalliEtAl2015,CintiMerlinoRuffini2026,CabreCozziCsato2023,CsatoRoy2026}, as well as capillarity, constant nonlocal mean curvature, and geometric flows \cite{MVCapillarity2017,DMVCapillaryCones2022,DDVAnisoCapillarity2024,CFSW2018,CFMN2018,DDDV2016,CFWDelaunay2018,Imbert2009,CS2010,CMP2015,JulinLaManna2020,Cameron2026,Kline2025}.
	\vspace{0.8em}
	
	\paragraph{\textbf{Nonlocal stability, phase transitions, and Lawson cones.}}
	The study of stable nonlocal minimal surfaces has developed substantially in recent years. Cinti, Serra, and Valdinoci \cite{CSV2019} established fundamental stability estimates, while Cabr\'e, Cinti, and Serra \cite{CCS2020} obtained flatness results for stable cones in $\R^3$. Further developments include curvature estimates, nonlocal analogues of Simons' identity, and approximation of stable classical minimal hypersurfaces by nonlocal ones \cite{CDSV2026,DTVSimons2025,SerraSurvey2024,DGDSV2026}. This theory is also closely connected to fractional Allen-Cahn equations. Through the extension formulation of Caffarelli and Silvestre \cite{CaffarelliSilvestre2007}, Savin and Valdinoci \cite{SavinValdinociDensity2011,SV2012} established density estimates and $\Gamma$-convergence results linking fractional Allen-Cahn energies to nonlocal and classical perimeters. Subsequent blow-down and stratification results were obtained by Millot, Sire, and Wang \cite{MillotSireWang2019}, Cabr\'e, Cinti, and Serra \cite{CCS2025}, and Wang, Wei, and Wu \cite{WangWeiWuStratification}. Other important developments concern min-max constructions \cite{CaselliFloritSimonSerra2026,FloritSimonWeyl}, symmetry and rigidity of entire solutions \cite{CabreSireLayers2015,CabreCintiEnergy2014,SireValdinociSymmetry2009,FigalliSerra2020,SavinRigidity2018,SavinRigidityII,DipierroSerraValdinociRigidity2016,DipierroSerraValdinociFlatness2020}, and saddle-shaped solutions of the fractional Allen-Cahn equation \cite{CintiSaddle2013,CintiSaddle2018,FelipeNavarroSanzPerela2020I,FelipeNavarroSanzPerela2021II}. In particular, Felipe-Navarro and Sanz-Perela \cite{FNSP} established the stability of nonlocal Simons cones in even dimensions $N\geq14$ for every $0<s<1$.
	
	For the nonlocal Lawson cones in \eqref{eqn:1-1}, D\'avila, del Pino, and Wei \cite{DDW} proved that, for every $m,n\geq1$ and $0<s<1$, there exists a unique aperture $\alpha_{m,n}(s)$ for which the cone is stationary. They also established a sharp stability criterion in terms of a Hardy constant and a curvature constant. A particularly surprising discovery was that the nonlocal Lawson cones in $\R^7$ are stable for sufficiently small $s>0$, in contrast with the classical dimensional threshold. On the other hand, Caselli \cite{Caselli} proved flatness of stable nontrivial stationary cones in $\R^2$ for small $s$, while Tsiamis \cite{Tsiamis2026} obtained related flatness results in $\R^3$. For $s$ sufficiently close to $1$, Dipierro, Serra, Tsiamis, and Valdinoci \cite{DSTV2026} established flatness of stable cones in dimensions $3\leq N\leq7$ and a corresponding Bernstein theorem. Concerning area minimality, Novaga and Paolini \cite{NP2026} proved that the Simons cone in $\R^8$ minimizes the fractional perimeter for $s$ close to $1$, whereas Palatucci \cite{Palatucci2026} established the minimizing property of the $(4,3)$ Lawson cone in $\R^7$ for sufficiently small $s$.\\

	Despite these developments, a complete understanding of the stability of nonlocal Lawson cones throughout the entire range $0<s<1$ has remained open. In dimension two, Caselli \cite{Caselli} proved that stable nontrivial stationary cones are necessarily flat for $s$ sufficiently close to $0$. On the other hand, in dimension seven, D\'avila, del Pino, and Wei \cite[Remark~11.2]{DDW} conjectured that the $(4,3)$ Lawson cone undergoes a \textit{unique} stability transition as $s$ varies. These results lead to the following two questions.
	
	\begin{problem}
		For each pair $(m,n)$, does the corresponding stationary Lawson cone undergo a unique stability transition as $s$ varies?
	\end{problem}
	
	\begin{problem}
		What is the complete stability classification of stationary Lawson cones in terms of $N$ and $s$, and in which dimensions do stability transitions occur?
	\end{problem}
	
	In this paper, we resolve both two problems and obtain a complete classification of stability and instability for $s$-minimal Lawson cones in all dimensions.
	
	\begin{theorem}\label{thm:1-1}
		Let $m,n\geq1$, $N=m+n$, and $0<s<1$. Let
		$\Sigma_s=C_{m,n}(\alpha_{m,n}(s))$ be the unique $s$-minimal Lawson
		cone.
		\begin{enumerate}
			\item If $N=2$, then $\Sigma_s=C_{1,1}(1)$. There is a unique
			$s_2$ such that $\Sigma_s$ is unstable for $s<s_2$ and stable
			for $s\geq s_2$.
			\item If $3\leq N\leq6$, every $s$-minimal Lawson cone $\Sigma_s$ is unstable.
			\item If $N=7$, for each
			$(m,n)=(4,3),(5,2),(6,1)$, there is a unique $\sigma_{m,n}\in(0,7-2\sqrt{10})$ such that $\Sigma_s$ is stable for $0<s\leq\sigma_{m,n}$ and unstable for $s>\sigma_{m,n}$.
			\item If $N\geq8$, every $s$-minimal Lawson cone $\Sigma_s$ is strictly stable.
		\end{enumerate}
	\end{theorem}

	\begin{remark}
		\begin{enumerate}
			\item Recall that, in the previous work of Caselli \cite{Caselli}, the cones are shown to be unstable for $s\sim 0$ and stable for $s\sim 1$, while the intermediate regime remains open. On the other hand, since the $s$-minimal cones in $\mathbb R^2$ are particularly simple, namely, the crossing $C_{1,1}(1)$, our result completely describes all two-dimensional $s$-minimal cones. Moreover, one can numerically verify, using our analytic formula \eqref{eqn:5-1}, that the unique zero lies in $0.9167<s_2<0.9168$.
			
			\item It is interesting to observe that all $C_{m,n}$ are \textit{strictly} stable for $N\geq 8$ and $0<s<1$. Inspired by this, it is still natural to ask whether a critical stable example exists even in the nonlocal setting for $N\geq 8$, whereas in $N=7$, there is indeed a critical example at $s=\sigma_{m,n}$. More surprisingly, in our forthcoming works, we will show that these critical cones are actually area minimizing.
		\end{enumerate}
	\end{remark}

	\subsection{Strategy of proof}
	Here, we present the strategy of the proof. Motivated by the sharp Hardy stability criterion established by D\'avila, del Pino, and Wei \cite{DDW} (see Proposition~\ref{prop:2-1}), we develop a new \textit{analytic} criterion
	\[
	\Theta(s,\lambda)=-1+\sum_{k=1}^\infty a_kM_{2k}(\lambda)(R_k-1),
	\]
	by combining the radial inversion trick in \cite{DDW} with the theory of special functions. This criterion separates the problem into an analytic part, namely $a_k(R_k-1)$, which depends only on $N,s$, and a geometric part, namely $M_{2k}=\mathcal{I}_{m,n}[Z^{2k}]$, which depends on $m,n,\lambda$; see Remark~\ref{rmk:2-1}. This separation allows us to investigate stability through more precise and quantitative estimates. Indeed, at the beginning, we establish asymptotic estimates for the analytic part, while postponing more precise estimates for the geometric part until we consider the different cases. We divide the proof into three parts.
	
	First, we show the \textit{instability} for $3\le N\le 6$, equivalently, $\Theta<0$. To this end, we use convexity and comparisons of spherical densities to establish an upper bound for the spherical moments $M_{2k}$, which leads to the negativity of $\Theta$. However, the nearly critical case $N=6$ requires additional estimates. We therefore divide the range $0<s<1$ into three intervals and quantitatively estimate the first term in the series when $s$ is close to $0$.
	
	In the second part, we prove the positivity of $\Theta$ for $N\ge 8$. Unlike in the first case, we use the Sidelnikov-Welch inequality to establish a lower bound for $M_{2k}$, and combine it with several techniques from the theory of special functions to deduce the result for $N\ge 9$. However, similarly, the case $N=8$ requires additional work, where we derive precise estimates for all possible types of $(m,n)$.
	
	Finally, the remaining cases are those in which $\Theta$ changes sign. For the simpler case $N=2$, we derive an explicit formula for $\Theta$, taking advantage of the simple geometry of two-dimensional cones, and establish its monotonicity. The case $N=7$, however, is more involved. For each pair $(m,n)$, we introduce a suitable positive normalization
	\[
	g(s):=W_{m,n}(s,\lambda(s))
	=\mathfrak c_{m,n}(s)\Delta(s),
	\quad \mathfrak c_{m,n}(s)>0,
	\]
	with $g(0)>0$ as established in \cite{DDW}. We prove that $g$ is strictly \textit{decreasing} on $(0,s_*)$, where $s_*=7-2\sqrt{10}$, and that $g(s)<0$ for $s_*\leq s<1$. The key idea is to study the derivative along the stationary branch $b=\lambda(s)$. More precisely,
	\[
	\begin{aligned}
		g'(s)
		&=W_s(s,\lambda(s))+W_b(s,\lambda(s))\lambda'(s)\\
		&=W_s(s,\lambda(s))
		-W_b(s,\lambda(s))\frac{G_s(s,\lambda(s))}
		{G_b(s,\lambda(s))}.
	\end{aligned}
	\]
	We prove $G_s>0$ and $\Phi_b>0$ through a Bessel function comparison argument. On the other hand, we estimate $W_s$ by the previous means of a spherical moment expansion. Although the tail of the series contains positive contributions, we show, through quantitative estimates, that the leading negative terms dominate the remainder.

	\subsection{Organization and further works}
	
	This paper is the first in a series of works devoted to a program
	for the fractional De Giorgi conjecture. Building on the nonlocal
	Lawson cones constructed in this paper, we have prepared the
	following directions in forthcoming works\footnote{Preliminary
		versions of these works are available on GitHub at
		\href{https://mingfeng87.github.io}{https://mingfeng87.github.io}.
		Our team is currently working to revise them.}:
	
	\begin{enumerate}
		\item Construct entire nonlocal area-minimizing graphs over $\mathbb{R}^7$ for $0<s\leq \sigma_{4,3}$, based on these cones, following the seminal work
		of Bombieri-De Giorgi-Giusti \cite{BDGG1969}.
		
		\item Construct global minimizers of the fractional Allen-Cahn
		equation in $\mathbb{R}^7$ for $0<s\leq \sigma_{4,3}$, whose interfaces are asymptotic to these cones, hence non-planar, in
		analogy with the classical Allen-Cahn constructions of
		Pacard-Wei \cite{PW13} and Liu-Wang-Wei \cite{LWW17}.
		
		\item Construct monotone solutions of the fractional Allen-Cahn
		equation in $\mathbb{R}^8$ for $0<s\leq \sigma_{4,3}$ with nonflat level sets, in the spirit
		of the celebrated counterexample to De Giorgi's conjecture by
		del Pino-Kowalczyk-Wei \cite{DPKW11}.
	\end{enumerate}

	\section{Preliminaries and the new analytic criterion}\label{sec:2}
	
	\subsection{Notation and the sharp Hardy criterion}\label{subsec:2-1}
	
	Fix integers $m,n\geq1$ and put $N=m+n$. To simplify, for $\alpha>0$, let
	$\Sigma=C_{m,n}(\alpha)$ and $\Lambda=\Sigma\cap\mathbb S^{N-1}$, noting that they relied on $s$. On the other hand, the link measure and cone measure are normalized by
	\[
	|\Lambda|=|\mathbb S^{m-1}|\,|\mathbb S^{n-1}|
	a^{(m-1)/2}b^{(n-1)/2},
	\qquad
	d\sigma_\Sigma(r\omega)=r^{N-2}\,dr\,d\sigma_\Lambda(\omega).
	\]
	We also choose the unit normal vector $\nu$. Set $a=\frac1{1+\alpha^2},\ b=\frac{\alpha^2}{1+\alpha^2}$ and then $a+b=1$.
	For $\omega_1\in\mathbb S^{m-1}$ and
	$\omega_2\in\mathbb S^{n-1}$, write $ u=e_1\cdot\omega_1,\ v=e_1\cdot\omega_2$,
	and use the normalized product average
	\[
	\mathcal I_{m,n}[F]
	=\frac1{|\mathbb S^{m-1}|\,|\mathbb S^{n-1}|}
	\int_{\mathbb S^{m-1}}\int_{\mathbb S^{n-1}}
	F(\omega_1,\omega_2)\,d\omega_2\,d\omega_1.
	\]
	We use the rising factorial $(x)_k=\Gamma(x+k)/\Gamma(x)$, with
	$(x)_0=1$. For a single sphere, write
	\[
	\mathcal I_d[f(u)]
	=\frac1{|\mathbb S^{d-1}|}
	\int_{\mathbb S^{d-1}}f(e_1\cdot\omega)\,d\omega,
	\]
	and then $\mathcal I_d[u^{2k}]=\frac{(1/2)_k}{(d/2)_k},\ 
	\mathcal I_d[u^{2k+1}]=0$.
	For the reference point $p=(\sqrt a\,e_1,\sqrt b\,e_1)$ and
	$x=(\sqrt a\,\omega_1,\sqrt b\,\omega_2)$ on $\Lambda$, we define the position correlation and the normal correlation:
	\begin{equation}\label{eqn:2-10}
		Z=au+bv=p\cdot x,\qquad T=bu+av=\nu(p)\cdot\nu(x),
		\qquad T-Z=(a-b)(v-u).
	\end{equation}
	
	Next we introduce the second variation in \cite{DDW}. For $0<s<1$, set
	\begin{equation}\label{eqn:2-1}
		\beta=\frac{N-2-s}{2},\qquad q=\frac{N+s}{2},\qquad
		w(x)=|x|^{-\beta},
	\end{equation}
	where $\beta$ is the Hardy exponent and $w$ is the corresponding
	ground state. In the analytic arguments below, we continue to use
	the same formulas for $\beta$ and $q$ when $-1<s<1$. The Hardy and
	curvature constants are
	\begin{align}
		H&=\operatorname{p.v.}\int_\Sigma
		\frac{1-w(x)}{|p-x|^{N+s}}\,d\sigma(x),
		\label{eqn:2-2}\\
		A_0^2&=\int_\Sigma
		\frac{1-\nu(p)\cdot\nu(x)}{|p-x|^{N+s}}\,d\sigma(x).
		\label{eqn:2-3}
	\end{align}
	By $O(m)\times O(n)$ invariance, these quantities do not depend on the
	choice of $p\in\Lambda$. Define
	\[
	\mathcal E_s(g)=\frac12\iint_{\Sigma\times\Sigma}
	\frac{(g(x)-g(y))^2}{|x-y|^{2q}}\,d\sigma(x)d\sigma(y),
	\qquad
	\mathcal M_s(g)=\int_\Sigma\frac{g^2}{|x|^{1+s}}\,d\sigma,
	\]
	and then the \textit{second variation} is
	\begin{equation}\label{eqn:2-4}
		Q_s(g)=\mathcal E_s(g)-A_0^2\mathcal M_s(g),
		\qquad g\in C_c^\infty(\Sigma\setminus\{0\});
	\end{equation}
	equivalently, the ground-state representation gives
	\begin{equation}\label{eqn:2-6}
		\begin{split}
			Q_s(g)={}&(H-A_0^2)\mathcal M_s(g)\\
			&+\frac12\iint_{\Sigma\times\Sigma}
			\frac{w(x)w(y)}{|x-y|^{2q}}
			\left(\frac{g(x)}{w(x)}-\frac{g(y)}{w(y)}\right)^2
			\,d\sigma(x)d\sigma(y).
		\end{split}
	\end{equation}
	We recall the sharp stability criterion established in \cite{DDW}.
	\begin{proposition}\label{prop:2-1}
		For a minimal Lawson cone, we have
		\[
		\inf_{0\ne g\in C_c^\infty(\Sigma\setminus\{0\})}
		\frac{Q_s(g)}{\mathcal M_s(g)}=H-A_0^2.
		\]
		In particular, the cone is stable if and only if $H-A_0^2\geq0$.
	\end{proposition}
	
	\subsection{Radial inversion and the stationary equation}\label{subsec:2-2}
	
	On the minimal branch, we write
	\[
	\Sigma_s=C_{m,n}(\alpha_{m,n}(s)),\qquad
	\lambda(s)=\frac{\alpha_{m,n}(s)^2}{1+\alpha_{m,n}(s)^2},
	\qquad b=\lambda,\quad a=1-\lambda.
	\]
	For $-1<s<1$ and $0<\lambda<1$, let's define
	\begin{align}
		G(s,\lambda)&=\int_0^\infty
		\mathcal I_{m,n}\!\left[
		\frac{(v-u)\cosh(\beta t)}{(\cosh t-Z)^q}
		\right]dt,\label{eqn:2-7}\\
		\Phi(s,\lambda)&=\int_0^\infty
		\mathcal I_{m,n}\!\left[
		\frac{Z\cosh(\beta t)-1}{(\cosh t-Z)^q}
		\right]dt.\label{eqn:2-8}
	\end{align}
	By the radial-inversion identity of \cite{DDW}, the minimality
	condition for the cone is equivalent to $ G(s,\lambda(s))=0$. Inspired by Proposition~\ref{prop:2-1}, we define the normalized
	Hardy gap along the minimal branch by
	\[
	\Delta_s(\lambda(s)):=\frac{H-A_0^2}{|\Lambda|}.
	\]
	The same identity in \cite{DDW} gives, for every aperture $\lambda$,
	\begin{equation}\label{eqn:2-9}
		\begin{split}
			\Delta_s(\lambda)
			&=2^{1-q}\int_0^\infty\mathcal I_{m,n}\!\left[
			\frac{T\cosh(\beta t)-1}{(\cosh t-Z)^q}\right]dt\\
			&=2^{1-q}\bigl(\Phi(s,\lambda)+(a-b)G(s,\lambda)\bigr).
		\end{split}
	\end{equation}
	In particular, on the minimal branch,
	$\Delta_s=2^{1-q}\Phi(s,\lambda(s))$.
	
	Compared with the continuity established in \cite{DDW}, we show
	that $G$ and $\Phi$ are real analytic in their parameters.
	\begin{proposition}\label{prop:2-2}
		The functions $G$ and $\Phi$ are real analytic on
		$(-1,1)\times(0,1)$. Moreover,
		\begin{equation}\label{eqn:2-14}
			G_\lambda(s,\lambda)=q\int_0^\infty
			\mathcal I_{m,n}\!\left[
			\frac{(v-u)^2\cosh(\beta t)}{(\cosh t-Z)^{q+1}}
			\right]dt>0.
		\end{equation}
		Consequently, the stationary equation $G(s,\lambda(s))=0$ defines a
		unique real-analytic branch, and
		\begin{equation}\label{eqn:2-11}
			\lambda'(s)=-\frac{G_s(s,\lambda(s))}{G_\lambda(s,\lambda(s))}.
		\end{equation}
		The defining integrals for $G$ and $\Phi$ extend analytically through
		$s=0$.
	\end{proposition}
	\begin{proof}
		We first establish an integrable bound near the only possible singular
		point, namely $t=0$ and $u=v=1$. In local coordinates at the north
		poles, write
		\[
		u=\sqrt{1-|\xi_1|^2},\qquad
		v=\sqrt{1-|\xi_2|^2},
		\]
		where $\xi_1\in\mathbb R^{m-1}$ and
		$\xi_2\in\mathbb R^{n-1}$. If one of the factors is $\mathbb S^0$,
		the corresponding coordinate block is empty. Put
		\[
		R^2=t^2+|\xi_1|^2+|\xi_2|^2.
		\]
		On compact subsets of $0<\lambda<1$, we have
		\[
		\cosh t-Z=(\cosh t-1)+a(1-u)+b(1-v)\asymp R^2,
		\]
		and
		\[
		|v-u|+|Z\cosh(\beta t)-1|\leq C R^2.
		\]
		The angular surface densities in these coordinates are bounded near
		the north poles. Since there are $1+(m-1)+(n-1)=N-1$ variables, the
		local radial majorant for either integral is
		\[
		C\int_0^\varepsilon
		R^{N-2}\frac{R^2}{R^{2q}}\,dR
		=C\int_0^\varepsilon R^{-s}\,dR,
		\]
		which is finite for $s<1$. Each $\lambda$-derivative of the
		denominator contributes a factor
		\[
		\frac{Z_\lambda}{\cosh t-Z}
		=\frac{v-u}{\cosh t-Z}=O(1)
		\]
		near the diagonal. Derivatives of the numerator of $\Phi$ have the
		same order, while each $s$-derivative contributes at most a logarithmic
		factor. At infinity, the integrands and all parameter derivatives
		decay exponentially because
		\[
		q-|\beta|=\min\{1+s,N-1\}>0.
		\]
		These estimates are locally uniform in $(s,\lambda)$.
		
		Next, we deduce the analyticity. Fix $(s_0,\lambda_0)\in(-1,1)\times(0,1)$
		and set $D_0=\cosh t-Z(\lambda_0)$. For complex $\lambda$ near
		$\lambda_0$,
		\[
		\frac{|Z(\lambda)-Z(\lambda_0)|}{D_0}
		\leq
		\frac{|\lambda-\lambda_0|}
		{\min\{\lambda_0,1-\lambda_0\}},
		\]
		because
		$|v-u|\leq(1-u)+(1-v)$ and
		$D_0\geq(1-\lambda_0)(1-u)+\lambda_0(1-v)$.
		Choose a closed polydisc about $(s_0,\lambda_0)$ so that this ratio
		is at most $1/2$, the real part of $s$ remains below some
		$s_+<1$, and $\operatorname{Re}q-|\operatorname{Re}\beta|$ remains
		positive. Then $\cosh t-Z(\lambda)$ has positive real part away
		from the diagonal, so its principal power is holomorphic. The
		preceding bounds provide an integrable majorant, locally uniform on
		the polydisc. The parameter integrals are therefore jointly holomorphic,
		by the Cauchy integral formula and Fubini's theorem, and hence real
		analytic on the real parameter domain.
		
		Then, differentiating under the integral, using $Z_\lambda=v-u$, we obtain
		\eqref{eqn:2-14}. Its integrand is nonnegative and is strictly
		positive on a set of positive product measure; thus $G_\lambda>0$.
		
		Finally, combining $G_\lambda>0$ and the existence and uniqueness for stationary branch $\lambda(s)$ as in \cite{DDW}, we may apply the implicit function theorem, which implies the last assertion on $\lambda'(s)$.
	\end{proof}
	
	\subsection{The analytic stability criterion}\label{subsec:2-3}
	In this subsection, we are going to develop a new analytic stability criterion based on the Hardy gap in \cite{DDW}, which will be used throughout the proofs below. Assume $N\geq3$. To simplify, we fix the following constants:
	\begin{equation}\label{eqn:2-20}
		A=\frac{N-2}{2},\qquad B=\frac s2,\qquad C=\frac{N+s}{4},
		\qquad D=C^2-AB-A-B,
	\end{equation}
	so that $A+B+1=2C$ and
	$D=\frac{s^2-2Ns+(N-4)^2}{16}$.
	For $k\geq0$, define the spherical moments
	\begin{equation}\label{eqn:2-21}
		M_{2k}(\lambda)=\mathcal I_{m,n}[Z^{2k}].
	\end{equation}
	In particular,
	\[
	M_0=1,\qquad
	M_2(\lambda)=\frac{a^2}{m}+\frac{b^2}{n}.
	\]
	The binomial expansion of $Z^{2k}=(au+bv)^{2k}$ and the
	single-sphere moment formula give
	\begin{equation}\label{eqn:2-32}
		M_{2k}(\lambda)
		=\frac{(2k)!}{4^k}
		\sum_{j=0}^k
		\frac{a^{2j}b^{2k-2j}}
		{j!(k-j)!(m/2)_j(n/2)_{k-j}}.
	\end{equation}
	
	To derive the new criterion, we define
	\begin{equation}\label{eqn:2-22}
		\Theta(s,\lambda)=-1+\sum_{k=1}^\infty
		a_kM_{2k}(\lambda)(R_k-1),
	\end{equation}
	where
	\begin{equation}\label{eqn:2-23}
		a_k=\frac{(C)_k^2}{k!(1/2)_k}.
	\end{equation}
	\begin{equation}\label{eqn:2-24}
		R_k=\frac{k\Gamma(k+A)\Gamma(k+B)}{\Gamma(k+C)^2}.
	\end{equation}
	\begin{proposition}\label{prop:2-3}
		The series \eqref{eqn:2-22} converges absolutely and locally uniformly
		in $(s,\lambda)\in(-1,1)\times(0,1)$. It also satisfies
		\begin{equation}\label{eqn:2-25}
			2^{1-q}\Phi(s,\lambda)
			=\frac{\Gamma(C)^2}{2\Gamma(2C)}\Theta(s,\lambda).
		\end{equation}
		In particular, on the minimal branch,
		\begin{equation}\label{eqn:2-26}
			\Delta_s=\frac{\Gamma(C)^2}{2\Gamma(2C)}
			\Theta(s,\lambda(s)).
		\end{equation}
	\end{proposition}
	
	\begin{remark}\label{rmk:2-1}
		\begin{enumerate}
			\item Thus, to test the stability of the $s$-minimal Lawson cone,
			it suffices to determine the \textit{sign} of $\Theta$, which is more
			analytic than the Hardy gap in \cite{DDW}, since we can
			quantitatively estimate the terms of the series.
			\item In fact, we separate the \textit{analytic} variables $N,s$ from the
			\textit{geometric} variables $m,n,\lambda$ in the factors
			$a_k(R_k-1)$ and $M_{2k}$. This makes the estimates in the rest
			of the paper more analytic and quantitative.
		\end{enumerate}
	\end{remark}

	\begin{proof}
		For $0<\rho<1$, introduce the regularized integral
		\[
		\Phi_\rho(s,\lambda)
		=\int_0^\infty
		\mathcal I_{m,n}\!\left[
		\frac{\rho Z\cosh(\beta t)-1}
		{(\cosh t-\rho Z)^q}
		\right]dt.
		\]
		Since $|Z|\leq1$ and $\rho<1$, the binomial expansion
		\[
		(\cosh t-\rho Z)^{-q}
		=(\cosh t)^{-q}
		\sum_{j=0}^\infty\frac{(q)_j}{j!}
		\left(\frac{\rho Z}{\cosh t}\right)^j
		\]
		converges absolutely. Moreover, the sum of the absolute values of the
		integrands is bounded by
		\[
		\frac{1+\cosh(\beta t)}
		{(1-\rho)^q(\cosh t)^q},
		\]
		which is integrable in $t$, since $q>|\beta|$.
		On the other hand, symmetry under $(u,v)\mapsto(-u,-v)$ eliminates all odd powers. For $k\geq1$, the coefficient of $\rho^{2k}M_{2k}$ in
		$2^{1-q}\Phi_\rho$ is
		\[
		2^{1-q}\left[
		\frac{(q)_{2k-1}}{(2k-1)!}
		\int_0^\infty
		\frac{\cosh(\beta t)}{\cosh^{q+2k-1}t}\,dt
		-
		\frac{(q)_{2k}}{(2k)!}
		\int_0^\infty\frac{dt}{\cosh^{q+2k}t}
		\right].
		\]
		We then use the beta-integral identity in \cite[Eq.~5.12.7]{DLMF},
		\begin{equation}\label{eqn:2-36}
			\int_0^\infty\frac{\cosh(\beta t)}{\cosh^p t}\,dt
			=\frac{2^{p-2}}{\Gamma(p)}
			\Gamma\!\left(\frac{p+\beta}{2}\right)
			\Gamma\!\left(\frac{p-\beta}{2}\right),
		\end{equation}
		where $p>|\beta|$ holds,
		since the smallest value of $p$ is $q$.
		For the first integral, the two gamma arguments are $k+A$ and
		$k+B$. For the second, both arguments are $k+C$. The constant term
		is $-\Gamma(C)^2/(2\Gamma(2C))$. Using
		$(q)_j/\Gamma(q+j)=1/\Gamma(q)$ and
		$(2k)!=4^k k!(1/2)_k$, we obtain
		\[
		2^{1-q}\Phi_\rho
		=\frac{\Gamma(C)^2}{2\Gamma(2C)}
		\left[-1+\sum_{k=1}^\infty
		\rho^{2k}a_kM_{2k}(R_k-1)\right].
		\]
		This gives the desired coefficient identity \eqref{eqn:2-25} and \eqref{eqn:2-26} once the limit
		$\rho\uparrow1$ is justified.\\
		
		Next, we are going to prove that the series are convergent. Firstly, we establish a uniform bound for the spherical moments $M_{2k}$.
		For $d\geq2$, the coordinate $u=e_1\cdot\omega$ on
		$\mathbb S^{d-1}$ has density proportional to
		$(1-u^2)^{(d-3)/2}$ on $(-1,1)$. Consequently, for $m,n\geq2$,
		the density $f_Z$ of $Z=au+bv$ satisfies, for small $h>0$,
		\[
		f_Z(1-h)
		\leq C\int_0^h
		y^{(m-3)/2}(h-y)^{(n-3)/2}\,dy
		\leq C h^{(N-4)/2}.
		\]
		If $n=1$, only the atom $v=1$ contributes near $z=1$, and the
		one-dimensional change of variables $z=au+b$ gives
		$f_Z(z)\leq C(1-z)^{(m-3)/2}
		=C(1-z)^{(N-4)/2}$ there. The case $m=1$ is symmetric.
		Thus, in all cases with $N\geq3$, $f_Z(1-h)\leq Ch^{(N-4)/2}$.
		By evenness, the same bound holds near $z=-1$. Splitting the
		moment integral into endpoint neighborhoods and their complement,
		we obtain
		\[
		M_{2k}(\lambda)
		\leq (1-\delta)^{2k}
		+C\int_{1-\delta}^1z^{2k}(1-z)^{(N-4)/2}\,dz
		\leq (1-\delta)^{2k}
		+C\,\EulerBeta\!\left(2k+1,\frac{N-2}{2}\right).
		\]
		In particular,
		\[
		M_{2k}(\lambda)=O\!\left(k^{-(N-2)/2}\right),
		\]
		locally uniformly for $0<\lambda<1$.
		Secondly, note that the gamma-ratio expansion
		\[
		\frac{\Gamma(k+c)}{\Gamma(k+d)}
		=k^{c-d}\left[
		1+\frac{(c-d)(c+d-1)}{2k}+O(k^{-2})\right]
		\]
		is locally uniform for $c,d$ in compact sets. Applying it to
		\[
		R_k=k\frac{\Gamma(k+A)}{\Gamma(k+C)}
		\frac{\Gamma(k+B)}{\Gamma(k+C)}
		\]
		and using $A+B+1=2C$ yields
		\begin{equation}\label{eqn:2-31}
			R_k=1+\frac{D}{k}+O(k^{-2}),
			\qquad k\to\infty,
		\end{equation}
		locally uniformly for $s\in(-1,1)$. Also
		\[
		a_k=O\!\left(k^{2C-3/2}\right)
		=O\!\left(k^{(N+s-3)/2}\right).
		\]
		It follows that
		\[
		|a_kM_{2k}(R_k-1)|
		\leq C k^{(N+s-3)/2}
		k^{-(N-2)/2}k^{-1}
		=C k^{(s-3)/2}.
		\]
		The right-hand side is summable locally uniformly for $s<1$.
		This proves absolute and locally uniform convergence of the paired series \eqref{eqn:2-22}.\\
		
		Finally, it remains to pass to the limit in the regularized integral.
		Write $\delta=1-\rho$. Near the only singular corner, where
		$t=0$ and $z=1$, take $z=1-y^2$. For $0\leq t\leq1$ and
		$1/2\leq z\leq1$,
		\[
		\cosh t-\rho z
		=(\cosh t-1)+(1-z)+\delta z
		\geq c(t^2+y^2+\delta),
		\]
		and
		\[
		|\rho z\cosh(\beta t)-1|
		\leq C(t^2+y^2+\delta).
		\]
		Since $q>1$, the quotient is bounded by
		$C(t^2+y^2)^{1-q}$. Moreover,
		\[
		2y f_Z(1-y^2)\leq C y^{N-3}.
		\]
		Hence the integral of this majorant near the corner is bounded by
		\[
		C\int_{\substack{t,y>0\\t^2+y^2<\varepsilon^2}}
		(t^2+y^2)^{1-q}y^{N-3}\,dt\,dy
		=C\int_0^{\pi/2}\sin^{N-3}\theta\,d\theta
		\int_0^\varepsilon R^{N-2q}\,dR<\infty,
		\]
		because $N-2q=-s>-1$. Away from this corner the denominator is
		uniformly bounded below for bounded $t$, while for large $t$ the
		integrand decays like $e^{-(q-|\beta|)t}$. 
		Therefore, $\Phi_\rho\to\Phi$ as $\rho\uparrow1$ by the dominant convergence theorem.
		On the series side, the summable bound just proved permits the same
		limit term by term; therefore, we obtain \eqref{eqn:2-25}. Finally,
		\eqref{eqn:2-9} and $G(s,\lambda(s))=0$ give \eqref{eqn:2-26}.
	\end{proof}

	\subsection{Some useful identities and inequalities}
	To end this section, we present some useful identities and
	inequalities that will be used in the following sections.
	
	We first record a weighted covariance identity. Let $w\geq0$ be
	integrable on an interval $J$, put $W=\int_Jw(t)\,dt>0$, and assume
	that all the following integrals converge absolutely. Then
	\begin{equation}\label{eqn:2-37}
		\begin{split}
			W\int_J f(t)g(t)w(t)\,dt
			&-\left(\int_J f(t)w(t)\,dt\right)
			\left(\int_J g(t)w(t)\,dt\right)\\
			&=\frac12\iint_{J\times J}
			[f(t)-f(r)][g(t)-g(r)]w(t)w(r)\,dt\,dr.
		\end{split}
	\end{equation}
	This follows by expanding the right-hand side. In particular, its
	sign is nonnegative if $f$ and $g$ are both increasing, and
	nonpositive if one is increasing and the other is decreasing. The
	inequality is strict if the product of the differences is strict on
	a set of positive weighted measure.
	
	We next establish a one-crossing property for spherical averages.
	For $d\geq1$, define
	\begin{equation}\label{eqn:2-33}
		\phi_d(y)=\mathcal I_d[e^{yu}],\qquad
		r_d(y)=\frac{\phi_d'(y)}{\phi_d(y)},\qquad
		\chi_d(y)=\frac{y(1-r_d(y)^2)}{r_d(y)}.
	\end{equation}
	\begin{lemma}\label{lem:2-1}
		For $d\geq1$, $\phi_1(y)=\cosh y$ and $r_1(y)=\tanh y$.
		For $d\geq2$,
		\[
		\phi_d(y)=c_de^y y^{-(d-1)/2}(1+O(y^{-1})),\qquad
		1-r_d(y)=\frac{d-1}{2y}+O(y^{-2})
		\quad(y\to\infty),
		\]
		where $c_d=2^{(d-3)/2}\Gamma(d/2)/\sqrt\pi$.
		Moreover, $\chi_d$ strictly decreases from $d$ to $d-1$.
		If $m>n$ and
		\[
		f_b(x):=r_n(bx)-r_m((1-b)x),
		\]
		then:
		\begin{enumerate}
			\item if $0<b\leq(n-1)/(N-2)$, then $f_b(x)<0$ for every $x>0$;
			\item if $b\geq n/N$, then $f_b(x)>0$ for every $x>0$;
			\item if $(n-1)/(N-2)<b<n/N$, then $f_b$ has exactly one
			positive zero, is negative before that zero, and positive after it.
		\end{enumerate}
	\end{lemma}
	\begin{proof}
		For $y>0$, by symmetry, we have
		\[
		\phi_d'(y)=\mathcal I_d[u\sinh(yu)]>0,\qquad
		\phi_d(y)-\phi_d'(y)=\mathcal I_d[(1-u)e^{yu}]>0.
		\]
		Thus $0<r_d(y)<1$. For $d\geq2$, the coordinate $u$ has density
		\[
		w_d(u)=\frac{\Gamma(d/2)}
		{\sqrt\pi\,\Gamma((d-1)/2)}
		(1-u^2)^{(d-3)/2},\qquad -1<u<1.
		\]
		Since $(1-u^2)w_d(u)$ vanishes at both endpoints and
		$[(1-u^2)w_d(u)]'=-(d-1)u w_d(u)$, integration by parts gives
		\[
		y(\phi_d-\phi_d'')=(d-1)\phi_d'.
		\]
		Consequently,
		\begin{equation}\label{eqn:2-34}
			r_d'=1-r_d^2-\frac{d-1}{y}r_d.
		\end{equation}
		For $d=1$ the same equation follows directly from
		$r_1=\tanh y$. Thus, in every dimension,
		\[
		r_d'(y)
		=\frac{\phi_d\phi_d''-(\phi_d')^2}{\phi_d^2}
		=\frac{\mathcal I_{d,d}[(u-v)^2e^{y(u+v)}]}
		{2\phi_d(y)^2}>0.
		\]
		
		We next establish the asymptotics at infinity. For $d\geq2$, put
		$\mu=d/2-1\geq0$. The integral representation and derivative
		recurrence for the modified Bessel function $I_\mu$ give
		\[
		\phi_d(y)=\Gamma(d/2)(2/y)^\mu I_\mu(y),\qquad
		r_d(y)=\frac{I_{\mu+1}(y)}{I_\mu(y)};
		\]
		see \cite[Eqs.~10.32.2 and 10.29.2]{DLMF}. On the other hand, the fixed-order
		large-$y$ expansion \cite[Eqs.~10.40.1 and 10.17.1]{DLMF} yields
		\[
		I_\mu(y)=\frac{e^y}{\sqrt{2\pi y}}
		\left(1-\frac{4\mu^2-1}{8y}+O(y^{-2})\right),
		\]
		and hence
		\[
		1-r_d(y)=\frac{d-1}{2y}+O(y^{-2}).
		\]
		The prefactor of $e^y y^{-(d-1)/2}$ in $\phi_d$ is
		$2^\mu\Gamma(d/2)/\sqrt{2\pi}=c_d$. For $d=1$ the stated
		identities follow from $\phi_1=\cosh$ and $r_1=\tanh$.\\
		
		Now, we prove the strict decrease of $\chi_d$. First note that
		\[
		\phi_d(y)=1+\frac{y^2}{2d}+O(y^4),\qquad
		r_d(y)=\frac yd+O(y^3)
		\quad(y\downarrow0),
		\]
		so $\chi_d(0+)=d$. The asymptotics above give
		$\chi_d(\infty)=d-1$. For $d>2$, the quotient comparison in the
		proof of Theorem~3 of \cite[Eqs.~(24)-(27)]{NNW2019} shows that
		\[
		y\frac{d}{dy}\log\frac{I_{\mu+1}(y)}{I_\mu(y)}
		\]
		is nonincreasing. Indeed, in the quotient of power series used
		there, the ratios of corresponding numerator and denominator
		coefficients are $1/(2j+2\mu+1)$, which strictly decrease with $j$.
		By \eqref{eqn:2-34},
		\[
		\chi_d(y)=d-1+y\frac{r_d'(y)}{r_d(y)}
		=d-1+y\frac{d}{dy}\log\frac{I_{\mu+1}(y)}{I_\mu(y)}.
		\]
		For $d=2$, let $\mu\downarrow0$ in this comparison at any two
		fixed positive arguments. The power series for $I_\mu$ and its
		$y$-derivative converge locally uniformly for $\mu$ near zero,
		and $I_0(y)>0$; hence $\chi_2$ is also nonincreasing. For every
		$d\geq2$, $\chi_d$ is real analytic on $(0,\infty)$ and has
		distinct limits at zero and infinity. If it took the same value
		at two distinct points, monotonicity would make it constant on
		the interval between them, and analyticity would make it constant
		everywhere, a contradiction. Thus the decrease is strict. For
		$d=1$, $\chi_1(y)=2y/\sinh(2y)$, and
		\[
		2y\cosh(2y)-\sinh(2y)
		=\int_0^{2y}t\sinh t\,dt>0,
		\]
		which proves strict decrease.\\
		
		In the end, we prove the assertions about $f_b$. Write $a=1-b$,
		$p=r_n(bx)$, and $r_m(ax)=p-f_b$. Subtracting the two Riccati
		equations \eqref{eqn:2-34} gives
		\begin{align*}
			f_b'
			&=b(1-p^2)-a\{1-(p-f_b)^2\}
			-\frac{n-1}{x}p+\frac{m-1}{x}(p-f_b)\\
			&=-(a-b)(1-p^2)+\frac{m-n}{x}p
			-\left(2ap+\frac{m-1}{x}\right)f_b+af_b^2.
		\end{align*}
		Since $1-p^2=p\chi_n(bx)/(bx)$, define
		\[
		\ell_b(x)=(m-n)-\frac{a-b}{b}\chi_n(bx);
		\]
		and then
		\[
		f_b'=\frac p x\ell_b
		-\left(2ap+\frac{m-1}{x}\right)f_b+af_b^2.
		\]
		Set
		\[
		U(x)=x^{m-1}\exp\!\left(
		a\int_0^x[r_n(bt)+r_m(at)]\,dt\right).
		\]
		Since $2p-f_b=p+r_m(ax)$, the differential equation becomes
		\[
		(Uf_b)'=U\frac p x\ell_b,\qquad
		\lim_{x\searrow 0^+}(Uf_b)=0,
		\]
		and the endpoint limits of $\ell_b$ are
		\[
		\lim_{x\searrow0^+}\ell_b=N-\frac nb,\qquad
		\lim_{x\nearrow\infty}\ell_b=N-2-\frac{n-1}{b}.
		\]
		
		If $(n-1)/(N-2)<b<n/N$, then $a>b$ and $\ell_b$ is strictly
		increasing, with a negative limit at zero and a positive limit at
		infinity. Thus $Uf_b$ first decreases and then strictly increases.
		The large-$y$ asymptotics above give
		\[
		f_b(x)=\frac1{2x}
		\left(\frac{m-1}{a}-\frac{n-1}{b}\right)+O(x^{-2})>0,
		\]
		for all sufficiently large $x$, because $b>(n-1)/(N-2)$. This also holds when $n=1$, with the
		exponentially small correction from $r_1(bx)=\tanh(bx)$.
		Consequently, $Uf_b$ crosses zero exactly once, from negative to
		positive.
		
		If $0<b\leq(n-1)/(N-2)$, then $a>b$ and $\ell_b$ increases to
		$\ell_b(\infty)\leq0$. Hence $\ell_b(x)<0$ for every finite $x>0$,
		so $(Uf_b)'<0$ and $f_b<0$. 
		
		Finally, suppose $b\geq n/N$.
		If $b\leq1/2$, then $a\geq b$ and $\ell_b$ is increasing, with
		$\lim_{x\searrow0^+}\ell_b\geq0$, so $\ell_b(x)>0$ for $x>0$. Oppositely, if $b>1/2$, then
		\[
		\ell_b(x)=(m-n)+\frac{b-a}{b}\chi_n(bx)>0.
		\]
		In either case $(Uf_b)'>0$ and $f_b>0$. Therefore, we complete the proof.
	\end{proof}
	
	\begin{proposition}\label{prop:2-4}
		If $m>n$, then
		\begin{equation}\label{eqn:2-18}
			\frac{n-1}{N-2}<\lambda(s)<\frac nN,
			\qquad 0<s<1.
		\end{equation}
		If $m=n$, then $\lambda(s)=1/2$.
	\end{proposition}
	\begin{proof}
		We consider the easier case first. Suppose that $m=n$. Interchanging the two factors leaves
		$Z=(u+v)/2$ and the denominator in $G$ unchanged, while it changes
		$v-u$ to $u-v$. Thus $G(s,1/2)=0$, and then
		$\lambda(s)=1/2$.\\
		
		Now assume $m>n$. Then $N\geq3$ and $\beta>0$ for $0<s<1$.
		For $0<b<1$, define
		\[
		K_\beta(x)=\int_0^\infty e^{-x\cosh t}\cosh(\beta t)\,dt,
		\qquad
		P_b(x)=\phi_m((1-b)x)\phi_n(bx).
		\]
		Here $K_\beta$ is the modified Bessel function of the second kind;
		see \cite[Eq.~10.32.9]{DLMF}.
		Euler's gamma integral gives
		\[
		(\cosh t-Z)^{-q}
		=\frac1{\Gamma(q)}\int_0^\infty
		x^{q-1}e^{-x(\cosh t-Z)}\,dx.
		\]
		The absolute integrability needed to interchange the integrals follows
		from the same diagonal and tail estimates used in the proof of
		Proposition~\ref{prop:2-2}.
		Then, the product structure of the angular average gives
		\[
		\mathcal I_{m,n}[(v-u)e^{xZ}]
		=\phi_m((1-b)x)\phi_n'(bx)
		-\phi_m'((1-b)x)\phi_n(bx)
		=P_b(x)f_b(x).
		\]
		Consequently,
		\begin{equation}\label{eqn:2-35}
			G(s,b)=\frac1{\Gamma(q)}
			\int_0^\infty x^{q-1}K_\beta(x)P_b(x)f_b(x)\,dx.
		\end{equation}
		The weight $x^{q-1}K_\beta(x)P_b(x)$ is strictly positive.
		If $n>1$, Lemma~\ref{lem:2-1} gives
		$G(s,(n-1)/(N-2))<0$; for every $n\geq1$, it gives
		$G(s,n/N)>0$. Since $G_\lambda>0$ and
		$G(s,\lambda(s))=0$, the unique zero lies strictly between these
		endpoints. When $n=1$, the lower endpoint is zero and the strict
		lower bound follows simply from $\lambda(s)>0$.
	\end{proof}
	
	We also use the following elementary one-crossing comparison for
	moments; it will be needed in the improved estimates for $N=8$.
	\begin{lemma}\label{lem:2-2}
		Let $f,g$ be nonnegative even integrable weights on $[-1,1]$, each
		with integral one. If for some $z_0\in[0,1]$ one has
		$f-g\geq0$ on $(0,z_0)$ and $f-g\leq0$ on $(z_0,1)$, then
		\[
		\int_{-1}^1z^{2k}f(z)\,dz
		\leq\int_{-1}^1z^{2k}g(z)\,dz
		\qquad(k\geq0).
		\]
		More precisely, with the convention $z_0^0=1$,
		\begin{equation}\label{eqn:2-27}
			\int_{-1}^1z^{2k}(f-g)(z)\,dz
			=2\int_0^1(z^{2k}-z_0^{2k})(f-g)(z)\,dz\leq0.
		\end{equation}
	\end{lemma}
	\begin{proof}
		For $k=0$ the integral on the left is zero, since both weights have
		integral one. For $k\geq1$, evenness and the equal masses on $(0,1)$
		give
		\[
		\begin{split}
			\int_{-1}^1z^{2k}(f-g)(z)\,dz
			&=2\int_0^1z^{2k}(f-g)(z)\,dz\\
			&=2\int_0^1(z^{2k}-z_0^{2k})(f-g)(z)\,dz.
		\end{split}
		\]
		The integrand in the last integral is nonpositive on both
		$(0,z_0)$ and $(z_0,1)$, proving the assertion and
		\eqref{eqn:2-27}.
	\end{proof}
	
	Finally, we record three standard Gamma-function inequalities, whose proofs are standard. Write $\psi=\Gamma'/\Gamma$ for the digamma function.
	\begin{lemma}\label{lem:2-3}
		For $x>0$,
		\begin{equation}\label{eqn:2-15}
			\psi'(x)\geq\frac1x+\frac1{2x^2},\qquad
			\psi(x)\leq\log x-\frac1{2x},\qquad
			\frac{\Gamma(x+1/2)}{\Gamma(x)}
			\geq\frac{x}{\sqrt{x+1/2}}.
		\end{equation}
	\end{lemma}
	\begin{proof}
		Binet's formula for the digamma function \cite[Eq.~5.9.15]{DLMF}
		gives
		\[
		\log x-\frac1{2x}-\psi(x)
		=2\int_0^\infty
		\frac{t}{(t^2+x^2)(e^{2\pi t}-1)}\,dt>0.
		\]
		The integral on the right is decreasing in $x$. Differentiating
		therefore yields
		\[
		\frac1x+\frac1{2x^2}-\psi'(x)\leq0,
		\]
		which proves the first two inequalities. The third is Wendel's
		inequality \cite{Wendel1948}: for $x>0$ and $0<t<1$,
		\[
		\frac{\Gamma(x+t)}{\Gamma(x)}
		\geq x^t\left(\frac{x}{x+t}\right)^{1-t}.
		\]
		Taking $t=1/2$ gives the stated bound.
	\end{proof}
	
	Recall the constants in \eqref{eqn:2-20}.
	\begin{lemma}\label{lem:2-4}
		For $k\geq1$, the following identities and estimates hold:
		\begin{enumerate}
			\item
			\begin{equation}\label{eqn:2-28}
				\frac{R_{k+1}}{R_k}
				=1+\frac{AB-Dk}{k(k+C)^2}.
			\end{equation}
			\item We have
			\[
			\lim_{k\to\infty}R_k=1,
			\]
			and, more precisely, the locally uniform expansion
			\[
			R_k=1+\frac{D}{k}+O(k^{-2})
			\]
			is given in \eqref{eqn:2-31}.
			\item
			\[
			\partial_s\log R_k
			=\frac12\bigl(\psi(k+B)-\psi(k+C)\bigr)<0.
			\]
		\end{enumerate}
		In particular:
		\begin{enumerate}
			\item[(a)] If $0<s<1$ and $D\leq0$, then $R_k<1$ for all $k\geq1$.
			\item[(b)] If $3\leq N\leq7$, $D\geq0$, and $0\leq s<1$, then
			\begin{equation}\label{eqn:2-29}
				R_k\leq1+\frac Dk\qquad(k\geq1).
			\end{equation}
		\end{enumerate}
	\end{lemma}
	\begin{proof}
		Firstly, the gamma recurrence gives
		\[
		\frac{R_{k+1}}{R_k}
		=\frac{(k+1)(k+A)(k+B)}{k(k+C)^2}.
		\]
		Using $A+B+1=2C$ and $D=C^2-AB-A-B$ gives
		\eqref{eqn:2-28}. The limit and expansion in part~(2) are
		\eqref{eqn:2-31}, proved in Proposition~\ref{prop:2-3}.
		Logarithmic differentiation, with $B'=1/2$ and $C'=1/4$, gives
		\[
		\partial_s\log R_k
		=\frac12\psi(k+B)-\frac12\psi(k+C).
		\]
		Since $C-B=(N-s)/4>0$ and $\psi'(x)>0$ for $x>0$, this derivative
		is strictly negative.
		
		If $0<s<1$ and $D\leq0$, then $AB>0$, so
		$R_{k+1}/R_k>1$ by \eqref{eqn:2-28}. Thus $(R_k)$ is strictly
		increasing and converges to one; hence $R_k<1$ for every $k$.
		
		It remains to prove the rational bound in part~(b). Set
		\[
		v_k=1+\frac Dk,\qquad
		\rho_k=\frac{R_{k+1}}{R_k}.
		\]
		Since $D\geq0$, $v_k>0$. A direct calculation gives
		\[
		\rho_kv_k-v_{k+1}
		=\frac{
			k^2\{D(2C-D-1)+AB\}
			+k\{D(C^2-D+AB)+AB\}+DAB}
		{k^2(k+C)^2(k+1)}.
		\]
		For $3\leq N\leq7$ and $0\leq s<1$,
		\[
		0\leq D\leq\frac{(N-4)^2}{16}
		\leq\frac{N-2}{2}\leq2C-1.
		\]
		Moreover,
		\[
		C^2-D+AB=2AB+A+B\geq0.
		\]
		Every coefficient in the numerator is therefore nonnegative, and
		$\rho_kv_k\geq v_{k+1}$. It follows that $R_k/v_k$ is
		nondecreasing. Since $R_k/v_k\to1$, we have $R_k/v_k\leq1$,
		which is precisely \eqref{eqn:2-29}.
	\end{proof}

	\section{Instability for lower dimensions}\label{sec:3}
	
	We first show the \textit{instability} for $3\le N\le 6$ by proving $\Theta<0$, namely
	\begin{proposition}\label{prop:3-1}
		Let $m,n\geq1$, $N=m+n\in\{3,4,5,6\}$, and $0<s<1$. For the unique
		minimal aperture $\alpha_{m,n}(s)$, the cone $\Sigma_s$ is strictly unstable. Equivalently, $\Theta(s,\lambda(s))<0$.
	\end{proposition}
	The idea is to first establish an upper bound for the geometric parts $M_{2k}$, seeing Proposition~\ref{prop:3-2}. After that, we combine it with the preliminary upper bounds for the analytic parts, namely $R_k$ in Lemma~\ref{lem:2-4}, to deduce the negative sign of $\Theta$ for $3\le N\le 5$, while the estimates for $N=6$ are more involved. Hence, for $N=6$, we quantitatively estimate the first term in the series; see Proposition~\ref{prop:3-4}.

	\begin{proposition}\label{prop:3-2}
		Let $m\geq n\geq1$, $N=m+n\in\{3,5,6\}$, and
		\[
		\lambda_- =\frac{n-1}{N-2},\qquad \lambda_+=\frac nN.
		\]
		For every $\lambda\in[\lambda_-,\lambda_+]$ and $k\geq0$,
		\begin{equation}\label{eqn:3-1}
			M_{2k}(\lambda)\leq\frac{(1/2)_k}{((N-1)/2)_k}.
		\end{equation}
	\end{proposition}
	
	\begin{proof}
		For fixed $k\geq1$, the function $\lambda\mapsto M_{2k}(\lambda)$ is
		convex, since $Z=(1-\lambda)u+\lambda v$ is affine in $\lambda$
		and $x\mapsto x^{2k}$ is convex. Thus, writing
		$\lambda=(1-t)\lambda_-+t\lambda_+$, $0\leq t\leq1$, we have
		\[
		M_{2k}(\lambda)
		\leq(1-t)M_{2k}(\lambda_-)+tM_{2k}(\lambda_+)
		\leq\max\{M_{2k}(\lambda_-),M_{2k}(\lambda_+)\}.
		\]
		The assertion for $k=0$ is immediate. It remains to estimate the
		two endpoints.\\
		
		\smallskip
		\noindent\textit{The lower endpoint.}
		Suppose first that $n>1$. For $j>1$, let $w_j$ denote the density
		of the first coordinate on $\mathbb S^{j-1}$, and put $W_j(u)=(1-u^2)w_j(u)$, and then
		\[
		W_j(u)=w_j(0)(1-u^2)^{(j-1)/2},\qquad
		W_j'(u)=-(j-1)u w_j(u).
		\]
		For every polynomial $F$, integration by parts gives
		\begin{equation}\label{eqn:3-2}
			\mathcal I_j[uF(u)]
			=\frac1{j-1}\mathcal I_j[(1-u^2)F'(u)].
		\end{equation}
		Indeed, $W_jF$ vanishes at both endpoints, and $W_j'$ is integrable,
		including when $j=2$.
		
		At $\lambda=\lambda_-$, we have $d_0=N-2,\
		a=\frac{m-1}{d_0},\ b=\frac{n-1}{d_0}$ and $Z=au+bv$.
		Applying \eqref{eqn:3-2} first in $u$ and then in $v$, we obtain
		\begin{align*}
			M_{2k}(\lambda_-)
			=\frac{2k-1}{d_0}
			\mathcal I_{m,n}[Z^{2k-2}(1-au^2-bv^2)].
		\end{align*}
		Since $au^2+bv^2-Z^2=ab(u-v)^2\geq0$, we conclude that
		\[
		M_{2k}(\lambda_-)
		\leq\frac{2k-1}{N-2}
		\bigl(M_{2k-2}(\lambda_-)-M_{2k}(\lambda_-)\bigr).
		\]
		Consequently,
		\[
		(N+2k-3)M_{2k}(\lambda_-)
		\leq(2k-1)M_{2k-2}(\lambda_-).
		\]
		Starting with $M_0=1$ and iterating, we obtain
		\[
		M_{2k}(\lambda_-)
		\leq\prod_{j=1}^k\frac{2j-1}{N+2j-3}
		=\frac{(1/2)_k}{((N-1)/2)_k}.
		\]
		If $n=1$, then $\lambda_-=0$, $Z=u$, and $u$ is the first
		coordinate on $\mathbb S^{m-1}=\mathbb S^{N-2}$. The desired
		estimate is then an equality.\\
		
		\smallskip
		\noindent\textit{The upper endpoint.}
		For $d\geq2$, the first coordinate on $\mathbb S^{d-1}$ has
		density
		\[
		w_d(z)=
		\frac{\Gamma(d/2)}{\sqrt\pi\,\Gamma((d-1)/2)}
		(1-z^2)^{(d-3)/2}\mathbf 1_{(-1,1)}(z).
		\]
		We compare the density $f_Z$ of $Z$ at $\lambda_+$ with $ g(z)=w_{N-1}(z)$, which
		both are even probability densities. By Lemma~\ref{lem:2-2},
		it suffices to show that $f_Z-g$ changes sign exactly once,
		from positive to negative, on $(0,1)$.
		
		Firstly, we suppose $n=1$. Then for $(m,n)\in\{(2,1),(4,1),(5,1)\}$, we have $a=\frac m{m+1},\ b=\frac1{m+1},\ c=a-b$, and   $p_0=\frac{m-3}{2}$. Since $v=\pm1$ with equal probability, the density of $Z=au+bv$
		is
		\[
		f_Z(z)=\frac1{2a}\left[
		w_m\left(\frac{z-b}{a}\right)
		+w_m\left(\frac{z+b}{a}\right)\right],
		\]
		where $w_m$ is extended by zero outside $(-1,1)$.
		For $z\geq0$, put $A_z=\frac{c+z}{1+z}$ and $
		B_z=\frac{c-z}{1-z}$. Factoring the quadratic terms in the two shifted densities gives
		\begin{equation}\label{eqn:3-3}
			\frac{f_Z(z)}{g(z)}
			=\frac1{2a^{2p_0+1}}
			\begin{cases}
				A_z^{p_0}+B_z^{p_0},&0\leq z<c,\\[1mm]
				A_z^{p_0},&c<z<1.
			\end{cases}
		\end{equation}
		
		When $m=2$, we have $p_0=-1/2$, $a=2/3$, and $c=1/3$.
		The ratio on the central interval is
		\[
		\frac{f_Z(z)}{g(z)}
		=\frac12\left(
		\sqrt{\frac{1+z}{c+z}}
		+\sqrt{\frac{1-z}{c-z}}\right)>1,
		\qquad 0<z<c,
		\]
		because both fractions inside the square roots exceed one.
		On the tail, the ratio is $\frac12\sqrt{\frac{1+z}{c+z}},$
		which decreases from $1/\sqrt2<1$. Hence the required
		one-crossing property holds.
		
		On the other hand, when $m=4,5$, we have $p_0=1/2,1$, respectively. On $(0,c)$,
		\[
		\frac{d}{dz}(A_z^{p_0}+B_z^{p_0})
		=p_0(1-c)\left(
		\frac{A_z^{p_0-1}}{(1+z)^2}
		-\frac{B_z^{p_0-1}}{(1-z)^2}\right)<0,
		\]
		since $A_z>B_z>0$ and $p_0\leq1$.
		On $(c,1)$, the ratio in \eqref{eqn:3-3} is increasing, and
		\[
		\lim_{z\uparrow1}\frac{f_Z(z)}{g(z)}
		=\frac1{2a^{p_0+1}}<1.
		\]
		At $z=0$ and $z=1^-$, we present the rations in the following table:
		\[
		\begin{array}{c|cc}
			m&f_Z(0)/g(0)&\displaystyle\lim_{z\uparrow1}f_Z(z)/g(z)\\
			\hline
			4&\sqrt{375/256}&1/[2(4/5)^{3/2}]\\[1mm]
			5&144/125&18/25
		\end{array}
		\]
		Thus the central ratio decreases from a value greater than one
		to a value less than one at $c$, while the entire tail remains
		below one. This proves the one-crossing property.\\
		
		Next, we deal with the remaining cases, firstly, $(m,n)=(3,2)$. Here $a=\frac35,\ b=\frac25,\ c=\frac15$, and $w_3(u)=\frac12,\ 
		w_2(v)=\frac1{\pi\sqrt{1-v^2}}$.
		Conditioning on $v$, the density of $Z=au+bv$ is
		\[
		f_Z(z)=
		\begin{cases}
			\displaystyle\frac1{2a},&0\leq z\leq c,\\[2mm]
			\displaystyle\frac1{2a\pi}
			\arccos\left(\frac{z-a}{b}\right),&c<z<1.
		\end{cases}
		\]
		The comparison density is $g(z)=2\sqrt{1-z^2}/\pi$.
		On $[0,c]$,
		\[
		\frac{f_Z(z)}{g(z)}
		=\frac{\pi}{4a\sqrt{1-z^2}}>1,
		\]
		because $4a=12/5<3<\pi$. For $c<z<1$, set $\theta=\arccos\left(\frac{z-a}{b}\right),
		\ z=a+b\cos\theta$, and then set $R(z):=\frac{f_Z(z)}{g(z)}
		=\frac{\theta}{4a\sqrt{1-z^2}}$, whose derivative is $R'(z)=
		\frac{bz\theta\sin\theta-(1-z^2)}
		{4ab\sin\theta(1-z^2)^{3/2}}$.
		Since $\theta\leq2\tan(\theta/2)$ and
		$1-z=b(1-\cos\theta)$, we have $bz\theta\sin\theta
		\leq1-z^2$. Thus $R'(z)<0$. Moreover,
		\[
		\lim_{z\uparrow1}R(z)
		=\frac1{4a\sqrt b}
		=\sqrt{\frac{125}{288}}<1.
		\]
		Together with the central estimate and continuity at $c$, this
		establishes the one-crossing property.\\
		
		Finally, it remains to consider $(m,n)=(4,2)$, and noting that the pair $(3,3)$ needs
		no further argument, since its two endpoints coincide and the
		lower-endpoint estimate already applies. For $(m,n)=(4,2)$, the upper endpoint is $\lambda_+=1/3$.
		Write $\mu_k=M_{2k}(1/3)$.
		Using the moment formula \eqref{eqn:2-32}, together with
		$a=2/3$, $b=1/3$, $(2)_j=(j+1)!$, and $(1)_{k-j}=(k-j)!$,
		we obtain
		\[
		\mu_k=\frac{\binom{2k}{k}}{36^k}
		\sum_{j=0}^k\binom{k}{j}^{\!2}\frac{4^j}{j+1}.
		\]
		The Jacobi polynomial finite-sum formula
		\cite[Eq.~18.5.8]{DLMF} yields
		\[
		P_k^{(0,1)}(5/3)
		=3^{-k}(k+1)
		\sum_{j=0}^k\binom{k}{j}^{\!2}\frac{4^j}{j+1}.
		\]
		Consequently,
		\begin{equation}\label{eqn:3-4}
			\mu_k=\frac{\binom{2k}{k}}{12^k(k+1)}
			P_k^{(0,1)}(5/3).
		\end{equation}
		Put $P_k=P_k^{(0,1)}(5/3)$. The three-term recurrence
		\cite[Eqs.~18.9.1-18.9.2]{DLMF} gives
		\[
		(k+2)(2k+1)P_{k+1}
		=\left(\frac53(2k+1)(2k+3)-1\right)P_k
		-k(2k+3)P_{k-1}.
		\]
		Using \eqref{eqn:3-4} and simplifying, we obtain
		\begin{equation}\label{eqn:3-5}
			\mu_{k+1}=p_k\mu_k-q_k\mu_{k-1},
		\end{equation}
		where
		\[
		p_k=\frac{10k^2+20k+6}{9(k+2)^2},
		\qquad
		q_k=\frac{k(2k+3)(2k-1)}
		{36(k+2)^2(k+1)}>0.
		\]
		Here $\mu_0=1$, $\mu_1=1/6$, and $\mu_2=43/648$. Now, the comparison moments are $g_k=\frac{(1/2)_k}{(5/2)_k}
		=\frac{3}{(2k+1)(2k+3)}$. Thus
		\[
		\frac{g_{k+1}}{g_k}=\frac{2k+1}{2k+5},
		\qquad
		\frac{g_{k-1}}{g_k}=\frac{2k+3}{2k-1}.
		\]
		By direct computation, we obtain
		\begin{equation}\label{eqn:3-6}
			\frac{g_{k+1}}{g_k}-p_k
			+q_k\frac{g_{k-1}}{g_k}
			=
			\frac{26k^2+53k+24}
			{36(k+2)^2(k+1)(2k+5)}>0.
		\end{equation}
		Set $\rho_k=\frac{\mu_k}{\mu_{k-1}},
		\ t_k=\frac{g_k}{g_{k-1}}$.
		Since $\mu_k>0$, these quantities are well-defined. The function
		$x\mapsto p_k-q_k/x$ is strictly increasing on $(0,\infty)$.
		By \eqref{eqn:3-5}-\eqref{eqn:3-6}, $\rho_1=\frac16<\frac15=t_1$,
		and
		\[
		\rho_{k+1}=p_k-\frac{q_k}{\rho_k}
		\leq p_k-\frac{q_k}{t_k}<t_{k+1},
		\]
		from $\rho_k\leq t_k$. Induction therefore gives $\rho_k\leq t_k$ for every $k\geq1$.
		Multiplying these inequalities yields
		\[
		\mu_k\leq g_k
		=\frac{(1/2)_k}{(5/2)_k}.
		\]
		We have now established the upper-endpoint estimate for all
		possible pairs.\\
		
		Finally, applying Lemma~\ref{lem:2-2} to the density
		comparisons above, and combining them with the lower-endpoint
		estimate and convexity in $\lambda$, proves \eqref{eqn:3-1}.
	\end{proof}
	
	\subsection{Instability for $3\leq N\leq5$}\label{subsec:3-1}
	Now, we shall show the negativity for $\Theta$ when $4\le N\le 5$, while $N=4$ is much more simple. Indeed, note that when $N=4$, $D=\frac{s(s-8)}{16}<0$. Since
	$M_{2k}(\lambda)\geq0$, part~(a) of Lemma~\ref{lem:2-4} directly
	gives the following corollary:
	\begin{corollary}\label{cor:3-1}
		For $N=4$, we have
		\[
		\Theta(s,\lambda)<-1<0.
		\]
		Hence the $4$ dimensional $s$-minimal Lawson cone is unstable.
	\end{corollary}
	
	\begin{proposition}\label{prop:3-3}
		Let $d=(N-1)/2$, $\eta=(1+s)/2$, $r=(1-s)/2$, and
		\[
		\kappa_N(s)=\frac{\Gamma(d)\Gamma(\eta)}{\Gamma(C)^2},
		\qquad f(r)=-\psi(r)-\gamma,
		\qquad
		S=\sum_{k=1}^\infty\frac{(C)_k^2}{(d)_k k!\,k}.
		\]
		\begin{enumerate}
			\item If $D\geq0$, we have
			\[
			\Theta\leq-1+DS,\qquad S\leq\kappa_N(s)f(r).
			\]
			Consequently, for $N=3$ and $N=5$, we have
			$DS<1$.
			\item If $D\leq0$, by Lemma~\ref{lem:2-4}, we have
			$\Theta\leq-1$.
		\end{enumerate}
		Finally, $\Theta<0$ for $N=3,5$ throughout $0<s<1$.
	\end{proposition}
	
	\begin{proof}
		Throughout this proof, $M_{2k}$ and $\Theta$ are evaluated along
		the minimal branch. We first establish the scalar-series estimate.
		Recall that $d+\eta=2C$.
		For $k\geq1$, define $U_k=\frac{(C)_k^2}{(d)_k(\eta)_k}$, and then
		\[
		\frac{U_{k+1}}{U_k}
		=\frac{(k+C)^2}{(k+d)(k+\eta)}
		=1+\frac{(d-\eta)^2}{4(k+d)(k+\eta)}\geq1.
		\]
		Moreover, the gamma-ratio asymptotics give
		\[
		\lim_{k\to\infty}U_k
		=\frac{\Gamma(d)\Gamma(\eta)}{\Gamma(C)^2}
		=\kappa_N(s).
		\]
		Consequently, $U_k\leq\kappa_N(s)$. It follows that
		\[
		\begin{split}
			S
			&=\sum_{k=1}^\infty
			U_k\frac{(\eta)_k}{k!\,k}
			\leq\kappa_N(s)
			\sum_{k=1}^\infty\frac{(\eta)_k}{k!\,k}.
		\end{split}
		\]
		Expanding $(1-t)^{-\eta}$ and integrating its nonnegative terms,
		we obtain
		\[
		\begin{split}
			\sum_{k=1}^\infty\frac{(\eta)_k}{k!\,k}
			&=\int_0^1\frac{(1-t)^{-\eta}-1}{t}\,dt
			=\int_0^1\frac{u^{r-1}-1}{1-u}\,du
			=-\psi(r)-\gamma=f(r).
		\end{split}
		\]
		Here we used $u=1-t$ and the standard digamma integral
		\cite[Eq.~5.9.16]{DLMF}. In particular,
		\begin{equation}\label{eqn:3-7}
			S\leq\kappa_N(s)f(r).
		\end{equation}
		
		We also record elementary bounds for $f$ and $\psi'$ that will
		be used below. The digamma series gives
		\[
		f(r)=\frac1r-1
		+(1-r)\sum_{j=1}^\infty
		\frac1{(j+r)(j+1)}.
		\]
		Since
		\[
		0<\sum_{j=1}^\infty\frac1{(j+r)(j+1)}
		<\sum_{j=1}^\infty\frac1{j(j+1)}=1,
		\]
		we have
		\begin{equation}\label{eqn:3-8}
			\frac1r-1\leq f(r)\leq\frac1r-r,
			\qquad 0<r<1.
		\end{equation}
		Furthermore, the series for the trigamma function and comparison
		with an integral yield
		\[
		\psi'(r)=\frac1{r^2}+\sum_{j=1}^\infty\frac1{(j+r)^2}
		\leq\frac1{r^2}+\int_0^\infty\frac{dx}{(x+r)^2}
		=\frac1{r^2}+\frac1r.
		\]
		
		Next, differentiating $\kappa_N$ gives
		\begin{equation}\label{eqn:3-9}
			\frac{d}{ds}\log\kappa_N(s)
			=\frac12\bigl(\psi(\eta)-\psi(C)\bigr)<0,
		\end{equation}
		since $C-\eta=(N-2-s)/4>0$ and $\psi'>0$. Thus
		$\kappa_N(s)\leq\kappa_N(0)$.\\
		
		Suppose now that $D\geq0$. By Proposition~\ref{prop:3-2} and
		Lemma~\ref{lem:2-4}(b), we have
		\[
		\begin{split}
			\Theta
			&=-1+\sum_{k=1}^\infty
			\frac{(C)_k^2}{k!(1/2)_k}
			M_{2k}(R_k-1)
			\leq-1+
			D\sum_{k=1}^\infty
			\frac{(C)_k^2}{(d)_k k!\,k}
			=-1+DS.
		\end{split}
		\]
		This proves the first inequality in part~(1).\\
		
		For $N=3,5$, the roots of $D(s)=0$ are $\tau_N=N-2\sqrt{2N-4},
		\qquad N+2\sqrt{2N-4}$.
		The larger root exceeds one, and $D'(s)=(s-N)/8<0$ on $(0,1)$.
		Thus $D\geq0$ precisely for $0\leq s\leq\tau_N$, where $\tau_3=3-2\sqrt2,\ \tau_5=5-2\sqrt6,
		\ D\leq\frac1{16}$.
		For $N=3$, we have
		\[
		r\geq\frac{1-\tau_3}{2}=\sqrt2-1>\frac25.
		\]
		For $N=5$, using $\sqrt6>12/5$, we have
		$\tau_5<1/5$, and hence $r>2/5$ as well. In both dimensions, by
		\eqref{eqn:3-8}, we have
		\[
		f(r)\leq\frac1r-r<\frac{21}{10}.
		\]
		When $N=3$, the monotonicity of $\kappa_N$ and
		$\kappa_3(0)=\sqrt\pi/\Gamma(3/4)^2$ give
		\[
		\kappa_3(s)\leq\kappa_3(0)<2.
		\]
		Indeed, by convexity of $\log\Gamma$ and its tangent at $1$,
		\[
		\log\Gamma(3/4)
		\geq\log\Gamma(1)-\frac14\psi(1)
		=\frac{\gamma}{4}>0,
		\]
		so $\Gamma(3/4)>1$, while $\sqrt\pi<2$. Therefore,
		\[
		DS\leq D\kappa_3(s)f(r)
		<\frac1{16}\cdot2\cdot\frac{21}{10}
		=\frac{21}{80}<1.
		\]
		Similarly, when $N=5$, we have
		\[
		\kappa_5(s)\leq\kappa_5(0)
		=\frac{\sqrt\pi}{\Gamma(5/4)^2}
		<\frac52,
		\]
		where we used $\Gamma(5/4)>9/10$ from
		Lemma~\ref{lem:B-2} and $\sqrt\pi<2$. Consequently,
		\[
		DS\leq D\kappa_5(s)f(r)
		<\frac1{16}\cdot\frac52\cdot\frac{21}{10}
		=\frac{21}{64}<1.
		\]
		This proves the numerical assertions in part~(1).\\
		
		Finally, if $D\leq0$, Lemma~\ref{lem:2-4}(a) gives
		$R_k<1$ for every $k\geq1$. Since $a_kM_{2k}\geq0$, we obtain
		$\Theta\leq-1$. Combining the two cases proves part~(2) and the
		final assertion for $N=3,5$.
	\end{proof}
	
	\subsection{Improved estimates and instability for $N=6$}\label{subsec:3-2}
	
	We note that the arguments above are not sufficient for $N=6$, since the upper bounds are too rough. Instead, we precisely estimate the first term in the series for small $s$, which ultimately yields the desired bound for $N=6$.
	
	\begin{proposition}\label{prop:3-4}
		For $N=6$, let $d=\frac52,\
		\eta=\frac{1+s}{2},\ r=\frac{1-s}{2},
		\ \tau_6=6-4\sqrt2$, and
		\[
		\kappa_6(s)=\frac{\Gamma(5/2)\Gamma(\eta)}{\Gamma(C)^2},
		\qquad
		S=\sum_{k\geq1}\frac{(C)_k^2}{(5/2)_k k!\,k}.
		\]
		Then
		\[
		D\kappa_6(s)f(r)\leq\frac32\log2<\frac{21}{20}.
		\]
		\begin{enumerate}
			\item For $0\leq s\leq1/10$, we have 
			\[
			\kappa_6(s)\eta-\frac{C^2}{d}\geq\frac{1279}{4000},
			\qquad
			\Theta<0.
			\]
			\item For $1/10\leq s\leq\tau_6$, we have
			\[
			DS<1.
			\]
		\end{enumerate}
		Consequently, together with $D\leq0$ for $s\geq\tau_6$, these estimates give
		$\Theta(s,\lambda(s))<0$ for every $0<s<1$.
	\end{proposition}
	
	\begin{proof}
		For $N=6$, recalling the constants in \eqref{eqn:2-20}, $d=\frac52,\ C=\frac{6+s}{4},\
		D=\frac{s^2-12s+4}{16}$.
		The smaller root of $D$ is $\tau_6=6-4\sqrt2$, while the larger
		root is greater than one. Since $D'(s)=(s-6)/8<0$ on $(0,1)$,
		we have $D\geq0$ for $0\leq s\leq\tau_6$ and $D\leq0$ for
		$\tau_6\leq s<1$. By \eqref{eqn:3-9}, $\kappa_6$ is decreasing. The gamma recurrence
		and $\Gamma(1/2)=\sqrt\pi$ give $\kappa_6(0)=3$, and then
		\begin{equation}\label{eqn:3-10}
			\kappa_6(s)\leq3.
		\end{equation}
		
		We first prove the asserted upper bound for $D\kappa_6 f(r)$.
		For $0\leq s<\tau_6$, using \eqref{eqn:3-8} and the trigamma
		estimate established above, we obtain
		\[
		\frac{d}{ds}\log f(r)
		=\frac{\psi'(r)}{2f(r)}
		\leq\frac{1+r}{2r(1-r)}.
		\]
		On the other hand, substituting $s=1-2r$ into $D$ gives
		\[
		-\frac{D'}{D}
		=\frac{2(5+2r)}{4r^2+20r-7}.
		\]
		Since $4r^2+20r-7=16D>0$ and $0<r\leq1/2$, we have
		\[
		\frac{1+r}{2r(1-r)}
		-\frac{2(5+2r)}{4r^2+20r-7}
		=
		\frac{(2r-1)(6r^2+21r+7)}
		{2r(1-r)(4r^2+20r-7)}
		\leq0.
		\]
		Therefore $D(s)f(r(s))$ is nonincreasing on $[0,\tau_6)$.
		Since $D(0)=1/4$ and $f(1/2)=2\log2$, it follows that
		\[
		D(s)f(r(s))\leq\frac12\log2.
		\]
		Combining this with \eqref{eqn:3-10}, and using
		$\log2<7/10$ from Lemma~\ref{lem:B-1}, we conclude that
		\begin{equation}\label{eqn:3-11}
			D\kappa_6(s)f(r)
			\leq\frac32\log2<\frac{21}{20}.
		\end{equation}
		For $s\geq\tau_6$, the same upper bound is immediate since $D\leq0$.
		
		We next retain the first term of $S$. From the definition of $U_k$
		in the proof of Proposition~\ref{prop:3-3}, we have
		\[
		S=\sum_{k=1}^\infty
		U_k\frac{(\eta)_k}{k!\,k}.
		\]
		Using $U_k\leq\kappa_6(s)$ for $k\geq2$ and
		$U_1\eta=C^2/d$, we obtain
		\begin{equation}\label{eqn:3-12}
			S\leq\kappa_6(s)f(r)
			-\left(\kappa_6(s)\eta-\frac{C^2}{d}\right).
		\end{equation}
		In particular, since $D\geq0$ on $[0,\tau_6]$, the estimates
		of Proposition~\ref{prop:3-3} give
		\[
		\Theta\leq-1+D\left[
		\kappa_6(s)f(r)
		-\left(\kappa_6(s)\eta-\frac{C^2}{d}\right)\right].
		\]
		
		Now, we separate two ranges:
		
		\smallskip
		\noindent\textit{The range $1/10\leq s\leq\tau_6$.}
		By the monotonicity of $Df$ proved above,
		\[
		D(s)f(r(s))
		\leq D(1/10)f(9/20).
		\]
		Here $D(1/10)=\frac{281}{1600}$ and $
		f(9/20)\leq\frac{319}{180}$,
		where we used \eqref{eqn:3-8}. Together with
		\eqref{eqn:3-10} and $S\leq\kappa_6f(r)$, this yields
		\[
		DS\leq3\cdot\frac{281}{1600}\cdot\frac{319}{180}
		=\frac{268917}{288000}<1.
		\]
		Thus $\Theta<0$ throughout this range.
		
		\smallskip
		\noindent\textit{The range $0\leq s\leq1/10$.}
		We first establish a lower bound for $\kappa_6$. Since
		$\eta\geq1/2$ and $C\leq61/40<2$, the monotonicity of $\psi$
		and the special values $\psi(1/2)=-\gamma-2\log2,\
		\psi(2)=1-\gamma$
		give
		\[
		\frac{d}{ds}\log\kappa_6(s)
		=\frac12(\psi(\eta)-\psi(C))
		\geq\frac12(\psi(1/2)-\psi(2))
		=-\frac12-\log2>-\frac65.
		\]
		Integrating from $0$ to $s$ and using $\kappa_6(0)=3$, we obtain
		\[
		\kappa_6(s)\geq3e^{-6s/5}
		\geq3e^{-3/25}
		\geq3\left(1-\frac3{25}\right)
		=\frac{66}{25}>\frac52.
		\]
		Moreover, $D(s)\geq D(1/10)=\frac{281}{1600},
		\ \eta\geq\frac12$, and $C\leq\frac{61}{40}$. It follows that
		\[
		\begin{split}
			\kappa_6(s)\eta-\frac{C^2}{d}
			&\geq\frac54-\frac{(61/40)^2}{5/2}
			=\frac{1279}{4000}.
		\end{split}
		\]
		Combining this estimate with \eqref{eqn:3-11} and
		\eqref{eqn:3-12}, we finally obtain
		\[
		\begin{split}
			\Theta
			&\leq-1+\frac{21}{20}
			-\frac{281}{1600}\frac{1279}{4000}
			=-\frac{39399}{6400000}<0.
		\end{split}
		\]
		Finally, for $s\geq\tau_6$, we have $D\leq0$, and
		Lemma~\ref{lem:2-4}(a) gives $\Theta\leq-1$.
	\end{proof}

	\section{Stability for higher dimensions}\label{sec:4}
	
	In this section, we prove \textit{strict stability} for $N\geq8$, namely,
	\begin{proposition}\label{prop:4-1}
		Let $m,n\geq1$, $N=m+n\geq8$, and $0<s<1$. The minimal Lawson cone
		is strictly stable, equivalently, $\Theta>0.$
	\end{proposition}
	
	Unlike in the previous section, we shall show the opposite bounds for the geometric part $M_{2k}$. Then, similarly, we may deduce the positivity for $\Theta$, while these estimates are not enough for $N=8$. Thus, we shall then improve the estimates later.
	
	\subsection{Stability for $N\geq9$}\label{subsec:4-1}
	
	First, we show this for $N\geq9$. For $d>0$, set
	\[
	b_k(d)=\frac{(1/2)_k}{(d)_k},\qquad
	S_d(s)=-1+\sum_{k=1}^\infty
	\frac{(C)_k^2}{k!(d)_k}(R_k-1),
	\]
	which admits an explicit formula in terms of Gamma functions:
	
	\begin{lemma}\label{lem:4-1}
		If $N\geq8$, $d>A$, and $-1<d-2C<0$, then
		\begin{equation}\label{eqn:4-1}
			\begin{split}
				S_d(s)=\Gamma(d)\Gamma(d-2C)
				\left\{
				\frac{\Gamma(A+1)\Gamma(B+1)}
				{\Gamma(C)^2\Gamma(d-A)\Gamma(d-B)}
				-\frac1{\Gamma(d-C)^2}
				\right\}.
			\end{split}
		\end{equation}
		The defining series converges absolutely.
	\end{lemma}
	
	\begin{proof}
		Put $\delta=d-2C\in(-1,0)$ and $v_k=\frac{(C)_k^2}{k!(d)_k}.$
		By the gamma-ratio asymptotic and \eqref{eqn:2-31},
		\[
		v_k=
		\frac{\Gamma(d)}{\Gamma(C)^2}
		\frac{\Gamma(k+C)}{\Gamma(k+1)}
		\frac{\Gamma(k+C)}{\Gamma(k+d)}
		=O(k^{-1-\delta}),
		\]
		and then $v_k(R_k-1)=O(k^{-2-\delta}).$ Since $2+\delta>1$, the defining series converges absolutely.
		
		We first introduce the regularized sum
		\[
		S_{d,x}(s)=-1+\sum_{k=1}^\infty
		v_k(R_k-1)x^k,\qquad 0<x<1.
		\]
		For the terms involving $R_k$, we have
		\[
		\frac{(C)_k^2R_k}{k!(d)_k}
		=
		\frac{\Gamma(A+1)\Gamma(B+1)}
		{d\Gamma(C)^2}
		\frac{(A+1)_{k-1}(B+1)_{k-1}}
		{(k-1)!(d+1)_{k-1}}.
		\]
		Consequently,
		\begin{align*}
			S_{d,x}(s)
			={}&-{}_2F_1(C,C;d;x)
			+\frac{\Gamma(A+1)\Gamma(B+1)}
			{d\Gamma(C)^2}
			x\,{}_2F_1(A+1,B+1;d+1;x).
		\end{align*}
		
		We now let $x\uparrow1$. Set $y=1-x$. For
		$c'-a'-b'=\delta\in(-1,0)$, the connection formula
		\cite[Eq.~15.8.4]{DLMF} gives
		\[
		{}_2F_1(a',b';c';1-y)
		=U(1+O(y))+Vy^\delta(1+O(y)),
		\]
		where
		\[
		U=\frac{\Gamma(c')\Gamma(\delta)}
		{\Gamma(c'-a')\Gamma(c'-b')},
		\qquad
		V=\frac{\Gamma(c')\Gamma(-\delta)}
		{\Gamma(a')\Gamma(b')}.
		\]
		
		Both hypergeometric functions above have the same exponent $\delta$,
		since $A+B+1=2C$. Moreover, $d>A>C>B>0$, so all the gamma factors
		in their connection formulas are well-defined.
		
		For the second hypergeometric function, after multiplication by its
		prefactor, the coefficient of the singular term is
		\[
		\frac{\Gamma(A+1)\Gamma(B+1)}
		{d\Gamma(C)^2}
		\frac{\Gamma(d+1)\Gamma(-\delta)}
		{\Gamma(A+1)\Gamma(B+1)}
		=
		\frac{\Gamma(d)\Gamma(-\delta)}{\Gamma(C)^2}.
		\]
		This is exactly the singular coefficient of the first
		hypergeometric function. Hence the singular terms cancel:
		\[
		V_0y^\delta\bigl[(1-y)(1+O(y))-(1+O(y))\bigr]
		=O(y^{1+\delta})\longrightarrow0.
		\]
		
		The remaining regular terms give
		\[
		\lim_{x\uparrow1}S_{d,x}(s)
		=
		\Gamma(d)\Gamma(\delta)
		\left\{
		\frac{\Gamma(A+1)\Gamma(B+1)}
		{\Gamma(C)^2\Gamma(d-A)\Gamma(d-B)}
		-\frac1{\Gamma(d-C)^2}
		\right\}.
		\]
		By absolute convergence, the left-hand side equals $S_d(s)$.
		This proves \eqref{eqn:4-1}.
	\end{proof}
	
	Next, we present a recurrence, which will be used to obtain an upper bound for $S_d$, which is due to the recursive Sidelnikov-Welch inequality, as in the proof.
	
	\begin{lemma}\label{lem:4-2}
		Let $\mu$ be a probability measure on $\mathbb S^{N-1}$ and set
		\[
		m_{2k}=\iint_{\mathbb S^{N-1}\times\mathbb S^{N-1}}
		(x\cdot y)^{2k}\,d\mu(x)d\mu(y),\qquad m_0=1.
		\]
		Then
		\begin{equation}\label{eqn:4-2}
			m_{2k}\geq\frac{2k-1}{N+2k-2}m_{2k-2}
			\qquad(k\geq1).
		\end{equation}
		Consequently, $m_{2k}/b_k(N/2)$ is nondecreasing and at least one.
		For normalized area measure on the link $\Lambda$, we have
		$m_{2k}=M_{2k}$.
	\end{lemma}
	
	\begin{proof}
		For $J$ unit vectors $x_1,\ldots,x_J\in\mathbb R^N$, define
		\[
		F_j=\frac1{J^2}\sum_{i,h=1}^J(x_i\cdot x_h)^{2j},
		\qquad F_0=1.
		\]
		The recursive Sidelnikov-Welch inequality in \cite[Theorem~2.5, Eq.~(21)]{DL2026}, applied to real
		vectors with weights $1/J$, gives
		\[
		F_k\geq\frac{2k-1}{N+2k-2}F_{k-1}.
		\]
		We integrate this inequality over $(\mathbb S^{N-1})^J$
		against the product measure $\mu^{\otimes J}$.
		
		There are $J$ diagonal terms equal to one and $J(J-1)$ off-diagonal
		terms. Each off-diagonal term has integral $m_{2j}$. Therefore,
		\[
		\int F_j\,d\mu^{\otimes J}
		=\frac1J+\left(1-\frac1J\right)m_{2j}.
		\]
		Letting $J\to\infty$ yields
		\[
		m_{2k}\geq\frac{2k-1}{N+2k-2}m_{2k-2}.
		\]
		
		On the other hand,
		\[
		\frac{b_k(N/2)}{b_{k-1}(N/2)}
		=\frac{2k-1}{N+2k-2}.
		\]
		Since $m_0=b_0(N/2)=1$, the quotient
		$m_{2k}/b_k(N/2)$ is nondecreasing and at least one.
		
		Finally, let $\mu$ be the normalized area measure on $\Lambda$.
		The group $O(m)\times O(n)$ acts transitively on $\Lambda$ and
		preserves $\mu$. For $x=Up$, with $U\in O(m)\times O(n)$ and
		$p$ the reference point in \eqref{eqn:2-10}, invariance gives
		\[
		\begin{split}
			\int_\Lambda(x\cdot y)^{2k}\,d\mu(y)
			&=\int_\Lambda(Up\cdot U\omega)^{2k}\,d\mu(\omega)
			=\mathcal I_{m,n}[Z^{2k}]
			=M_{2k}.
		\end{split}
		\]
		Integrating once more in $x$ proves $m_{2k}=M_{2k}$.
	\end{proof}
	
	\begin{lemma}\label{lem:4-3}
		For $N\geq9$, put $e_0=-1$ and $e_k=a_k(R_k-1)$ for $k\geq1$.
		The sequence $(e_k)$ has at most one sign change, from nonpositive to
		nonnegative, and its tail is positive. If $m_0=1$, $(m_{2k})$ satisfies
		\eqref{eqn:4-2}, the relevant paired sums converge absolutely, and
		$S_{N/2}(s)>0$, then
		\begin{equation}\label{eqn:4-3}
			\sum_{k=0}^\infty e_km_{2k}\geq S_{N/2}(s)>0.
		\end{equation}
	\end{lemma}
	
	\begin{proof}
		We first establish the sign pattern of $(e_k)$.
		By \eqref{eqn:2-20}, $D'(s)=\frac{s-N}{8}<0.$
		For $N\geq9$, $D(s)>D(1)=\frac{(N-5)^2-8}{16}\geq\frac12.$
		Moreover, Lemma~\ref{lem:2-4} gives $R_{k+1}-R_k
		=R_k\frac{AB-Dk}{k(k+C)^2}.$
		Thus $R_k$ first increases and then decreases, with at most one
		change of monotonicity. Since $R_k\to1$ as $k\to\infty$, its
		strictly decreasing tail must remain above one. It follows that $R_k-1$ has at most one sign change, from
		nonpositive to nonnegative. Since $a_k>0$ and $e_0=-1$,
		the same sign pattern holds for $(e_k)$, and its tail is positive.
		
		We next compare the two moment sequences. Choose $K\geq1$ such that $e_k\leq0$ for $k<K$ and $e_k\geq0$ for $k\ge K$. And set
		Set $q_k=\frac{m_{2k}}{b_k(N/2)}.$ By Lemma~\ref{lem:4-2}, $(q_k)$ is nondecreasing and $q_k\geq1$.
		Hence $q_k-q_K\leq0$ for $k<K$ and $q_k-q_K\ge 0$ for $k\ge K$. Consequently, $ e_k(q_k-q_K)$ are always nonnegative.
		
		Since the relevant paired sums converge absolutely, we may subtract
		them term by term:
		\[
		\sum_{k=0}^\infty e_km_{2k}
		-q_K\sum_{k=0}^\infty e_kb_k(N/2)=
		\sum_{k=0}^\infty
		e_kb_k(N/2)(q_k-q_K)\geq0.
		\]
		By definition, $\sum_{k=0}^\infty e_kb_k(N/2)=S_{N/2}(s)$. 
		Since $q_K\geq1$ and $S_{N/2}(s)>0$, we finally obtain
		\[
		\sum_{k=0}^\infty e_km_{2k}
		\geq q_KS_{N/2}(s)
		\geq S_{N/2}(s)>0.
		\]
		This proves the lemma.
	\end{proof}
	
	Finally, we have:
	
	\begin{proposition}\label{prop:4-2}
		For $N\geq9$ and $0<s<1$, every minimal Lawson cone satisfies
		\begin{equation}\label{eqn:4-4}
			\Delta_s\geq
			\frac{\Gamma(C)^2}{2\Gamma(2C)}
			\frac{\Gamma(N/2)|\Gamma(-s/2)|}
			{\Gamma((N-s)/4)^2}
			\left[1-\left(\frac{35}{36}\right)^s\right]>0.
		\end{equation}
		Hence, they are all strictly stable.
	\end{proposition}
	
	\begin{proof}
		We apply Lemma~\ref{lem:4-1} with $d=N/2$. Its hypotheses hold
		because $d-A=1,\ d-2C=-\frac s2\in(-1,0).$
		Put $ u=\frac{N-s}{4}.$
		Using \eqref{eqn:4-1}, we obtain
		\[
		S_{N/2}(s)
		=
		\frac{\Gamma(N/2)|\Gamma(-s/2)|}{\Gamma(u)^2}
		\bigl(1-F_N(s)\bigr),
		\]
		where
		\begin{equation}\label{eqn:4-9}
			F_N(s)=
			\frac{\Gamma(N/2)\Gamma(1+s/2)\Gamma((N-s)/4)^2}
			{\Gamma((N+s)/4)^2\Gamma((N-s)/2)}.
		\end{equation}
		
		We first show that $F_N$ is decreasing in $N$ and that
		$\log F_N$ is convex in $s$. For $0<u<v$, the trigamma series gives
		\[
		\begin{split}
			\psi'(u)-\psi'(v)
			&=\sum_{j=0}^\infty
			\left(\frac1{(u+j)^2}-\frac1{(v+j)^2}\right)
			=\sum_{j=0}^\infty
			\frac{(v-u)(u+v+2j)}
			{(u+j)^2(v+j)^2}>0.
		\end{split}
		\]
		Therefore,
		\begin{align*}
			\partial_s^2\log F_N
			={}\frac14\left[
			\psi'(1+s/2)-\psi'((N-s)/2)\right]
			+\frac18\left[
			\psi'((N-s)/4)-\psi'((N+s)/4)\right]>0.
		\end{align*}
		Here we used $N\geq9$ and $0<s<1$. For the dependence on $N$, differentiation of
		\eqref{eqn:4-9} gives
		\[
		\begin{split}
			\partial_N\log F_N
			=\frac12\int_0^{s/2}
			\left[
			\psi'\left(\frac{N-s}{2}+t\right)
			-\psi'\left(\frac{N-s}{4}+t\right)
			\right]dt<0.
		\end{split}
		\]
		Thus $F_N(s)\leq F_9(s)$ for $N\geq9$. At the endpoints, $F_9(0)=1,\
		F_9(1)=
		\frac{\Gamma(9/2)\Gamma(3/2)\Gamma(2)^2}
		{\Gamma(5/2)^2\Gamma(4)}
		=\frac{35}{36}.$
		By convexity of $\log F_9$, its graph lies below the chord joining
		these endpoint values:
		\[
		\log F_9(s)
		\leq(1-s)\log F_9(0)+s\log F_9(1)
		=s\log\frac{35}{36}.
		\]
		Consequently,
		\[
		F_N(s)\leq F_9(s)\leq
		\left(\frac{35}{36}\right)^s<1.
		\]
		In particular, $S_{N/2}(s)>0$.
		
		The Lawson moments satisfy the recurrence in Lemma~\ref{lem:4-2}.
		Furthermore, Proposition~\ref{prop:2-3} gives the absolute convergence
		of the paired series. Hence Lemma~\ref{lem:4-3} yields
		\[
		\sum_{k=0}^\infty e_kM_{2k}
		\geq S_{N/2}(s)>0.
		\]
		By \eqref{eqn:2-26},
		\[
		\begin{split}
			\Delta_s
			&=\frac{\Gamma(C)^2}{2\Gamma(2C)}
			\sum_{k=0}^\infty e_kM_{2k}
			\geq
			\frac{\Gamma(C)^2}{2\Gamma(2C)}S_{N/2}(s).
		\end{split}
		\]
		Inserting the lower bound for $1-F_N(s)$ proves
		\eqref{eqn:4-4}.
	\end{proof}
	
	\subsection{Improved estimates and stability for $N=8$}\label{subsec:4-2}
	In fact, the estimates on $F_N(s)<1$ in the proof of Proposition~\ref{prop:4-2} strictly relies on $N\ge 9$; thus, to obtain positivity for $\Theta$ in $N=8$, we shall improve the previous estimates, especially the lower bound for $M_{2k}$; see Proposition~\ref{prop:4-3}. To this end, we put
	\begin{equation}\label{eqn:4-5}
		g_k=b_k(7/2)=\frac{15}{(2k+1)(2k+3)(2k+5)},\qquad
		g(z)=\frac{15}{16}(1-z^2)^2\mathbf1_{(-1,1)}(z).
	\end{equation}
	Here $A=3$, $B=s/2$, and $C=2+s/4$, recalling \eqref{eqn:2-20}. Define
	\[
	w_k(s)=\frac{(C)_k^2}{k!(7/2)_k},\qquad
	S(s)=-1+\sum_{k\geq1}w_k(s)(R_k(s)-1).
	\]
	
	\begin{lemma}\label{lem:4-4}
		For $0<s<1$, we have
		\begin{align}
			S(s)&\geq\frac{12}{5},
			\label{eqn:4-6}\\
			E_-(s)&:=\sum_{\substack{k\geq1\\R_k(s)<1}}
			w_k(s)(R_k(s)-1)>-\frac35.
			\label{eqn:4-7}
		\end{align}
	\end{lemma}
	
	\begin{proof}
		Firstly, we show the lower bound of $S(s)$
		
		Lemma~\ref{lem:4-1} applies with $d=7/2$, since $d-A=\frac12,\
		d-2C=-\frac{1+s}{2}\in(-1,0).$
		It gives $S(s)=P(s)(1-F(s)),$
		where
		\[
		P(s)=
		\frac{\Gamma(7/2)|\Gamma(-(1+s)/2)|}
		{\Gamma(3/2-s/4)^2},\quad F(s)=
		\frac{6\Gamma(1+s/2)\Gamma(3/2-s/4)^2}
		{\sqrt\pi\,\Gamma(7/2-s/2)\Gamma(2+s/4)^2}.
		\]
		Using the Gamma recurrence, we find $F(0)=\frac45$ and $F(1)=\frac{24}{25}.$
		Moreover,
		\begin{align*}
			(\log F)''
			={}&\frac14\left[
			\psi'(1+s/2)-\psi'(7/2-s/2)\right]
			+\frac18\left[
			\psi'(3/2-s/4)-\psi'(2+s/4)\right]>0.
		\end{align*}
		Indeed, the trigamma function is strictly decreasing on $(0,\infty)$.
		Thus $\log F$ is convex, and
		\[
		F(s)\leq
		\left(\frac45\right)^{1-s}
		\left(\frac{24}{25}\right)^s
		\leq\frac45+\frac{4s}{25},
		\]
		where the last inequality follows from the weighted
		arithmetic-geometric mean inequality. Hence $1-F(s)\geq\frac{5-4s}{25}.$
		
		On the other hand, the Gamma recurrence gives
		\[
		P(s)=
		\frac{4\Gamma(7/2)\Gamma(3/2-s/2)}
		{(1-s^2)\Gamma(3/2-s/4)^2}.
		\]
		By convexity of $\log\Gamma$, $ \Gamma(3/2-s/4)^2
		\leq\Gamma(3/2)\Gamma(3/2-s/2).$
		Consequently,
		\[
		P(s)\geq
		\frac{4\Gamma(7/2)}
		{(1-s^2)\Gamma(3/2)}
		=\frac{15}{1-s^2}.
		\]
		Combining the two estimates gives
		\[
		\begin{split}
			S(s)
			&\geq\frac{15(5-4s)}{25(1-s^2)}
			=\frac{12}{5}
			+\frac{3(2s-1)^2}{5(1-s^2)}
			\geq\frac{12}{5}.
		\end{split}
		\]

		Secondly, we show the lower bound for the negative part $E_-$. For fixed $k\geq1$, Lemma~\ref{lem:2-4} gives $\partial_s\log R_k<0$. Meanwhile, $\partial_s\log w_k
		=\frac12\sum_{j=0}^{k-1}\frac1{C+j}>0$.
		Thus, whenever $R_k(s)<1$, we have
		\[
		0<w_k(s)(1-R_k(s))
		\leq w_k(1)(1-R_k(1)).
		\]
		
		At $s=1$, the coefficient recurrence in Lemma~\ref{lem:2-4},
		with $(AB,C,D)=(3/2,9/4,1/16)$, becomes
		\begin{equation}
			\frac{R_{k+1}(1)}{R_k(1)}
			=1+\frac{24-k}{k(4k+9)^2}
			=\frac{8(k+1)(k+3)(2k+1)}
			{k(4k+9)^2}.
		\end{equation}
		By Appendix~\ref{app:A}, we have $ R_1(1)>\frac9{11},$
		and the exact rational recurrence there gives $R_k(1)>1$ for $k\geq12$.
		In particular, the negative part is supported in the first
		eleven indices.
		
		Let $I_s=\{1\leq k\leq11:R_k(s)<1\}.$
		The exact rational bounds in Appendix~\ref{app:A} imply $\sum_{k=1}^{11}t_k(r_k-1)>-\frac35,$
		where $t_k=w_k(1)$ and $R_k(1)>r_k$. Therefore,
		\[
		\begin{split}
			E_-(s)
			&\geq\sum_{k\in I_s}w_k(1)(R_k(1)-1)
			\geq\sum_{k\in I_s}t_k(r_k-1)
			\geq\sum_{k=1}^{11}t_k(r_k-1)>-\frac35.
		\end{split}
		\]
		This proves the lemma.
	\end{proof}

	\begin{proposition}\label{prop:4-3}
		For every minimal Lawson cone with $m+n=8$,
		\begin{equation}\label{eqn:4-8}
			\frac12g_k\leq M_{2k}(\lambda(s))\leq g_k
			\qquad(k\geq0).
		\end{equation}
	\end{proposition}
	
	\begin{proof}
		We interchange the factors when necessary and apply
		Proposition~\ref{prop:2-4}. It is enough to consider the following
		closed intervals:
		\[
		\begin{array}{c|c}
			(m,n)&a=1-b\\\hline
			(4,4)&1/2\\
			(5,3)&[5/8,2/3]\\
			(6,2)&[3/4,5/6]\\
			(7,1)&[7/8,1]
		\end{array}
		\]
		In the density comparisons below, we use Lemma~\ref{lem:2-2}. For $d\geq2$, the first coordinate on $\mathbb S^{d-1}$ has density
		\[
		w_d(z)=
		\frac{\Gamma(d/2)}
		{\sqrt\pi\,\Gamma((d-1)/2)}
		(1-z^2)^{(d-3)/2}\mathbf1_{(-1,1)}(z).
		\]
		We divide the proof into $(4,4),\ (5,3),\ (6,2),\ (7,1)$ four parts.\\
		
		Firstly, we consider $(4,4)$. In this case $a=b=1/2$. The binomial moment formula
		\eqref{eqn:2-32} and the terminating Chu-Vandermonde identity
		\cite[Eq.~15.4.24]{DLMF} give
		\begin{align*}
			M_{2k}
			=\frac{(1/2)_k}{4^k(2)_k}
			{}_2F_1(-k,-k-1;2;1)
			=\frac{(1/2)_k(k+3)_k}{4^k(2)_k^2}
			=\frac{(1/2)_k(3/2)_k}{(2)_k(3)_k},
		\end{align*}
		where we used $(k+3)_k=\frac{(3)_{2k}}{(3)_k}
		=\frac{4^k(3/2)_k(2)_k}{(3)_k}.$
		For $\theta_k=\frac{M_{2k}}{g_k},
		\ g_k=\frac{(1/2)_k}{(7/2)_k},$
		the product formula gives
		\[
		\frac{\theta_{k+1}}{\theta_k}
		=\frac{(k+3/2)(k+7/2)}
		{(k+2)(k+3)}<1.
		\]
		Furthermore, the Gamma-ratio asymptotic gives
		\[
		\theta_k\longrightarrow
		\frac{\Gamma(2)\Gamma(3)}
		{\Gamma(3/2)\Gamma(7/2)}
		=\frac{32}{15\pi}>\frac12.
		\]
		Thus $\frac12g_k\leq M_{2k}\leq g_k.$
		
		Next, we deal with $(5,3)$, where $a\in[5/8,2/3]$
		The coordinate densities are $w_5(u)=\frac34(1-u^2),\
		w_3(v)=\frac12.$
		The density of $Z=au+bv$ is therefore, for $0\leq z\leq1$,
		\[
		f_Z(z)=\frac3{8a^3b}
		\int_{z-b}^{\min\{a,z+b\}}(a^2-x^2)\,dx.
		\]
		Evaluating the integral gives
		\[
		f_Z(z)=
		\begin{cases}
			\displaystyle
			\frac{3a^2-b^2-3z^2}{4a^3},
			&0\leq z\leq c,\\[2mm]
			\displaystyle
			\frac{(1-z)^2(z+3a-1)}{8a^3b},
			&c\leq z\leq1,
		\end{cases}
		\]
		where $c=a-b$. Put $J=3a^2-b^2=2a^2+2a-1.$
		Dividing by $g(z)$ yields
		\[
		\frac{f_Z(z)}{g(z)}
		=
		\begin{cases}
			\displaystyle
			\frac4{15a^3}
			\frac{J-3z^2}{(1-z^2)^2},
			&0\leq z\leq c,\\[3mm]
			\displaystyle
			\frac2{15a^3b}
			\frac{z+3a-1}{(1+z)^2},
			&c\leq z<1.
		\end{cases}
		\]
		Differentiating the two rational factors gives
		\[
		\frac{d}{dz}
		\frac{J-3z^2}{(1-z^2)^2}
		=
		\frac{2z(2J-3-3z^2)}{(1-z^2)^3},\ \frac{d}{dz}
		\frac{z+3a-1}{(1+z)^2}
		=
		\frac{3-6a-z}{(1+z)^3}.
		\]
		For $5/8\leq a\leq2/3$, we have $2J-3\leq-\frac59,\ 3-6a<0.$
		Thus $f_Z/g$ is strictly decreasing on $(0,1)$.
		Since both densities are even and have integral one, we have $ \int_0^1(f_Z-g)\,dz=0.$
		Therefore $f_Z/g$ crosses one exactly once, from above.
		Lemma~\ref{lem:2-2} gives
		\[
		M_{2k}\leq g_k.
		\]
		The lower estimate follows from the same monotonicity:
		\[
		\begin{split}
			\frac{f_Z(z)}{g(z)}
			&\geq\lim_{z\uparrow1}\frac{f_Z(z)}{g(z)}
			=\frac1{10a^2b}
			\geq\frac{27}{40}>\frac12.
		\end{split}
		\]
		Here we used $a^2(1-a)\leq4/27$ on $[5/8,2/3]$.
		Thus $M_{2k}\geq g_k/2$.
		
		Thirdly, we consider the case for $(6,2)$. Put $d=a-b\in[1/2,2/3],\
		x_d=\frac{1+d^2}{2d},
		\ \mu_k=M_{2k}.$
		The finite binomial expansion gives
		\[
		\mu_k=
		2(1/2)_k k!
		\sum_{j=0}^k
		\frac{a^{2j}b^{2(k-j)}}
		{j!(j+2)!(k-j)!^2}.
		\]
		Let $P_k^{(0,2)}$ be the Jacobi polynomial with parameters $0,2$.
		The identities $\frac{d(x_d+1)}2=a^2,\
		\frac{d(x_d-1)}2=b^2$
		and its finite-sum formula \cite[Eq.~18.5.8]{DLMF} give
		\[
		d^kP_k^{(0,2)}(x_d)
		=
		\sum_{j=0}^k
		\binom{k}{j}\binom{k+2}{k-j}
		a^{2j}b^{2(k-j)}.
		\]
		Consequently,
		\begin{equation}\label{eqn:jacobi-moment}
			\mu_k=
			\frac{2(1/2)_k}{k!(k+1)(k+2)}
			d^kP_k^{(0,2)}(x_d).
		\end{equation}
		For $k\geq1$, the Jacobi recurrence
		\cite[Eqs.~18.9.1-18.9.2]{DLMF} reads
		\[
		P_{k+1}^{(0,2)}(x)
		=
		\frac{(2k+3)((k+1)(k+2)x-1)}
		{(k+1)^2(k+3)}P_k^{(0,2)}(x)
		-
		\frac{k(k+2)^2}{(k+1)^2(k+3)}
		P_{k-1}^{(0,2)}(x).
		\]
		Writing $\kappa_k=\frac{2(1/2)_k}{k!(k+1)(k+2)}$ and $\mu_k=\kappa_kd^kP_k^{(0,2)}(x_d),$ we have
		\[
		d\frac{\kappa_{k+1}}{\kappa_k}
		=\frac{d(2k+1)}{2(k+3)},\quad d^2\frac{\kappa_{k+1}}{\kappa_{k-1}}
		=\frac{d^2(2k+1)(2k-1)}
		{4(k+3)(k+2)}.
		\]
		Substitution of $dx_d=(1+d^2)/2$ gives $\mu_{k+1}=\xi_k\mu_k-\eta_k\mu_{k-1},$
		where
		\[\xi_k=
		\frac{(2k+1)(2k+3)
			[(k+1)(k+2)(1+d^2)-2d]}
		{4(k+1)^2(k+3)^2},\ 
		\eta_k=
		\frac{d^2k(k+2)(2k-1)(2k+1)}
		{4(k+1)^2(k+3)^2}>0.\]
		We compare successive moment ratios. Put $t_k=\frac{\mu_k}{\mu_{k-1}}>0,\
		v_k=\frac{g_k}{g_{k-1}}=\frac{2k-1}{2k+5}.$
		Substituting the reference ratios into the recurrence yields
		\[
		v_{k+1}-\xi_k+\frac{\eta_k}{v_k}
		=
		\frac{(2k+1)P_k^{\mathrm{def}}(d)}
		{4(k+1)^2(k+3)^2(2k+7)},
		\]
		where
		\begin{align*}
			P_k^{\mathrm{def}}(d)
			={}&(-1+8d-6d^2)k^2
			+(-7+40d-33d^2)k
			+(-6+42d-42d^2).
		\end{align*}
		The three coefficients, in descending powers of $k$, are concave
		functions of $d$. Their endpoint values on $[1/2,2/3]$ are
		respectively $ (3/2,5/3),\
		(19/4,5),\
		(9/2,10/3).$
		Thus all three coefficients are positive, and $v_{k+1}-\xi_k+\frac{\eta_k}{v_k}>0$. By the second moment formula,
		\[
		t_1=\frac{a^2}{6}+\frac{b^2}{2}
		=\frac{1-d+d^2}{6}
		\leq\frac7{54}<\frac17=v_1.
		\]
		Since $\eta_k>0$, induction gives
		\[t_{k+1}=\xi_k-\frac{\eta_k}{t_k}<\xi_k-\frac{\eta_k}{v_k}<v_{k+1},\]
		from $t_k<v_k$.
		Hence $\theta_k=\mu_k/g_k$ is decreasing from $\theta_0=1$.
		
		To compute its limit, let $p_a$ and $p_b$ be the respective
		densities of $au$ and $bv$. Using the spherical coordinate
		densities, as $h\downarrow0$,
		\begin{align*}
			p_a(a-h)
			=\frac{8}{3\pi a}
			\left(\frac{2h}{a}-\frac{h^2}{a^2}\right)^{3/2}
			=\frac{8\,2^{3/2}}{3\pi a^{5/2}}
			h^{3/2}(1+O(h)),\\
			p_b(b-h)
			=\frac1{\pi b}
			\left(\frac{2h}{b}-\frac{h^2}{b^2}\right)^{-1/2}
			=\frac1{\pi\sqrt{2b}}
			h^{-1/2}(1+O(h)).
		\end{align*}
		In the convolution, put $h=tr$. The relative errors are uniformly
		$O(t)$ for $0<r<1$. Thus
		\begin{align*}
			f_Z(1-t)
			=\int_0^t p_a(a-h)p_b(b-t+h)\,dh
			=\frac{16t^2(1+O(t))}
			{3\pi^2a^{5/2}b^{1/2}}
			\int_0^1r^{3/2}(1-r)^{-1/2}\,dr
			=\frac{2t^2(1+O(t))}
			{\pi a^{5/2}b^{1/2}},
		\end{align*}
		where $\mathrm B(5/2,1/2)=3\pi/8$.
		Also, $g(1-t)=\frac{15}{4}t^2(1+O(t)).$
		
		For either $p=f_Z$ or $p=g$, write $p(1-t)=Lt^2(1+O(t))$. With $z=e^{-u}$, the even moment becomes
		\[
		2\int_0^1z^{2k}p(z)\,dz
		=2\int_0^\infty e^{-(2k+1)u}p(e^{-u})\,du.
		\]
		Watson's lemma \cite[Eq.~2.3.8]{DLMF} gives
		\[
		2\int_0^1z^{2k}p(z)\,dz
		\sim\frac{2L\Gamma(3)}{(2k+1)^3}.
		\]
		Indeed, the local remainder is $O(u^3)$, whose Laplace integral
		is $O((2k+1)^{-4})$, while the contribution away from $u=0$
		is exponentially small.
		
		The ratio of the two leading coefficients and the monotonicity
		of $\theta_k$ imply
		\[
		\begin{split}
			\theta_k
			\geq\lim_{j\to\infty}\theta_j
			=\frac8{15\pi a^{5/2}b^{1/2}}
			\geq\frac{576}{125\pi\sqrt5}>\frac12.
		\end{split}
		\]
		Here $a^5(1-a)$ is increasing on $[3/4,5/6]$, and we used
		$\pi<4$ and $\sqrt5<9/4$ in the last inequality.
		This proves both moment bounds for $(6,2)$.
		
		Finally, we consider the case for $(7,1)$. Here $v=\pm1$ with equal probability. The evenness of $w_7$ gives
		\[
		\begin{split}
			M_{2k}
			&=\frac12\int_{-1}^1
			\bigl[(au+b)^{2k}+(au-b)^{2k}\bigr]w_7(u)\,du
			=\int_{-1}^1(au+b)^{2k}w_7(u)\,du.
		\end{split}
		\]
		For $0\leq u\leq1$, we have $au+b-u=b(1-u)\geq0.$
		Therefore,
		\[
		M_{2k}\geq\int_0^1u^{2k}w_7(u)\,du
		=\frac12g_k.
		\]
		
		Write $M_{2k}(b)$ to indicate the dependence on $b$.
		Since $au+b=u+b(1-u)$ is affine in $b$, its even power is convex
		and so is its integral. For $0\leq b\leq1/8$, convexity gives
		\[
		M_{2k}(b)
		\leq(1-8b)M_{2k}(0)+8bM_{2k}(1/8).
		\]
		At $b=0$, the moment equals $g_k$. It remains to prove the upper
		bound at $b=1/8$, where $a=7/8$. The density of $Z$ is
		\[
		f_Z(z)=\frac1{2a}
		\left[
		g\left(\frac{z-b}{a}\right)
		+g\left(\frac{z+b}{a}\right)
		\right].
		\]
		Since $w_7=g$, the ratio $f_Z/g$ is
		\[
		\varrho(z)=
		\begin{cases}
			\displaystyle
			\frac{(3/4-z^2)^2+z^2/16}
			{a^5(1-z^2)^2},
			&0\leq z\leq3/4,\\[3mm]
			\displaystyle
			\frac1{2a^5}
			\left(\frac{z+3/4}{1+z}\right)^2,
			&3/4\leq z<1.
		\end{cases}
		\]
		On the first interval, $\varrho'(z)
		=\frac{z(9z^2-5)}
		{8a^5(1-z^2)^3}.$ And on the second interval, the derivative of
		$(z+3/4)/(1+z)$ is positive.
		The two expressions agree at $z=3/4$. Thus $\varrho$ decreases
		until $z=\sqrt5/3$ and then increases. Moreover, $\varrho(0)=\frac{18432}{16807}>1,\ 
		\varrho(1-)=\frac{256}{343}<1.$
		The tail is increasing and remains below one, so the central
		minimum is also below one. Hence $\varrho$ crosses one exactly
		once, from above. Lemma~\ref{lem:2-2} gives
		\[
		M_{2k}(1/8)\leq g_k.
		\]
		The convexity bound then yields $M_{2k}(b)\leq g_k$ throughout
		$[0,1/8]$.
	\end{proof}
	
	\begin{corollary}\label{cor:4-1}
		The estimates above imply
		\[
		\Theta(s,\lambda(s))>\frac25>0
		\qquad(0<s<1).
		\]
	\end{corollary}
	
	\begin{proof}
		Set $\theta_k=\frac{M_{2k}(\lambda(s))}{g_k}.$
		By Proposition~\ref{prop:4-3}, we have
		$\frac12\leq\theta_k\leq1$.
		Using the absolute convergence of the paired series, we split
		according to the sign of $R_k(s)-1$ and obtain
		\begin{align*}
			\Theta(s,\lambda(s))
			&=-1+\sum_{k\geq1}\theta_kw_k(s)(R_k(s)-1)\\
			&\geq -1
			+\frac12\sum_{\substack{k\geq1\\R_k(s)\geq1}}
			w_k(s)(R_k(s)-1)
			+\sum_{\substack{k\geq1\\R_k(s)<1}}
			w_k(s)(R_k(s)-1)\\
			&=\frac12(S(s)-1)+\frac12 E_-(s)>\frac25.
		\end{align*}
		This proves the assertion.
	\end{proof}

	\section{Transition exponent for $N=2$}\label{sec:5}
	
	In the following two sections, we deduce the unique transition exponents for dimensions $N=2,7$ by a similar philosophy, namely, by showing the \textit{monotonicity} of the derivative of the (normalized) Hardy gap. In this section, we show that $H-A_0^2$ increases with respect to $s$, with negative and positive limits as $s\searrow0^+$ and $s\nearrow1^-$, respectively.
	
	\begin{proposition}\label{prop:5-1}
		For $0<s<1$, let
		\[
		\Sigma=\{x\in\mathbb R^2:x_1x_2=0\},\qquad
		E=\{x\in\mathbb R^2:x_1x_2>0\}.
		\]
		We have
		\begin{equation}\label{eqn:5-1}
			H(s)-A_0^2(s)=
			\left(\sec\frac{\pi s}{2}-1\right)
			\EulerBeta\left(1+\frac s2,1+\frac s2\right)
			-\frac2{1+s}
			-\EulerBeta\left(\frac{2+s}{4},\frac{2+s}{4}\right),
		\end{equation}
		which is continuous and strictly increasing on $(0,1)$, with a unique
		zero $s_2\in(0,1)$. Consequently, $\Sigma$ is strictly unstable for
		$s<s_2$ and stable for $s\geq s_2$.
	\end{proposition}
	
	We now present the proof of the proposition above, while the two limits will be postponed to the next lemma.
	\begin{proof}
		Put $a=s/2\in(0,1/2)$ and denote the right-hand side of
		\eqref{eqn:5-1} by $D_2(s)$. We show the explicit formula \eqref{eqn:5-1} and then establish its strict monotonicity.
		
		The one-dimensional formula of Frank and Seiringer
		\cite[Lemma~3.1 and Eqs.~(1.4)-(1.5), arXiv version]{FrankSeiringer2008},
		with $p=2$ and Sobolev exponent $\sigma=1/2+a$, gives the following
		representation of the first term in \eqref{eqn:5-1}:
		\begin{equation}\label{eqn:5-2}
			\begin{split}
				J(a)
				&:=
				\EulerBeta(1+a,1+a)(\sec(\pi a)-1)
				=\int_0^1(1-t^a)^2
				\left((1-t)^{-2-2a}+(1+t)^{-2-2a}\right)\,dt.
			\end{split}
		\end{equation}
		Indeed, the ground state in their formula is $|t|^a$; evaluating
		at the unit point and splitting the integral into the positive and
		negative half-lines gives \eqref{eqn:5-2}.
		
		For $0<t<1$, define $h_\pm(a,t)=\frac{1-t^a}{(1\pm t)^{1+a}}.$
		The integrand in \eqref{eqn:5-2} is $h_-^2+h_+^2$. We have
		\[
		\partial_a\log h_-(a,t)
		=\frac{(-\log t)t^a}{1-t^a}-\log(1-t)>0.
		\]
		Similarly,
		\[
		\partial_a\log h_+(a,t)
		=\frac{(-\log t)t^a}{1-t^a}-\log(1+t).
		\]
		Since $t^a\geq t$ and $-\log t\geq1-t$, we obtain
		\[
		\frac{(-\log t)t^a}{1-t^a}\geq t.
		\]
		Together with $t>\log(1+t)$, this gives $\partial_a\log h_+(a,t)>0.$
		Therefore both $h_-$ and $h_+$ strictly increase with respect to $a$.
		By \eqref{eqn:5-2}, $J(a)$ is strictly increasing.
		
		On the other hand, the beta integral gives
		\[
		\EulerBeta\left(\frac{1+a}{2},\frac{1+a}{2}\right)
		=
		2\int_0^\infty
		\frac1{1+r^2}
		\left(\frac r{1+r^2}\right)^a\,dr.
		\]
		Since $0<\frac r{1+r^2}\leq\frac12<1,$ this beta function is strictly decreasing in $a$. Clearly,
		$2/(1+2a)$ is also strictly decreasing. Consequently,
		\[
		H(s)-A_0^2(s)
		=J(a)-\frac2{1+2a}
		-\EulerBeta\left(\frac{1+a}{2},\frac{1+a}{2}\right)
		\]
		is strictly increasing in $a$, and hence in $s$. On the other hand, the beta-function expression \eqref{eqn:5-1} also shows that
		$D_2$ is continuous on $(0,1)$.
		
		Finally, the uniqueness of the zero is due to the next lemma.
	\end{proof}

	\begin{lemma}\label{lem:5-1}
		The following limits hold:
		\[
		\lim_{s\downarrow0}\bigl(H(s)-A_0^2(s)\bigr)=-(2+\pi),
		\qquad
		\lim_{s\uparrow1}(1-s)\bigl(H(s)-A_0^2(s)\bigr)=\frac14.
		\]
	\end{lemma}
	
	\begin{proof}
		The first limit follows directly from \eqref{eqn:5-1}, using $\EulerBeta(1,1)=1,\qquad
		\EulerBeta\left(\frac12,\frac12\right)=\pi.$
		Indeed,
		\[
		\lim_{s\downarrow0}
		\left(\sec\frac{\pi s}{2}-1\right)
		\EulerBeta\left(1+\frac s2,1+\frac s2\right)=0,
		\]
		and therefore $ \lim_{s\downarrow0}(H(s)-A_0^2(s))=-2-\pi.$
		
		For the second limit, put $h=1-s$. As $h\downarrow0$,
		\[
		\sec\frac{\pi s}{2}
		=\frac1{\sin(\pi h/2)}
		=\frac2{\pi h}+O(h).
		\]
		Moreover, by smoothness of the beta function,
		\[
		\EulerBeta\left(1+\frac s2,1+\frac s2\right)
		=\EulerBeta\left(\frac32,\frac32\right)+O(h)
		=\frac\pi8+O(h).
		\]
		Consequently,
		\[
		\left(\sec\frac{\pi s}{2}-1\right)
		\EulerBeta\left(1+\frac s2,1+\frac s2\right)
		=\frac1{4h}+O(1).
		\]
		The remaining terms in \eqref{eqn:5-1} stay bounded as $s\uparrow1$.
		It follows that
		\[
		H(s)-A_0^2(s)
		=\frac1{4(1-s)}+O(1),
		\]
		and hence $\lim_{s\uparrow1}(1-s)
		\bigl(H(s)-A_0^2(s)\bigr)=\frac14.$
	\end{proof}

	\section{Transition exponent for $N=7$}\label{sec:6}
	
	In this section, we prove the following proposition:
	\begin{proposition}\label{prop:6-1}
		For each $(m,n)=(4,3),(5,2),(6,1)$ and $0<s<1$, let $\Sigma_s$ be the
		unique minimal Lawson cone in $\mathbb R^7$. The normalized Hardy gap
		$\Delta_s$ has a unique zero
		\[
		\sigma_{m,n}\in(0,s_*),
		\]
		where $s_*=7-2\sqrt{10}$. Consequently, $\Sigma_s$ is stable for
		$s\leq \sigma_{m,n}$ and unstable for $s>\sigma_{m,n}$.
	\end{proposition}
	
	The proof strategy is to use Proposition~\ref{prop:2-2} and establish
	the positivity of $G_s$ and $\Phi_\lambda$, and the negativity of
	$\Theta_s$; these will be proved in the following two subsections,
	respectively.
	
	\subsection{Estimates I: Bessel comparison}\label{subsec:6-1}
	
	First, in this subsection, we show that $G_s,\Phi_\lambda>0$ using
	a single-crossing argument similar to that in the $N=2$ case.
	The minimal apertures lie in the following strips:
	\begin{equation}\label{eqn:6-1}
		\begin{array}{c|c}
			(m,n)&\lambda(s)\\ \hline
			(4,3)&[2/5,3/7]\\
			(5,2)&[1/5,2/7]\\
			(6,1)&(0,1/7]
		\end{array}
	\end{equation}
	
	For $x>0$ and real $\nu$, let
	\begin{equation}\label{eqn:6-2}
		K_\nu(x)=\int_0^\infty e^{-x\cosh t}\cosh(\nu t)\,dt.
	\end{equation}
	For $2\leq\beta\leq5/2$, define
	\begin{equation}\label{eqn:6-3}
		h_\beta(x)=\frac{x\{K_{\beta-1}(x)-K_0(x)\}}{K_\beta(x)}.
	\end{equation}
	
	\begin{lemma}\label{lem:6-1}
		For $2\leq\beta\leq5/2$, $h_\beta$ is strictly increasing on
		$(0,\infty)$ and
		\[
		\lim_{x\searrow0^+}h_\beta=0,\qquad
		\lim_{x\to\infty}h_\beta=\frac{(\beta-1)^2}{2}.
		\]
	\end{lemma}
	
	\begin{proof}
		Put $c=\beta-1\in[1,3/2]$. Integration by parts in
		\eqref{eqn:6-2} gives
		\[
		h_\beta(x)=
		\frac{\displaystyle\int_0^\infty e^{-x\cosh t}
			\cosh((c+1)t)v_c(t)\,dt}
		{\displaystyle\int_0^\infty e^{-x\cosh t}
			\cosh((c+1)t)\,dt},
		\]
		where
		\begin{equation}\label{eqn:6-4}
			v_c(t)=
			\frac{c\sinh(ct)\sinh t-(\cosh(ct)-1)\cosh t}
			{\sinh^2t\cosh((c+1)t)}.
		\end{equation}
		Indeed, before division by $K_\beta$, the numerator is
		\[
		\int_0^\infty e^{-x\cosh t}
		\frac{d}{dt}\left\{\frac{\cosh(ct)-1}{\sinh t}\right\}\,dt.
		\]
		The quotient in braces is $O(t)$ at zero and $O(e^{(c-1)t})$
		at infinity. The factor $e^{-x\cosh t}$ therefore makes both
		boundary terms vanish for every $x>0$.
		
		We first prove that $v_c$ is strictly decreasing. Let $N_c,D_c$
		be its numerator and denominator, and put $A_0=(c+1)^2,\ B_0=(c-1)^2,\ C_0=(c+3)^2.$ 
		The hyperbolic addition formulas give
		\begin{align*}
			N_c(t)&=\frac12\{(c-1)\cosh((c+1)t)
			-(c+1)\cosh((c-1)t)+2\cosh t\},\\
			D_c(t)&=\frac14\{\cosh((c+3)t)+\cosh((c-1)t)
			-2\cosh((c+1)t)\}.
		\end{align*}
		Both constant coefficients vanish. For $k\geq1$, the coefficients
		of $t^{2k}/(2k)!$ are $n_k/2$ and $\widetilde d_k/4$, where $n_k=(c-1)A_0^k-(c+1)B_0^k+2,\
		\widetilde d_k=C_0^k+B_0^k-2A_0^k.$
		The identity
		\[
		n_k=(c-1)(A_0^k-B_0^k)+2(1-B_0^k)
		\]
		shows $n_k>0$. Moreover, $\widetilde d_1=8$ and
		\begin{align*}
			n_{k+1}-A_0n_k
			&=4c(c+1)B_0^k-2c(c+2)
			\leq c(c+1)-2c(c+2)<0,\\
			\widetilde d_{k+1}-A_0\widetilde d_k
			&=(4c+8)C_0^k-4cB_0^k>0.
		\end{align*}
		Starting with $\widetilde d_1=8$, the second inequality gives
		$\widetilde d_k>0$. The two inequalities also give
		\[
		\frac{n_{k+1}}{\widetilde d_{k+1}}
		<\frac{A_0n_k}{A_0\widetilde d_k}
		=\frac{n_k}{\widetilde d_k}.
		\]
		Pairing the indices $(j,k)$ and $(k,j)$ in the absolutely convergent
		series for $N_c'D_c-N_cD_c'$ gives
		\[
		N_c'D_c-N_cD_c'
		=\frac14\sum_{j>k\geq1}
		\frac{(j-k)(n_j\widetilde d_k-n_k\widetilde d_j)
			t^{2j+2k-1}}{(2j)!(2k)!}<0
		\qquad(t>0).
		\]
		Division by $D_c^2$ proves $v_c'(t)<0$.
		
		Next, set $\omega_x(t)=e^{-x\cosh t}\cosh((c+1)t),\ J(x)=\int_0^\infty\omega_x(t)\,dt=K_\beta(x).$
		The quotient above is the integral of $v_c\omega_x$ divided by
		$J(x)$. Differentiating this quotient and using
		\eqref{eqn:2-37} yields
		\[
		h_\beta'(x)=
		-\frac1{2J(x)^2}\int_0^\infty\int_0^\infty
		[v_c(t)-v_c(r)](\cosh t-\cosh r)
		\omega_x(t)\omega_x(r)\,dt\,dr>0.
		\]
		Indeed, $v_c(0+)=c^2/2$ and $v_c(t)=O(e^{-2t})$ as $t\to\infty$.
		For $x\geq x_1>0$, differentiation is justified by
		\cite[Theorem~2.27(b)]{Folland1999}, with the majorant
		\[
		C e^{-x_1\cosh t}\cosh((c+1)t)(1+\cosh t)
		\in L^1(0,\infty).
		\]
		The integrand has strict sign off $t=r$ since $v_c$ decreases
		and $\cosh$ increases.
		
		Finally, the small-argument formulas for fixed order
		\cite[Eqs.~10.30.2-10.30.3]{DLMF} give
		$K_\nu(x)\sim2^{\nu-1}\Gamma(\nu)x^{-\nu}$ for $\nu>0$,
		and $K_0(x)\sim-\log x$. Hence
		\[
		h_\beta(x)\sim\frac{x^2}{2(\beta-1)}
		\qquad(x\downarrow0).
		\]
		At infinity, for each of the three fixed orders
		$\nu=\beta-1,0,\beta$, \cite[Eqs.~10.17.1 and 10.40.2]{DLMF}
		gives
		\[
		K_\nu(x)=\sqrt{\frac{\pi}{2x}}e^{-x}
		\left(1+\frac{4\nu^2-1}{8x}+O(x^{-2})\right).
		\]
		The leading terms cancel in $K_{\beta-1}-K_0$. Substitution
		in \eqref{eqn:6-3} gives
		$h_\beta(x)=(\beta-1)^2/2+O(x^{-1})$.
	\end{proof}

	Now, we shall use the single-crossing trick to prove the positivity of $G_s$ and $\Phi_\lambda$. To see these, set
	\[
	P_\lambda(x)=\phi_m((1-\lambda)x)\phi_n(\lambda x),
	\qquad
	f_\lambda(x)=r_n(\lambda x)-r_m((1-\lambda)x).
	\]
	The Bessel representations of $\Phi$ are
	\begin{align}
		\Phi(s,\lambda)
		&=\frac1{\Gamma(q)}\int_0^\infty x^{q-1}
		\{K_\beta(x)P_\lambda'(x)-K_0(x)P_\lambda(x)\}\,dx,
		\label{eqn:6-5}\\
		&=\frac1{\Gamma(q)}\int_0^\infty
		x^{q-2}K_\beta(x)P_\lambda(x)(h_\beta(x)-s)\,dx.
		\label{eqn:6-6}
	\end{align}
	
	To see the first identity, use the Laplace representation
	\[
	(\cosh t-Z)^{-q}
	=\frac1{\Gamma(q)}\int_0^\infty
	x^{q-1}e^{-x(\cosh t-Z)}\,dx.
	\]
	The absolute integrability established in Proposition~\ref{prop:2-2}
	permits Fubini's theorem. Since $\mathcal I_{m,n}[e^{xZ}]=P_\lambda(x),\
	\mathcal I_{m,n}[Ze^{xZ}]=P_\lambda'(x),$ 
	integration in $t$ gives the first identity in
	\eqref{eqn:6-5}. For the second identity, the derivative recurrence $K_\beta'(x)=-K_{\beta-1}(x)-\frac{\beta}{x}K_\beta(x)$
	\cite[Eq.~10.29.2]{DLMF} gives $\frac{d}{dx}\{x^{q-1}K_\beta(x)\}
	=s x^{q-2}K_\beta(x)-x^{q-1}K_{\beta-1}(x).$ Integrate by parts first on $[\varepsilon,R]$. For fixed
	$s\in(0,1)$ and $\lambda$ in a compact subinterval of $(0,1)$,
	the Bessel asymptotics and Lemma~\ref{lem:2-1} give
	\[
	\begin{array}{c|ccc}
		&K_\beta(x)&P_\lambda(x)&f_\lambda(x)\\ \hline
		x\downarrow0&O(x^{-\beta})&1+O(x^2)&O(x)\\
		x\to\infty&O(e^{-x}x^{-1/2})&O(e^xx^{-5/2})&O(x^{-1}).
	\end{array}
	\]
	The moment estimates are uniform in $\lambda$ because both
	$\lambda$ and $1-\lambda$ are bounded below and
	$(m-1+n-1)/2=5/2$. In particular,
	\[
	x^{q-1}K_\beta P_\lambda=
	\begin{cases}
		O(x^s),&x\downarrow0,\\
		O(x^{(s-1)/2}),&x\to\infty.
	\end{cases}
	\]
	The boundary terms vanish as $\varepsilon\downarrow0$ and
	$R\to\infty$. The remaining factor is
	$x(K_{\beta-1}-K_0)-sK_\beta=K_\beta(h_\beta-s)$,
	which proves the second identity. The resulting integral is
	absolutely convergent, with endpoint powers $x^{s-1}$ and
	$x^{(s-3)/2}$.
	
	\begin{proposition}\label{prop:6-2}
		For each of the three seven-dimensional minimal branches,
		\[
		G_s(s,\lambda(s))>0,
		\]
		and hence $\lambda'(s)<0$. Moreover,
		\[
		\Phi_\lambda(s,\lambda(s))>0\qquad(0<s<1),
		\]
		and the cone is strictly unstable for
		\begin{equation}\label{eqn:6-7}
			s_*\leq s<1,\qquad s_*=7-2\sqrt{10}.
		\end{equation}
	\end{proposition}
	
	\begin{proof}
		Firstly, the same Laplace representation applied to $G$ gives
		\[
		G(s,\lambda)=\frac1{\Gamma(q)}
		\int_0^\infty x^{q-1}K_\beta(x)P_\lambda(x)
		f_\lambda(x)\,dx.
		\]
		The integral is absolutely convergent by Proposition~\ref{prop:2-2}.
		At the minimal aperture, $G=0$. By Lemma~\ref{lem:2-1},
		$f_\lambda$ has exactly one zero $x_0>0$, being negative
		before $x_0$ and positive afterwards.
		
		Put $w_{x,\beta}(t)=e^{-x\cosh t}\cosh(\beta t),
		\qquad F_\beta(t)=t\tanh(\beta t).$
		Differentiating the integral defining $K_\beta$ and using
		\eqref{eqn:2-37} gives
		\[
		\partial_x\partial_\beta\log K_\beta(x)
		=-\frac1{2K_\beta(x)^2}
		\iint_{(0,\infty)^2}
		[F_\beta(t)-F_\beta(r)]
		[\cosh t-\cosh r]
		w_{x,\beta}(t)w_{x,\beta}(r)\,dt\,dr<0.
		\]
		Both functions in the product strictly increase, and the weight
		is positive.
		
		Only $q$ and $\beta$ in the integral for $G$ depend on $s$
		when $\lambda$ is fixed. Define $S_s(x)=\frac12\left(\log x-\partial_\beta\log K_\beta(x)\right).$
		The preceding inequality implies $S_s'(x)>0$. Differentiating
		under the integral, the term arising from $1/\Gamma(q)$
		is $-\psi(q)G/2$ and vanishes on the minimal branch. Thus
		\[
		G_s=\frac1{\Gamma(q)}
		\int_0^\infty x^{q-1}K_\beta P_\lambda f_\lambda S_s(x)\,dx.
		\]
		Subtracting $S_s(x_0)G=0$ gives
		\[
		G_s=\frac1{\Gamma(q)}
		\int_0^\infty x^{q-1}K_\beta P_\lambda f_\lambda
		[S_s(x)-S_s(x_0)]\,dx>0.
		\]
		The two signed factors are negative below $x_0$ and positive
		above it. Differentiation is justified by the preceding
		asymptotics, with logarithmic factors. More explicitly, for
		$0<x\leq1$, $|\partial_\beta K_\beta(x)|
		\leq Kx^{-\beta}(1+|\log x|),$
		while for $x\geq1$, $|\partial_\beta K_\beta(x)|\leq Ke^{-x}x^{-3/2}.$ These estimates follow from \eqref{eqn:6-2}, using
		$\cosh t\geq e^t/2$ near zero and
		$\cosh t\geq1+t^2/2$ at infinity. They provide integrable
		majorants for the differentiated integral. Since
		$G_\lambda>0$ by \eqref{eqn:2-14},
		\[
		\lambda'(s)=-\frac{G_s}{G_\lambda}<0.
		\]
		
		Next, we deal with $\Phi_\lambda$. Since $\partial_\lambda\log P_\lambda=xf_\lambda$,
		differentiating the second representation in
		\eqref{eqn:6-6} gives
		\[
		\Phi_\lambda
		=\frac1{\Gamma(q)}\int_0^\infty
		x^{q-1}K_\beta P_\lambda f_\lambda(h_\beta(x)-s)\,dx.
		\]
		The differentiation is justified locally uniformly in $\lambda$:
		the differentiated integrand is bounded by a constant times $x^{s+1}\mathbf 1_{(0,1)}(x)
		+x^{(s-3)/2}\mathbf 1_{[1,\infty)}(x),$
		which is integrable. At the minimal aperture, the formula for $G$ gives
		\[
		\int_0^\infty x^{q-1}K_\beta P_\lambda f_\lambda\,dx=0.
		\]
		Subtracting $h_\beta(x_0)-s$ times this identity yields
		\[
		\Phi_\lambda
		=\frac1{\Gamma(q)}\int_0^\infty
		x^{q-1}K_\beta P_\lambda f_\lambda
		[h_\beta(x)-h_\beta(x_0)]\,dx>0,
		\]
		because $h_\beta$ is strictly increasing by Lemma~\ref{lem:6-1}
		and $f_\lambda$ has the single crossing described above.
		
		Finally, Lemma~\ref{lem:6-1} gives
		\[
		h_\beta(x)<\frac{(\beta-1)^2}{2}
		=\frac{(3-s)^2}{8}
		\]
		for every finite $x>0$. Moreover,
		\[
		s\geq\frac{(3-s)^2}{8}
		\quad\Longleftrightarrow\quad
		s\geq7-2\sqrt{10}=s_*
		\qquad(0<s<1).
		\]
		Thus $h_\beta(x)-s<0$ whenever $s\geq s_*$, including at
		$s=s_*$. The second representation in \eqref{eqn:6-6}
		therefore gives $\Phi<0$. Propositions~\ref{prop:2-1}
		and~\ref{prop:2-2} imply strict instability.
	\end{proof}

	\subsection{Estimates II: quantitative series estimates}\label{subsec:6-2}
	
	In this subsection, recalling the notations in \eqref{eqn:2-20},
	we fix again:
	\begin{equation}\label{eqn:6-9}
		A=\frac52,\quad B=\frac s2,\quad C=\frac{7+s}{4},\quad
		D=C^2-AB-A-B=\frac{s^2-14s+9}{16},\quad r=\frac{1-s}{2}.
	\end{equation}
	For fixed aperture, define
	\begin{equation}\label{eqn:6-10}
		\Theta(s,\lambda)=\frac{2^{2-q}\Gamma(q)}{\Gamma(C)^2}\Phi(s,\lambda)
		=-1+\sum_{k\geq1}a_kM_{2k}(\lambda)(R_k-1).
	\end{equation}
	On the other hand, for $(m,n)=(6,1)$ use the additional normalization
	\begin{equation}\label{eqn:6-11}
		\begin{split}
			\Omega(s,\lambda)
			&=\frac{2^{2-q}\Gamma(q)}{\sqrt\pi}\Phi(s,\lambda)
			=\frac{\Gamma(C)^2}{\sqrt\pi}\Theta(s,\lambda)
			=\sum_{k\geq0}M_{2k}(\lambda)d_k.
		\end{split}
	\end{equation}
	Here $d_0=-\Gamma(C)^2/\sqrt\pi$ and, for $k\geq1$, we set
	\[
	T_k=(k+\tfrac12)(k+\tfrac32)\frac{\Gamma(k+B)}{\Gamma(k)},
	\qquad
	U_k=\frac{\Gamma(k+C)^2}{\Gamma(k+1/2)\Gamma(k+1)},
	\qquad d_k=T_k-U_k.
	\]
	In particular, $R_k=T_k/U_k$. The coefficient $T_k$ is
	unrelated to the normal correlation $T$ in \eqref{eqn:2-10}.
	Writing $\delta_k=\psi(k+C)-\psi(k+B)$, logarithmic differentiation
	gives
	\begin{equation}\label{eqn:6-12}
		d_k'=\frac{U_k}{2}
		\{(R_k-1)\psi(k+B)-\delta_k\},\qquad
		d_0'=-\frac{\Gamma(C)^2\psi(C)}{2\sqrt\pi}.
	\end{equation}
	
	\begin{lemma}\label{lem:6-2}
		The series in \eqref{eqn:6-10} and the series of its termwise
		$s$-derivatives converge locally uniformly on the strips
		\eqref{eqn:6-1} for $-1<s<1$.
		Additionally, for $(m,n)=(6,1)$,
		\begin{equation}\label{eqn:6-13}
			M_{2k}(\lambda)\leq\frac53 k^{-5/2}
			\qquad(k\geq1,\ 0\leq\lambda\leq1/7).
		\end{equation}
	\end{lemma}
	
	\begin{proof}
		For $(4,3)$ and $(5,2)$, the endpoint integral estimate in
		Proposition~\ref{prop:2-4} gives $M_{2k}=O(k^{-5/2})$ uniformly
		on their compact aperture strips.
		
		For $(m,n)=(6,1)$ we establish the uniform envelope
		\eqref{eqn:6-13}. The angular weight is
		$w_6(u)=8(1-u^2)^{3/2}/(3\pi)$. Set $t=1-u$. Since
		$1-u^2\leq2t$, for $y>0$ we have
		\[
		e^{-y}\phi_6(y)
		\leq\frac{8\,2^{3/2}}{3\pi}
		\int_0^\infty e^{-yt}t^{3/2}\,dt
		=\frac{2^{5/2}}{\sqrt\pi\,y^{5/2}}.
		\]
		Also $e^{-y}\phi_1(y)=(1+e^{-2y})/2\leq1$ for $y\geq0$.
		For $|z|\leq1$ and $k\geq1$, $\log|z|\leq|z|-1$ gives $z^{2k}\leq e^{-2k}(e^{2kz}+e^{-2kz}).$
		Integrating and using evenness and the product structure of
		the angular integral gives
		\begin{equation}\label{eqn:6-14}
			M_{2k}\leq2e^{-2k}\phi_m(2k(1-\lambda))\phi_n(2k\lambda).
		\end{equation}
		Consequently,
		\[
		M_{2k}\leq
		\frac{2(7/6)^{5/2}}{\sqrt\pi}k^{-5/2}
		<\frac53k^{-5/2}.
		\]
		The last inequality follows by squaring and using
		$\pi>25/8>16807/5400$.
		
		Fix a compact interval $I\subset(-1,1)$. The shifts
		$A,B,C,1/2,1$ lie in a fixed compact interval, and
		$3/2<C<2$. The asymptotic formula
		\cite[Eq.~5.11.2]{DLMF} gives
		$\psi(k+t)=\log k+O(k^{-1})$ uniformly for bounded $t$.
		It follows that
		\[
		\log\frac{\Gamma(k+u)}{\Gamma(k+v)}
		=(u-v)\log k+O(k^{-1})
		\]
		uniformly for the relevant shifts. Using $1+A+B=2C$, we obtain
		\begin{align*}
			R_k&=k\frac{\Gamma(k+A)}{\Gamma(k+C)}
			\frac{\Gamma(k+B)}{\Gamma(k+C)}
			=1+O(k^{-1}),\\
			a_k&=\frac{\sqrt\pi}{\Gamma(C)^2}
			\frac{\Gamma(k+C)}{\Gamma(k+1/2)}
			\frac{\Gamma(k+C)}{\Gamma(k+1)}
			=O(k^{2+s/2}).
		\end{align*}
		For the derivatives,
		\[
		\partial_sR_k=O_I(k^{-1}),\qquad
		\partial_sa_k=O_I(a_k\log(k+1)).
		\]
		Since $M_{2k}$ is independent of $s$, on each compact exponent
		interval with upper endpoint $s_1<1$,
		\[
		|a_kM_{2k}(R_k-1)|
		+\frac{|\partial_s(a_kM_{2k}(R_k-1))|}
		{1+\log(k+1)}
		\leq Kk^{-(3-s_1)/2}.
		\]
		The majorant is summable. The Weierstrass test and termwise
		differentiation \cite[Theorem~2.27(b)]{Folland1999} apply,
		including across $s=0$. This proves the lemma.
	\end{proof}
	
	Recalling Lemmas~\ref{lem:2-3} and~\ref{lem:2-4}, in the $N=7$
	case, we have:
	
	\begin{lemma}\label{lem:6-3}
		For $k\geq1$ and $0\leq s\leq s_*$,
		\[
		R_k\leq1+\frac Dk,\qquad R_1>\frac7{10}.
		\]
		The following uniform parameter bounds also hold:
		\begin{equation}\label{eqn:6-18}
			\psi(C)>\frac6{25},\quad
			B<\frac{17}{50},\quad \frac74\leq C<\frac{48}{25},\quad
			C-B>\frac{79}{50},\quad B+C<\frac{113}{50},\quad
			0\leq D\leq\frac9{16}.
		\end{equation}
		The termwise fixed-aperture derivative is
		\begin{equation}\label{eqn:6-15}
			\partial_s\{a_k(R_k-1)\}=a_kV_k,\qquad
			V_k=\frac12\left[(R_k-1)(\psi(k+B)-\psi(C))
			-(\psi(k+C)-\psi(k+B))\right].
		\end{equation}
		In particular, $\Theta_s(s,\lambda)=\sum_{k\geq1}M_{2k}a_kV_k$.
	\end{lemma}
	
	\begin{proof}
		Since $s_*<17/25$, we have
		\[
		B<\frac{17}{50},\quad
		\frac74\leq C<\frac{48}{25},\quad
		C-B=\frac{7-s}{4}>\frac{79}{50},\quad
		B+C=\frac{7+3s}{4}<\frac{113}{50}.
		\]
		Also $D=(s^2-14s+9)/16$ decreases on $[0,s_*]$,
		with $D(0)=9/16$ and $D(s_*)=0$.
		By Lemma~\ref{lem:2-4}, $R_k\leq1+D/k$.
		
		The same lemma gives $\partial_s\log R_k<0$. At $s=1$,
		\[
		R_1(1)=\frac{\Gamma(7/2)\Gamma(3/2)}{\Gamma(3)^2}
		=\frac{15\pi}{64}>\frac7{10}.
		\]
		Thus $R_1>7/10$ throughout the interval.
		
		For the digamma bound, Gauss's rational-argument formula
		\cite[Eq.~5.4.19]{DLMF} gives
		$\psi(3/4)=-\gamma+\pi/2-3\log2$. By monotonicity of $\psi$,
		the recurrence, and Lemma~\ref{lem:B-1},
		\[
		\begin{split}
			\psi(C)&\geq\psi(7/4)
			=-\gamma+\frac\pi2-3\log2+\frac43
			>-\frac{29}{50}+\frac{157}{100}
			-3\frac{347}{500}+\frac43
			=\frac{181}{750}>\frac6{25}.
		\end{split}
		\]
		This proves \eqref{eqn:6-18}.
		
		Put $u_k=\psi(k+B)-\psi(C)$ and
		$\delta_k=\psi(k+C)-\psi(k+B)$. Logarithmic differentiation gives
		$a_k'/a_k=(u_k+\delta_k)/2$ and
		$R_k'/R_k=-\delta_k/2$. The product rule therefore yields
		\[
		\partial_s\{a_k(R_k-1)\}
		=\frac{a_k}{2}\{(R_k-1)u_k-\delta_k\},
		\]
		which is \eqref{eqn:6-15}.
		
		For $k\geq2$, $u_k>0$ and
		\begin{equation}\label{eqn:6-19}
			u_k\leq\log k-\frac6{25}.
		\end{equation}
		Indeed, \eqref{eqn:2-15} gives
		$\psi(k+B)\leq\log k$, because
		$\log(1+B/k)\leq B/k\leq1/(2(k+B))$.
		Integrating the lower bound for $\psi'$ in \eqref{eqn:2-15}
		and using $\log(y/x)\geq2(y-x)/(y+x)$ gives
		\[
		\begin{split}
			\delta_k
			&\geq\log\frac{k+C}{k+B}
			+\frac12\left(\frac1{k+B}-\frac1{k+C}\right)
			\geq\frac{C-B}{k+(B+C)/2}
			+\frac{C-B}{2(k+B)(k+C)}.
		\end{split}
		\]
		Inserting \eqref{eqn:6-18} yields
		\begin{equation}\label{eqn:6-20}
			\delta_k\geq
			\frac{79/50}{k+113/100}
			+\frac{79/100}{(k+17/50)(k+48/25)}.
		\end{equation}
		
		First, $C-1-B>29/50$. Thus
		\[
		\psi(C)-\psi(1+B)
		\geq\frac{29}{50}
		\left\{\frac{25}{48}
		+\frac12\left(\frac{25}{48}\right)^2\right\}
		=\frac{3509}{9216}>\frac38.
		\]
		The digamma recurrence gives $\delta_1=-u_1+1/C$. Since
		$a_1=2C^2$, we obtain
		\[
		\partial_s\{a_1(R_1-1)\}=C^2R_1u_1-C.
		\]
		Using $R_1>7/10$, $u_1<-3/8$, and $M_2\geq1/7$ gives
		\begin{equation}\label{eqn:6-21}
			\partial_s\{a_1M_2(R_1-1)\}
			\leq-CM_2-\frac{21}{80}C^2M_2
			\leq-\frac{467}{1280}.
		\end{equation}
		Here $M_2\geq1/7$ follows from Cauchy's inequality applied
		to $a+b=1$. Second, \eqref{eqn:6-20} at $k=2$ gives
		$\delta_2\geq4241431/7177716>59/100$. Consequently,
		\[
		\frac12\{(R_2-1)u_2-\delta_2\}
		\leq\frac12\left\{\frac9{32}
		\left(\frac7{10}-\frac6{25}\right)-\frac{59}{100}\right\}
		<-\frac{11}{50}.
		\]
		Third, multiplying \eqref{eqn:6-20} by $k$ gives
		\[
		k\delta_k\geq\frac{79}{50}
		\left\{1-\frac{113}{100k}
		+\frac{k}{2(k+48/25)^2}\right\}
		=:\ell_0(k).
		\]
		Its derivative is positive. For $3\leq k\leq5$,
		$\ell_0(k)\geq\ell_0(3)>1$, whereas
		$D(\log k-6/25)\leq(9/16)(5/3-6/25)<1$.
		For $6\leq k\leq9$, use $\ell_0(6)>4/3$ and
		$(9/16)(9/4-6/25)<4/3$ instead. The coefficient derivatives
		for these modes are therefore nonpositive. Finally, for $k\geq10$, the same estimates give
		\begin{equation}\label{eqn:6-22}
			V_k\leq
			\frac{D\log k-(29/20+6D/25)}{2k}.
		\end{equation}
		Indeed, $\ell_0(10)>29/20$.
	\end{proof}
	
	\begin{lemma}\label{lem:6-4}
		Let $f:(0,\infty)\to[0,\infty)$ be bounded and integrable, and suppose
		$\{x:f(x)>t\}$ is an interval or empty for every $t>0$. Then
		\[
		\sum_{k=m_0}^\infty f(k)
		\leq\int_0^\infty f(x)\,dx+\sup_{x>0}f(x)
		\qquad(m_0\geq1).
		\]
		For $0\leq s\leq s_*$, a positive tail with
		$a_kM_{2k}\leq Kk^{-r}$ starting at an index at least ten contributes
		less than $297K/1024$ to $\partial_s\Theta$.
	\end{lemma}
	
	\begin{proof}
		Put $M=\sup_{x>0}f(x)$ and $E_t=\{x:f(x)>t\}$. For $t>0$,
		$t|E_t|\leq\int f<\infty$, and an interval of length $|E_t|$
		contains at most $|E_t|+1$ integers. Tonelli's theorem gives
		\[
		\begin{split}
			\sum_{k=m_0}^\infty f(k)
			&=\int_0^M\#\{k\geq m_0:k\in E_t\}\,dt
			\leq\int_0^M(|E_t|+1)\,dt
			=\int_0^\infty f(x)\,dx+M.
		\end{split}
		\]
		
		For the second assertion set $a_0=29/20$, $p_0=6/25$ and
		$A_0=a_0+p_0D$. By \eqref{eqn:6-22}, the positive contribution
		is bounded by
		\[
		\frac K2\sum_{k\geq10}
		k^{-1-r}(D\log k-A_0)_+.
		\]
		For $D=0$ this vanishes. Otherwise, extend the summand to
		\[
		f(x)=x^{-1-r}(D\log x-A_0)_+.
		\]
		Above $e^{A_0/D}$, the sign of $f'$ is the sign of
		$D-(1+r)(D\log x-A_0)$. Thus $f$ increases and then decreases
		on its positive set. It is bounded and integrable. The first
		assertion gives
		\[
		\sum_{k\geq10}f(k)\leq I+\max f,
		\]
		where substitution $y=\log x-A_0/D$ gives
		\[
		I=\int_0^\infty f(x)\,dx
		=\frac D{r^2}e^{-rA_0/D},
		\]
		and
		\[
		\max f=\frac D{1+r}e^{-(1+r)A_0/D-1}
		\leq D e^{-a_0/D-p_0-1}
		\leq\frac9{16}e^{-859/225}.
		\]
		
		We claim that $I(s)\leq I(0)=(9/4)e^{-317/225}$.
		Write $u=1-s$ and $t=D/r=(u+12-4/u)/8$.
		The derivative with respect to $u$ of
		\[
		\log I=\log t-\log(u/2)-a_0/t-p_0u/2
		\]
		is nonnegative if and only if
		$ut_u(t+a_0)-t^2-(p_0/2)ut^2\geq0$.
		Multiplying this expression by $64u^2$ gives
		\[
		P(u)=-\frac{
			3u^5+72u^4+418u^3+3112u^2-4712u+800}{25}.
		\]
		All relevant values lie in $[8/25,1]$, where
		\[
		P''(u)=-\frac4{25}
		(15u^3+216u^2+627u+1556)<0,
		\]
		and
		\[
		P(8/25)=\frac{3659268896}{244140625}>0,\qquad
		P(1)=\frac{307}{25}>0.
		\]
		Concavity proves the claim; the limit is zero when $D=0$.
		
		Finally, $\log2<7/10$ gives $e^{317/225}>4$ and
		$e^{859/225}>32$. Hence
		\[
		\frac K2(I+\max f)
		<\frac K2\left(\frac{9/4}{4}
		+\frac{9/16}{32}\right)
		=\frac{297K}{1024}.
		\]
	\end{proof}
	
	We now deduce the signs of $\Theta_s$ and $\Omega_s$.
	
	\begin{proposition}\label{prop:6-3}
		For $0\leq s\leq s_*$, we have
		\begin{align}
			\Theta_s(s,\lambda)&\leq-\frac{1}{100},
			&&\frac25\leq\lambda\leq\frac37,
			&&(m,n)=(4,3),\label{eqn:6-23}\\
			\Theta_s(s,\lambda)&\leq-\frac{1}{100},
			&&\frac15\leq\lambda\leq\frac27,
			&&(m,n)=(5,2).
			\label{eqn:6-24}
		\end{align}
	\end{proposition}
	
	\begin{proof}
		For each pair we retain the negative contribution of the first
		modes, then bound the sum of the positive contributions from the tail.\\
		
		Firstly, we deal with the case for $(4,3)$.
		Put $a=1-b$. The angular weights are
		$w_4(u)=2\sqrt{1-u^2}/\pi$ and $w_3(v)=1/2$.
		The scaled variables $w=au$ and $y=bv$ therefore have densities
		$2\sqrt{a^2-w^2}/(\pi a^2)$ on $(-a,a)$ and $1/(2b)$
		on $(-b,b)$. Setting $y=z-w$ gives
		\[
		f_Z(z)=\frac1{\pi ba^2}
		\int_{[z-b,z+b]\cap[-a,a]}\sqrt{a^2-w^2}\,dw.
		\]
		For $0\leq z\leq1$, set $v=a-w$. The integration interval lies
		in $[0,1-z]$, and $\sqrt{a^2-w^2}\leq\sqrt{2av}$. Thus
		\[
		f_Z(z)\leq\frac{2\sqrt2}{3\pi ba^{3/2}}(1-z)^{3/2},\quad M_{2k}\leq\frac{\sqrt{2/\pi}}{ba^{3/2}}
		\frac{\Gamma(2k+1)}{\Gamma(2k+7/2)}.
		\]
		
		Euler's beta integral gives the latter estimate. In $a_kM_{2k}$,
		the factor $\Gamma(2k+1)$ cancels $(2k)!$. Applying Legendre's
		duplication formula yields
		\[
		a_kM_{2k}\leq\frac1{4ba^{3/2}\Gamma(C)^2}
		\frac{\Gamma(k+C)^2}{\Gamma(k+7/4)\Gamma(k+9/4)}.
		\]
		By strict convexity of $\log\Gamma$, with weights
		$1-s/2$ and $s/2$,
		\[
		\frac{\Gamma(k+C)^2}
		{\Gamma(k+7/4)\Gamma(k+9/4)}
		\leq
		\left(\frac{\Gamma(k+7/4)}{\Gamma(k+9/4)}\right)^{1-s}
		\leq k^{-r}.
		\]
		The last inequality follows from Lemma~\ref{lem:2-3}, since
		\[
		\frac{\Gamma(k+7/4)}{\Gamma(k+9/4)}
		\leq\frac{\sqrt{k+9/4}}{k+7/4}\leq k^{-1/2}.
		\]
		On the aperture interval, $b^2(1-b)^3$ decreases and its
		minimum is $576/16807>(37/200)^2$.
		By \eqref{eqn:6-18} and Lemma~\ref{lem:B-2},
		$\Gamma(C)\geq\Gamma(7/4)>91/100>7/8$. Consequently,
		\begin{equation}\label{eqn:6-25}
			a_kM_{2k}\leq\frac{3200}{1813}k^{-r}<\frac95k^{-r}.
		\end{equation}
		
		Next, we estimates the leading terms in the series of $M_{2k}$. The first-mode bound is \eqref{eqn:6-21}. For the second mode,
		$a_2\geq5929/384$ and
		\[
		M_4=\frac{(1-b)^4}{8}+\frac{(1-b)^2b^2}{2}+\frac{b^4}{5}
		\geq\frac1{20}.
		\]
		To check the last bound, put $t=b-5/12$, so
		$-1/60\leq t\leq1/84$. Expansion gives
		\[
		40(M_4-1/20)
		=33t^4-5t^3+\frac{75}{8}t^2-\frac5{144}t+\frac{11}{6912}
		\geq9t^2-\frac5{144}t+\frac{11}{6912}>0.
		\]
		The last quadratic has negative discriminant. By the $k=2$
		estimate in Lemma~\ref{lem:6-3},
		\[
		\partial_s\{a_2M_4(R_2-1)\}
		\leq-\frac{65219}{384000}.
		\]
		Modes three through nine are nonpositive. For the remaining modes,
		Part~2 of Lemma~\ref{lem:6-4} applies with $K=9/5$ and gives
		the bound $2673/5120$. Hence
		\[
		\Theta_s\leq-\frac{467}{1280}-\frac{65219}{384000}
		+\frac{2673}{5120}
		=-\frac{1211}{96000}\le -\frac{1}{100}.
		\]
		
		Secondly, we consider the case for $(5,2)$.
		Here $M_2=\frac{a^2}{5}+\frac{b^2}{2},\
		M_4=\frac{3a^4}{35}+\frac{3a^2b^2}{5}+\frac{3b^4}{8}
		=:p(b).$ The first polynomial decreases on $[1/5,2/7]$, giving
		$1/7\leq M_2\leq37/250$. On this interval, differentiation gives
		$p'''<0$ and $p''\geq p''(2/7)=1068/1715>3/5$.
		Using $p(1/4)=3561/71680$ and $p'(1/4)=-39/4480$ in
		Taylor's formula, with $h=b-1/4$, gives
		\[
		M_4\geq\frac{3561}{71680}-\frac{39}{4480}h+\frac3{10}h^2>\frac{49}{1000}.
		\]
		Cauchy's inequality applied to $Z$ and $Z^3$ gives
		\[
		M_6\geq\frac{M_4^2}{M_2}
		\geq\frac{(49/1000)^2}{37/250}.
		\]
		At $k=3$, $3+B>C$ and $\psi'>0$, so $u_3>0$.
		Using \eqref{eqn:6-19} and \eqref{eqn:6-20} gives
		\[
		\begin{split}
			\frac12\{(R_3-1)u_3-\delta_3\}
			\leq\frac12\left\{
			\frac9{48}\left(\frac{11}{10}-\frac6{25}\right)
			-\frac{79/50}{3+113/100}
			-\frac{79/100}{(3+17/50)(3+48/25)}
			\right\}<-\frac{13}{100}.
		\end{split}
		\]
		Since $a_3\geq29645/1024$, the first three contributions are
		bounded above by
		\begin{equation}\label{eqn:6-26}
			-\frac{467}{1280}
			-\frac{11}{50}\frac{5929}{384}\frac{49}{1000}
			-\frac{13}{100}\frac{29645}{1024}
			\frac{(49/1000)^2}{37/250}
			=-\frac{26931259163}{45465600000}.
		\end{equation}
		The coefficient estimates show that modes four through nine
		are nonpositive. For $10\leq k\leq16$, \eqref{eqn:6-22} and
		$\log16<4(347/500)$ give
		\[
		D(\log k-6/25)-29/20
		<\frac9{16}\left(4\frac{347}{500}-\frac6{25}\right)
		-\frac{29}{20}<0.
		\]
		Then, we estimate the tails for $(5,2)$. To bound $M_{2k}$ for $k\geq17$, we estimate each angular factor
		in \eqref{eqn:6-14}. Formula \eqref{eqn:2-7} gives
		$w_5(u)=3(1-u^2)/4$. Integration by parts yields
		\[
		\phi_5(x)=\frac{3(x\cosh x-\sinh x)}{x^3},\qquad
		e^{-x}\phi_5(x)
		=\frac{3\{x-1+(x+1)e^{-2x}\}}{2x^3}
		\leq\frac3{2x^2}.
		\]
		For the second factor, $\phi_2(x)=I_0(x)$. Splitting the angular
		integral at $\pi/2$ and using $y=\sin(\theta/2)$ on
		$[0,\pi/2]$ gives
		\[
		e^{-x}I_0(x)
		\leq\frac1{\sqrt{2\pi x}}\left(1+\frac1{4x}\right)
		+\frac12e^{-x}.
		\]
		Indeed, on $[0,\pi/2]$,
		$(1-y^2)^{-1/2}\leq1+y^2$, and the two Gaussian integrals
		are evaluated by Euler's gamma integral.
		
		Combining these bounds with \eqref{eqn:6-14}, we obtain
		\[
		\begin{split}
			M_{2k}
			\leq2e^{-2k}\phi_5(2ka)I_0(2kb)
			\leq\frac3{8\sqrt\pi a^2\sqrt b}
			\left(1+\frac1{8kb}\right)k^{-5/2}
			+\frac3{8a^2}e^{-2kb}k^{-2}.
		\end{split}
		\]
		The function $(1-b)^2\sqrt b$ decreases on the strip, so
		\[
		\frac3{8\sqrt\pi a^2\sqrt b}
		\leq\frac{147\sqrt7}{200\sqrt{2\pi}}<\frac{777}{1000}.
		\]
		For $k\geq17$,
		\[
		1+\frac1{8kb}\leq\frac{141}{136},\qquad
		\frac3{8a^2}\leq\frac{147}{200},\qquad
		\sqrt k\,e^{-2k/5}\leq\sqrt{17}\,e^{-34/5}<\frac{33}{6400}.
		\]
		For the last comparison, use $\sqrt{17}<33/8$ and
		$e^{17/10}>\sum_{j=0}^5(17/10)^j/j!>27/5$.
		Thus
		\begin{equation}\label{eqn:6-27}
			k^{5/2}M_{2k}
			<\frac{777}{1000}\frac{141}{136}
			+\frac{4851}{1280000}
			=\frac{17611587}{21760000}<\frac{81}{100}.
		\end{equation}
		
		For the coefficients, $\Gamma(C)>91/100$ as above.
		For $1<C<2$, log-convexity and the gamma recurrence give
		\[
		\begin{split}
			a_k&=\frac{\sqrt\pi\,\Gamma(k+C)^2}
			{\Gamma(C)^2\Gamma(k+1/2)\Gamma(k+1)},\\
			\Gamma(k+C)&\leq\Gamma(k+1)(k+1)^{C-1},\qquad
			\frac{\Gamma(k+1)}{\Gamma(k+1/2)}\leq\sqrt{k+1/2}.
		\end{split}
		\]
		For $k\geq17$, it follows that
		\[
		\frac{a_k}{k^{2+B}}
		\leq\frac{\sqrt\pi}{\Gamma(C)^2}
		(1+1/k)^{2C-2}\sqrt{1+1/(2k)}
		<\frac{\sqrt{22/7}}{(91/100)^2}
		\left(\frac{18}{17}\right)^2\sqrt{\frac{35}{34}}
		<\frac{49}{20}.
		\]
		Combining this with \eqref{eqn:6-27} gives
		$a_kM_{2k}<2k^{-r}$ for all $k\geq17$.
		Part~2 of Lemma~\ref{lem:6-4} bounds this tail by $297/512$.
		Together with \eqref{eqn:6-26}, we conclude that
		\[
		\Theta_s\leq
		-\frac{26931259163}{45465600000}+\frac{297}{512}
		=-\frac{557659163}{45465600000}<-\frac{1}{100}
		\]
	\end{proof}
	
	Similarly, we estimate $\Omega_s$.
	\begin{proposition}\label{prop:6-4}
		For $0\leq s\leq s_*$ and $0<\lambda\leq1/7$, we have
		\begin{equation}\label{eqn:6-16}
			\Omega_s(s,\lambda)<-\frac{1}{100}.
		\end{equation}
	\end{proposition}
	
	\begin{proof}
		Use $r=(1-s)/2$ and $\ell=C-B$. Then
		\begin{equation}\label{eqn:6-17}
			\sqrt{10}-3\leq r\leq\frac12,\qquad
			C=2-\frac r2,\qquad B=\frac12-r,\qquad
			\ell=\frac{3+r}{2},\qquad
			D=\frac{r^2+6r-1}{4}.
		\end{equation}
		We estimate the first four modes individually, prove the next
		twelve are nonpositive, and sum an upper bound for $k\geq17$.
		
		Firstly, we claim that the leading terms:
		\begin{equation}\label{eqn:6-28}
			M_2\geq\frac17,\qquad M_4\geq\frac6{125},\qquad
			M_6\geq\frac9{400},\qquad M_8\geq\frac1{80}.
		\end{equation}
		The first bound follows from Cauchy's inequality. For the others,
		put $t=7\lambda\in[0,1]$ and expand the moment polynomials in
		the Bernstein bases of degrees four, six and eight. Their
		coefficients, in the same order, are
		\begin{align*}
			&\frac1{16},\ \frac3{56},\ \frac{29}{588},\
			\frac{33}{686},\ \frac{118}{2401};\\
			&\frac1{32},\ \frac3{112},\ \frac{19}{784},\
			\frac9{392},\ \frac{325}{14406},\
			\frac{383}{16807},\ \frac{2764}{117649};\\
			&\frac7{384},\ \frac1{64},\ \frac{11}{784},\
			\frac9{686},\ \frac{487}{38416},\
			\frac{1689}{134456},\ \frac{17903}{1411788},\
			\frac{3053}{235298},\ \frac{77281}{5764801}.
		\end{align*}
		Every entry in each list exceeds the corresponding lower bound
		in \eqref{eqn:6-28}. Since the Bernstein basis is nonnegative
		and sums to one, the estimates follow. The lists are obtained by
		expanding
		\[
		M_{2k}=\sum_{j=0}^k
		\binom{2k}{2j}(1-b)^{2j}b^{2k-2j}
		\frac{(1/2)_j}{(3)_j},
		\]
		and using
		\[
		t^j=\sum_{i=j}^{2k}
		\binom{i}{j}\binom{2k}{j}^{-1}
		\binom{2k}{i}t^i(1-t)^{2k-i}.
		\]
		
		For the positive tail, Lemma~\ref{lem:6-2} gives
		the uniform upper envelope \eqref{eqn:6-13}.
		
		Next, we estimate the uniform bounds for the derivatives with respect to $s$:
		\begin{equation}\label{eqn:6-29}
			d_1'<-\frac{19}{10},\qquad d_2'<-\frac{12}{5},\qquad
			d_3'<-\frac{13}{5},\qquad d_4'<-\frac{14}{5}.
		\end{equation}
		The finite scalar estimates in Lemma~\ref{lem:B-2} give
		\begin{equation}\label{eqn:6-30}
			\begin{gathered}
				d_1'(1/2)<-\frac{39}{20},\qquad
				0<d_1''(1/2)<\frac14,\qquad R_2(0)<\frac65,\\
				d_2'(0)<-\frac{12}{5},\qquad
				d_3'(0)<-\frac{13}{5},\qquad
				d_4'(0)<-\frac{14}{5}.
			\end{gathered}
		\end{equation}
		
		To extend the first estimate to the whole interval, let
		$f=d_1'$, $X=1+B$ and $Y=1+C$. Differentiating twice gives
		\begin{align*}
			8f''={}&T_1\{\psi(X)^3+3\psi(X)\psi'(X)+\psi''(X)\}
			-U_1\{\psi(Y)^3+\tfrac32\psi(Y)\psi'(Y)
			+\tfrac14\psi''(Y)\}.
		\end{align*}
		For $X\leq67/50$, \eqref{eqn:2-15} gives
		$\psi(X)\leq17/50-25/67<0$. Thus the first bracket is negative,
		since $\psi'>0$ and $\psi''<0$. For $Y\geq11/4$, the recurrence,
		\eqref{eqn:6-18}, and the trigamma series give
		\[
		\psi(Y)\geq\psi(7/4)+\frac47>\frac45,
		\qquad
		-\psi''(Y)=2\sum_{j\geq0}(Y+j)^{-3}
		\leq\frac2{Y^3}+\frac1{Y^2}
		\leq\frac{304}{1331}<\frac14.
		\]
		The second bracket is therefore greater than
		$(4/5)^3-1/16>0$, so $f''<0$. Its tangent at $1/2$ and
		\eqref{eqn:6-30} yield
		\[
		f(s)\leq f(1/2)+f'(1/2)(s-1/2)
		<-\frac{39}{20}+\frac14(s-1/2)_+
		<-\frac{19}{10},
		\]
		where $s_*<17/25$ was used.
		
		For $k=2,3,4$, $R_k(s)\leq R_2(0)<6/5$:
		$R_k$ decreases in $s$, and
		\[
		\frac{R_{k+1}(0)}{R_k(0)}
		=\frac{(k+5/2)(k+1)}{(k+7/4)^2}<1.
		\]
		With $X=k+B$, $Y=k+C$, we have
		\[
		4d_k''=U_k\left\{
		R_k[\psi(X)^2+\psi'(X)]
		-\psi(Y)^2-\frac12\psi'(Y)\right\}.
		\]
		The required bounds are
		\[
		\begin{array}{c|ccc}
			k&2&3&4\\ \hline
			\psi(X)<&16/25&53/50&34/25\\
			\psi(Y)>&117/100&36/25&33/20\\
			\psi'(X)<&3/4&4/9&5/16
		\end{array}
		\]
		For the last two rows, use
		\[
		\psi(Y)\geq\psi(7/4)+
		\sum_{j=0}^{k-1}\frac1{7/4+j},
		\qquad
		\psi'(X)\leq\psi'(k)
		<\frac1{k^2}+\int_0^\infty\frac{dt}{(k+t)^2}.
		\]
		For the first row, apply
		$\psi(X)\leq\log X-1/(2X)$ and
		$\log2<347/500$ from Lemma~\ref{lem:B-1}.
		Factor the upper values of $X$ as
		$2(1+17/100)$, $4(1-33/200)$ and $4(1+17/200)$,
		and use the elementary logarithm bounds
		\[
		\log(1+v)\leq v-\frac{v^2}{2}+\frac{v^3}{3},\qquad
		\log(1-v)\leq-v-\frac{v^2}{2}.
		\]
		The three rational inequalities, $\frac65\{(16/25)^2+3/4\}
		<(117/100)^2+1/8,\ 
		\frac65\{(53/50)^2+4/9\}
		<(36/25)^2,\
		\frac65\{(34/25)^2+5/16\}
		<(33/20)^2$, 
		show $d_k''<0$. The initial values in \eqref{eqn:6-30}
		therefore prove the remaining estimates in \eqref{eqn:6-29}.
		
		On the other hand, we show the intermediate terms. To discard indices $5$ through $16$ from the upper bound, we show
		that $d_k'<0$ throughout $2\leq k\leq16$. Integrating
		$\psi'(x)\geq1/x$ over $[k+B,k+C]$ gives
		$\delta_k\geq\ell/(k+C)$. Also
		$0<\psi(k+B)\leq\log(k+B)$. By Lemma~\ref{lem:6-3},
		it suffices to prove
		\[
		Q(s,k):=\frac D\ell\left(1+\frac Ck\right)
		\log(k+B)<1.
		\]
		When $D>0$,
		\[
		\partial_s\log Q
		=-\frac\ell{2D}+\frac1{4\ell}
		+\frac1{4(k+C)}
		+\frac1{2(k+B)\log(k+B)}<0.
		\]
		Indeed, $k\geq2$, $\ell\geq3/2$, $D\leq9/16$ and
		$\log2>1/2$ give
		\[
		\partial_s\log Q
		\leq-\frac43+\frac16+\frac18+\frac12<0.
		\]
		At $s=0$, $Q(0,k)=\frac9{28}\left(1+\frac7{4k}\right)\log k.$
		For $k\geq2$, its derivative has the sign of
		$k+7/4-(7/4)\log k>0$. At $k=16$ it is bounded by
		$(639/448)(7/10)=4473/4480<1$. The case $D=0$
		follows directly from \eqref{eqn:6-12}.
		
		\smallskip\noindent\emph{An upper bound for each tail coefficient.}
		For $k\geq17$, the inequalities \eqref{eqn:2-15} give
		\[
		\psi(k+B)\leq\log k-\frac rk+\frac B{2k^2},
		\qquad
		\delta_k\geq\frac\ell{k+C}
		\geq\frac\ell k-\frac{\ell C}{k^2}.
		\]
		Thus the bracket in \eqref{eqn:6-12} is at most
		\[
		\frac{D\log k-\ell}{k}+\frac E{k^2}+\frac F{k^3},
		\]
		where $E=\ell C-Dr=3+\frac{2r-7r^2-r^3}{4},
		\ F=\frac{DB}{2}.$
		We have $75/32<E\leq49/16$ and $0\leq F\leq9/64$;
		also $E\leq3$ when $r\geq1/3$.
		
		To estimate $U_k$, write
		\[
		\log U_k=
		\int_{k+1/2}^{k+C}\psi(x)\,dx
		+\int_{k+1}^{k+C}\psi(x)\,dx.
		\]
		Since $\psi(x)\leq\log(k+C)$ on these intervals, and their
		lengths sum to $2C-3/2=2+B$, we get
		\[
		U_k\leq(k+C)^{2+B}
		\leq k^{2+B}\left(1+\frac5k+\frac8{k^2}\right),
		\qquad k\geq17.
		\]
		The second inequality follows from $C\leq2$, $2+B\leq5/2$
		and Taylor's formula.
		
		Multiplying by the envelope \eqref{eqn:6-13} gives
		\begin{equation}\label{eqn:6-31}
			M_{2k}d_k'\leq
			\frac56 k^{-1-r}\left(1+\frac5k+\frac8{k^2}\right)
			\left\{(D\log k-\ell)_++\frac Ek+\frac F{k^2}\right\}.
		\end{equation}
		
		Finally, we deal with the tail.
		For $j=0,1,2$, put $\rho=r+j$ and
		$f_j(x)=x^{-1-\rho}(D\log x-\ell)_+$.
		For $D>0$, this function vanishes for $x\leq e^{\ell/D}$,
		increases and then decreases, and satisfies
		\[
		\max f_j=\frac{D}{e(1+\rho)}e^{-(1+\rho)\ell/D},
		\qquad
		I_j:=\int_0^\infty f_j(x)\,dx
		=\frac{D}{\rho^2}e^{-\rho\ell/D}.
		\]
		By Part~1 of Lemma~\ref{lem:6-4}, we have
		\[
		\sum_{k\geq17}f_j(k)\leq I_j+\max f_j.
		\]
		For $D=0$, all these quantities vanish.
		
		The function $I_0$ increases with $r$, since
		\[
		\frac{d}{dr}\log I_0
		=-\frac{2(6r^3+15r^2-12r+1)}
		{r(r^2+6r-1)^2}>0.
		\]
		Indeed, for $P(r)=6r^3+15r^2-12r+1$,
		\[
		P'(r)=6(3r-1)(r+2),\qquad
		P(\sqrt{10}-3)<0,\qquad P(1/2)=-1/2.
		\]
		Also $\ell/D$ decreases to $28/9$.
		
		First suppose $1/3\leq r\leq1/2$. The exponential series gives
		$e^{-14/9}<7/33$, and hence
		\[
		I_0\leq I_0(1/2)=\frac94e^{-14/9}<\frac{21}{44}.
		\]
		Moreover,
		\[
		\frac{I_j}{I_0}
		=\left(\frac r{r+j}\right)^2e^{-j\ell/D}
		\leq\frac{(7/33)^{2j}}{(1+2j)^2},
		\qquad j=1,2.
		\]
		Using $e^{-1}<3/8$, $e^{-28/9}<1/22$ and
		$e^{-28/27}<3/8$, we also obtain
		\[
		\max f_j\leq\frac{243}{90112}
		\frac4{4+3j}22^{-j}.
		\]
		Consequently,
		\[
		I_0+5I_1+8I_2\leq
		I:=\frac{21}{44}\left(
		1+5\frac{49}{9801}
		+8\frac{2401}{29648025}\right),
		\]
		and
		\[
		\max f_0+5\max f_1+8\max f_2
		\leq M:=\frac{243}{90112}
		\left(1+5\frac4{7\cdot22}
		+8\frac2{5\cdot22^2}\right).
		\]
		For $j=1,2,3,4$, comparison with the integral over
		$[16,\infty)$ gives
		\[
		\sum_{k\geq17}k^{-1-r-j}
		\leq V_j:=\frac25\frac3{(3j+1)16^j}.
		\]
		The remaining error terms in \eqref{eqn:6-31} are bounded by
		\[
		E_1=3(V_1+5V_2+8V_3)
		+\frac9{64}(V_2+5V_3+8V_4).
		\]
		Thus
		\begin{equation}\label{eqn:6-32}
			\frac56(I+M+E_1)
			=\frac{725716685034431}{1555964783493120}
			<\frac{47}{100}.
		\end{equation}
		
		For $\sqrt{10}-3\leq r\leq1/3$, we instead have
		$r>4/25$, $D\leq5/18$, $\ell/D\geq6$, and
		$I_0\leq I_0(1/3)=(5/2)e^{-2}<45/128$.
		With $\eta=3/8>e^{-1}$,
		\[
		\frac{I_j}{I_0}\leq\frac{\eta^{6j}}{(1+3j)^2}.
		\]
		The corresponding bounds for the maxima and weighted integrals are
		\[
		I:=\frac{45}{128}
		\left(1+\frac{5\eta^6}{16}+\frac{8\eta^{12}}{49}\right),
		\]
		\[
		M:=\sum_{j=0}^2 w_j\frac5{18}
		\frac{\eta}{29/25+j}\eta^{6(j+1)},
		\qquad (w_0,w_1,w_2)=(1,5,8).
		\]
		Since $16^{-4/25}<2/3$, the power sums are bounded by
		\[
		V_j:=\frac23\frac{25}{16^j(25j+4)},
		\qquad j=1,2,3,4.
		\]
		Put
		\[
		E_2=\frac{49}{16}(V_1+5V_2+8V_3)
		+\frac9{64}(V_2+5V_3+8V_4).
		\]
		Then
		\begin{equation}\label{eqn:6-33}
			\frac56(I+M+E_2)
			=\frac{10265170897202285641668475}
			{25553509385718753096892416}
			<\frac{47}{100}.
		\end{equation}
		All numerical bounds above follow from exact rational comparisons:
		$e>8/3$, $e^{-28/9}<1/22$, $e^{-28/27}<3/8$,
		and $4/25<\sqrt{10}-3<1/6$.\\
		
		To end up the proof, we combine the estiamtes above. Since $d_0'<0$ and modes five through sixteen are nonpositive,
		\[
		\Omega_s\leq\sum_{k=1}^4M_{2k}d_k'
		+\sum_{k\geq17}(M_{2k}d_k')_+.
		\]
		The right side of \eqref{eqn:6-31} also bounds the positive part
		in the last sum. Combining \eqref{eqn:6-28},
		\eqref{eqn:6-29}, \eqref{eqn:6-32} and \eqref{eqn:6-33}
		gives
		\[
		\begin{split}
			\Omega_s
			&<-\frac{19}{70}-\frac{72}{625}
			-\frac{117}{2000}-\frac7{200}+\frac{47}{100}
			=-\frac{709}{70000}<-\frac{1}{100}.
		\end{split}
		\]
	\end{proof}
	
	Finally, we present the proof of Proposition~\ref{prop:6-1}.
	\begin{proof}[Proof of Proposition~\ref{prop:6-1}]
		For the first two pairs, set $W=\Theta$, while for $(m,n)=(6,1)$
		set $W=\Omega$. In both cases, $W$ is a positive multiple of
		$\Phi$ and hence of the normalized Hardy gap on the minimal branch.
		
		By Proposition~\ref{prop:6-2}, $W_\lambda>0$ and
		$\lambda'(s)<0$. Propositions~\ref{prop:6-3} and
		\ref{prop:6-4} give
		\[
		\frac{d}{ds}W(s,\lambda(s))
		=W_s(s,\lambda(s))+W_\lambda(s,\lambda(s))\lambda'(s)<0
		\qquad(0<s<s_*).
		\]
		By Proposition~\ref{prop:D-1}, the limiting value at $s=0$
		is positive. On the other hand, Proposition~\ref{prop:6-2}
		gives $W(s_*,\lambda(s_*))<0$, as well as strict instability
		for $s\geq s_*$. Thus there is exactly one zero
		$\sigma_{m,n}\in(0,s_*)$, and the signs on either side are as
		claimed.
		
		Finally, the physical Hardy gap is a positive analytic multiple
		of $W$ along the minimal branch. Its derivative at the zero
		therefore has the same negative sign as $W'$. Hence the zero
		is simple. Analyticity through $s=0$ follows from
		Proposition~\ref{prop:2-2} and the analytic continuation of
		the minimal branch.
	\end{proof}

	\appendix
	\section{An exact certificate for the negative part in $N=8$}
	\label{app:A}
	\subsection{A rational lower bound for $R_1(1)$}
	
	At $(N,s)=(8,1)$, equation~\eqref{eqn:2-24} gives
	\[
	R_1(1)=\frac{\Gamma(4)\Gamma(3/2)}
	{\Gamma(13/4)^2}
	=\frac{3\sqrt\pi}{(45\Gamma(1/4)/64)^2}
	=\frac{4096}{675\EulerBeta(1/4,1/4)}.
	\]
	
	By symmetry about $t=1/2$ and the binomial series
	\cite[Eq.~4.6.7]{DLMF}, we have
	\[
	\begin{split}
		\EulerBeta(1/4,1/4)
		&=2\int_0^{1/2}t^{-3/4}(1-t)^{-3/4}\,dt
		=2\int_0^{1/2}t^{-3/4}
		\sum_{j\geq0}\frac{(3/4)_j}{j!}t^j\,dt
		=2\,2^{-1/4}
		\sum_{j\geq0}
		\frac{(3/4)_j}{j!\,2^j(j+1/4)}.
	\end{split}
	\]
	The summands are nonnegative, so monotone convergence
	\cite[Theorem~2.14]{Folland1999} permits the exchange.
	
	For $c_j=\frac{(3/4)_j}{j!},$ we have $c_0=1,\
	\frac{c_{j+1}}{c_j}
	=\frac{j+3/4}{j+1}<1.$
	Thus $c_j\leq1$, and
	\[
	\begin{split}
		\sum_{j=11}^\infty
		\frac{c_j}{2^j(j+1/4)}
		&\leq\frac1{11+1/4}\sum_{j=11}^\infty2^{-j}
		=\frac{2^{-10}}{11+1/4}.
	\end{split}
	\]
	
	Set $q_0=\frac{8409}{10000}.$
	The exact rational comparison $q_0^4-\frac12
	=\frac{85260660961}{10^{16}}>0$ implies$2^{-1/4}<q_0$. Hence
	\begin{align*}
		\EulerBeta(1/4,1/4)
		<2q_0\left\{
		\sum_{j=0}^{10}
		\frac{(3/4)_j}{j!\,2^j(j+1/4)}
		+\frac{2^{-10}}{11+1/4}
		\right\}
		=\frac{1858151454316305333153949}
		{250545706031382528000000}
		<\frac{45056}{6075}.
	\end{align*}
	Consequently,
	\[
	R_1(1)>
	\frac{4096\cdot6075}{675\cdot45056}
	=\frac9{11}.
	\]
	
	\subsection{The rational recurrences}
	At $(N,s)=(8,1)$, Lemma~\ref{lem:2-4} gives
	\begin{equation}\label{eqn:A-1}
		\frac{R_{k+1}(1)}{R_k(1)}
		=1+\frac{24-k}{k(4k+9)^2}
		=\frac{8(k+1)(k+3)(2k+1)}
		{k(4k+9)^2}.
	\end{equation}
	
	We introduce the rational lower sequence $(r_k)$ by
	\[
	r_1=\frac9{11},\qquad
	r_{k+1}
	=r_k\frac{8(k+1)(k+3)(2k+1)}
	{k(4k+9)^2}.
	\]
	Since $R_1(1)>r_1$ and the two sequences have the same
	multiplicative recurrence, we have $R_k(1)>r_k$ for $k\ge 1$. On the other hand, define $t_k=w_k(1)=\frac{(9/4)_k^2}{k!(7/2)_k}$, and then 
	\[
	t_1=\frac{81}{56},\qquad
	t_{k+1}
	=t_k\frac{(4k+9)^2}
	{8(k+1)(2k+7)}.
	\]
	In particular, the recurrences start with
	\[
	r_2=\frac9{11}\frac{8\cdot2\cdot4\cdot3}{13^2}
	=\frac{1728}{1859},\quad t_2=\frac{81}{56}
	\frac{13^2}{8\cdot2\cdot9}
	=\frac{1521}{896}.
	\]
	
	We use the MATHEMATICA, combining the iteration from recurrence \eqref{eqn:A-1} to calculate
	$r_1<\cdots<r_{12}$. Exact rational arithmetic yields
	\begin{equation}\label{eqn:A-2}
		r_k<1\quad(1\leq k\leq11),\qquad
		r_{12}
		=\frac{1245421218828386304}
		{1245364815778312075}>1.
	\end{equation}
	For the negative part, the same rational recurrence gives
	\begin{equation}\label{eqn:A-3}
		\sum_{k=1}^{11}t_k(r_k-1)
		=-\frac{495417332211287026643}
		{899408417009371709440}
		>-\frac35.
	\end{equation}
	Moreover, from \eqref{eqn:A-1}, we deduce that $R_k(1)$ increases for $12\le k\le 24$, $R_{24}(1)=R_{25}(1)$, and then decreases. Finally, recall (2) in Lemma~\ref{lem:2-4}, we finally obtain $R_k(1)>1$ for $k\ge 12$.

	\section{Finite scalar bounds for the estimates in $N=7$}
	\label{app:B}
	
	Write $\zeta(p)=\sum_{j=1}^\infty j^{-p}$ for $p>1$.
	Terminating decimals in this appendix denote exact rational numbers. Firstly, we present some basic facts on some special constants, whose proofs are standard.
	\begin{lemma}\label{lem:B-1}
		The constants satisfy
		\[
		\frac12<\gamma<\frac{29}{50},\qquad
		\frac{157}{50}<\pi<\frac{22}{7},\qquad
		\frac{693}{1000}<\log2<\frac{347}{500}<\frac7{10},
		\]
		\[
		\log3<\frac{11}{10},\qquad
		\log5<\frac53,\qquad
		\log9<\frac94.
		\]
	\end{lemma}

	For the subsequent estimates, we need explicit bounds for the
	zeta function. For $p\geq2$, define
	\[
	Z_p=\sum_{j=1}^{7}j^{-p}
	+\frac{8^{1-p}}{p-1}
	+\frac1{2\,8^p}
	+\frac p{12\,8^{p+1}}
	-\frac{p(p+1)(p+2)}{720\,8^{p+3}}.
	\]
	Then
	\begin{equation}\label{eqn:B-1}
		Z_p<\zeta(p)<Z_p+
		\frac{p(p+1)(p+2)(p+3)(p+4)}
		{30240\,8^{p+5}},
		\qquad p\geq2.
	\end{equation}
	
	For $t=|z|<1$, the Taylor remainders in the expansions of
	$\log\Gamma(1+z)$, $\psi(1+z)$, and $\psi'(1+z)$
	through degree $14$ satisfy
	\begin{equation}\label{eqn:B-2}
		|e_0|\leq\frac{2t^{15}}{15(1-t)},\qquad
		|e_1|\leq\frac{2t^{14}}{1-t},\qquad
		|e_2|\leq\frac{2t^{13}(14-13t)}{(1-t)^2}.
	\end{equation}
	
	\begin{equation}\label{eqn:B-3}
		\begin{gathered}
			d_1'(1/2)<-\frac{39}{20},\qquad
			0<d_1''(1/2)<\frac14,\qquad R_2(0)<\frac65,\\
			d_2'(0)<-\frac{12}{5},\qquad
			d_3'(0)<-\frac{13}{5},\qquad
			d_4'(0)<-\frac{14}{5}.
		\end{gathered}
	\end{equation}
	
	\begin{lemma}\label{lem:B-2}
		The scalar bounds
		\[
		\begin{array}{c|ccc}
			x&\Gamma(x)&\psi(x)&\psi'(x)\\ \hline
			5/4&(0.906,0.907)&(-0.228,-0.227)&(1.197,1.198)\\
			7/8&(1.089,1.090)&(-0.805,-0.804)&(2.005,2.006)\\
			3/4&(1.225,1.226)&(-1.086,-1.085)&
		\end{array}
		\]
		hold, together with $0.577<\gamma<0.578$ and
		$1.772<\sqrt\pi<1.773$. They imply all starting estimates
		in \eqref{eqn:B-3}.
	\end{lemma}
	
	\begin{proof}
		\emph{Rational bounds for $\gamma$ and $\zeta(p)$.}
		For the arithmetic below, \cite[Eq.~5.2.3]{DLMF} gives
		\[
		0.5772156649015328<\gamma<0.5772156649015329.
		\]
		Set $N_0=8$. For integers $p\geq2$, put
		\[
		Z_p=\sum_{j=1}^{N_0-1}j^{-p}
		+\frac{N_0^{1-p}}{p-1}
		+\frac1{2N_0^p}
		+\frac p{12N_0^{p+1}}
		-\frac{p(p+1)(p+2)}{720N_0^{p+3}}.
		\]
		The corresponding zeta bounds are \eqref{eqn:B-1}.
		Indeed, subtract $\sum_{j=1}^{N_0-1}j^{-p}$ from
		$\zeta(p)$. For the remaining Hurwitz zeta function,
		\cite[Eq.~(1.3) and Theorem~1.3]{Nemes2017} applies with
		truncation index $3$, $N_0=8>0$ and $p\geq2>1-2\cdot3$,
		$p\ne1$. Its signed remainder gives
		\[
		\zeta(p)-Z_p
		=\theta_p\frac{B_6}{6!}\frac{(p)_5}{N_0^{p+5}}
		=\theta_p\frac{(p)_5}{30240N_0^{p+5}},
		\qquad 0<\theta_p<1.
		\]
		
		\smallskip\noindent\emph{Gamma and digamma values at the three arguments.}
		At $z=1/4,-1/8,-1/4$, the convergent Taylor series
		\cite[Eqs.~5.7.3-5.7.4]{DLMF} and their derivatives give
		\begin{align*}
			\log\Gamma(1+z)
			&=-\gamma z+\sum_{n=2}^{14}
			\frac{(-1)^n\zeta(n)z^n}{n}+e_0,\\
			\psi(1+z)
			&=-\gamma+\sum_{n=2}^{14}
			(-1)^n\zeta(n)z^{n-1}+e_1,\\
			\psi'(1+z)
			&=\sum_{n=2}^{14}
			(-1)^n(n-1)\zeta(n)z^{n-2}+e_2.
		\end{align*}
		For $t=|z|$, the elementary inequality $\zeta(n)<2$
		bounds the remainders by \eqref{eqn:B-2}. For example,
		\[
		2\sum_{n=15}^\infty(n-1)t^{n-2}
		=2t^{13}\left\{\frac{14}{1-t}
		+\frac{t}{(1-t)^2}\right\}.
		\]
		
		For each coefficient $c$ of $\zeta(n)$, use
		\[
		\min(cZ_n,cZ_n^+)\leq c\zeta(n)\leq\max(cZ_n,cZ_n^+),
		\qquad
		Z_n^+=Z_n+\frac{(n)_5}{30240\,8^{n+5}}.
		\]
		This also handles negative coefficients by reversing the endpoints.
		
		For $[L,U]$ enclosing $\log\Gamma(x)$, put
		$P(w)=\sum_{j=0}^{14}w^j/j!$. Here
		$-1/2<L\leq U<1/2$, so the exponential tail gives
		\[
		|e^w-P(w)|
		\leq\frac{|w|^{15}}{15!(1-|w|/16)}
		\leq\frac{2|w|^{15}}{15!},
		\qquad L\leq w\leq U.
		\]
		Consequently,
		\[
		P(L)-\frac{2|L|^{15}}{15!}
		\leq\Gamma(x)\leq
		P(U)+\frac{2|U|^{15}}{15!}.
		\]
		
		Using \eqref{eqn:B-1}-\eqref{eqn:B-2} and rational
		interval arithmetic gives the following outward bounds:
		\[
		\begin{array}{c|ccc}
			x&\Gamma(x)&\psi(x)&\psi'(x)\\ \hline
			5/4&(0.90640247,0.90640249)
			&(-0.227454,-0.227453)&(1.197328,1.197330)\\
			7/8&(1.08965235,1.08965236)
			&(-0.804018,-0.804017)&(2.005740,2.005742)\\
			3/4&(1.22541669,1.22541671)
			&(-1.085862,-1.085860)&
		\end{array}
		\]
		
		The bounds for $\sqrt\pi$ follow directly from
		Lemma~\ref{lem:B-1}, since
		\[
		(1.772)^2<\frac{157}{50}<\pi
		<\frac{22}{7}<(1.773)^2.
		\]
		
		\smallskip\noindent\emph{Starting values for the coefficient inequalities.}
		At $s=1/2$, put $X=5/4$, $Y=23/8$. The gamma and digamma
		recurrences give
		\[
		\Gamma(Y)=\frac{105}{64}\Gamma(7/8),\qquad
		\psi(Y)=\psi(7/8)+\frac87+\frac8{15},
		\]
		\[
		\psi'(Y)=\psi'(7/8)-\frac{64}{49}-\frac{64}{225}.
		\]
		Set
		\[
		T_1=\frac{15}{4}\Gamma(X),\qquad
		U_1=\frac{2\Gamma(Y)^2}{\sqrt\pi}.
		\]
		Then, using \eqref{eqn:6-12},
		\[
		d_1'=\frac{T_1\psi(X)-U_1\psi(Y)}2,
		\]
		and
		\[
		d_1''=
		\frac{T_1\{\psi(X)^2+\psi'(X)\}
			-U_1\{\psi(Y)^2+\psi'(Y)/2\}}4.
		\]
		
		For the first derivative, lower bounds for $T_1$, $U_1$
		and $\psi(Y)$ are respectively
		\[
		T_-=\frac{15}{4}(0.906),\qquad
		U_-=\frac{2[(105/64)(1.089)]^2}{1.773},
		\qquad
		v_-=\frac87+\frac8{15}-0.805>0.
		\]
		Since $\psi(X)<-0.227$, we obtain
		\[
		d_1'(1/2)
		<-\frac{0.227T_-+U_-v_-}{2}
		<-1.954<-\frac{39}{20}.
		\]
		Substitution of the same intervals in the second derivative gives
		\[
		0.186<d_1''(1/2)<0.194<\frac14.
		\]
		
		At $s=0$, write $H_j=\sum_{i=1}^j1/i$ and use
		\[
		\Gamma(k+7/4)=\Gamma(3/4)
		\prod_{j=0}^k(3/4+j),
		\]
		\[
		\psi(k+7/4)=\psi(3/4)
		+\sum_{j=0}^k(3/4+j)^{-1},
		\]
		\[
		\Gamma(k+1/2)=\sqrt\pi
		\prod_{j=0}^{k-1}(j+1/2),
		\qquad
		\psi(k)=H_{k-1}-\gamma.
		\]
		For example, at $k=2$, \eqref{eqn:6-11} gives
		\[
		T_2=\frac{35}{4},\qquad
		U_2=\frac{[(231/64)\Gamma(3/4)]^2}{3\sqrt\pi/2}.
		\]
		Here $\psi(2)=1-\gamma$ and
		\[
		\psi(15/4)=\psi(3/4)+\frac43+\frac47+\frac4{11},
		\]
		so
		\[
		2d_2'(0)=T_2(1-\gamma)-U_2\psi(15/4).
		\]
		Using the same recurrences at $k=3,4$ and the outward
		bounds above gives
		\[
		\begin{gathered}
			d_2'(0)<-2.495<-\frac{12}{5},\qquad
			d_3'(0)<-2.717<-\frac{13}{5},\\
			d_4'(0)<-2.884<-\frac{14}{5},\qquad
			R_2(0)<1.191<\frac65.
		\end{gathered}
		\]
		Every operation uses rational endpoints and the stated bounds
		for the remainders. This proves \eqref{eqn:B-3}.
	\end{proof}

	\section{The positive limit for $\Delta(0)$}\label{app:D}
	Recall that \cite{DDW} numbercally showed the positivity for $\Delta(0)$, while we present an analytic proof here.
	
	The limiting aperture
	$\alpha(0)=\lim_{s\downarrow0}\alpha_{m,n}(s)$ is characterized by
	\begin{equation}\label{eqn:D-1}
		\int_0^{\alpha(0)}
		\frac{t^{n-1}}{(1+t^2)^{7/2}}\,dt
		=\frac12\int_0^\infty
		\frac{t^{n-1}}{(1+t^2)^{7/2}}\,dt.
	\end{equation}
	With $z=\alpha(0)/\sqrt{1+\alpha(0)^2}$, the three median
	equations are
	\begin{equation}\label{eqn:D-2}
		\begin{array}{ll}
			5z^3-3z^5=1,&(m,n)=(4,3),\\
			1+\alpha(0)^2=2^{2/5},&(m,n)=(5,2),\\
			15z-10z^3+3z^5=4,&(m,n)=(6,1).
		\end{array}
	\end{equation}
	
	\begin{proposition}\label{prop:D-1}
		For each of the three pairs, the limiting minimal cone satisfies
		$\Delta(0)>0$.
	\end{proposition}
	
	\begin{proof}
		We evaluate all quantities in this proof at $s=0$. Write
		$a=1-b$, $b=\lambda$, and set
		\[
		X=\mathcal I_{m,n}[(1-Z)^{-2}]
		=\sum_{k=0}^\infty(2k+1)M_{2k}.
		\]
		Indeed, the endpoint density estimate gives
		$f_Z(z)=O((1-z)^{3/2})$ as $z\uparrow1$.
		Thus $(1-z)^{-2}f_Z(z)=O((1-z)^{-1/2})$ is integrable.
		By evenness,
		\[
		\frac12\big[(1-z)^{-2}+(1+z)^{-2}\big]
		=\sum_{k\geq0}(2k+1)z^{2k},
		\qquad |z|<1.
		\]
		Monotone convergence therefore gives the series for $X$.
		
		At $s=0$, we have $A=5/2$, $B=0$, $C=7/4$.
		Set
		\[
		c_0=\frac{\Gamma(7/4)^2}{2\Gamma(7/2)},
		\qquad
		c_k=c_0a_k
		=\frac{\Gamma(7/4)^2}{2\Gamma(7/2)}
		\frac{(7/4)_k^2}{k!(1/2)_k}.
		\]
		By \eqref{eqn:2-26},
		\[
		\Delta(0)=-c_0+
		\sum_{k\geq1}c_kM_{2k}(R_k-1).
		\]
		
		Legendre's duplication formula
		\cite[Eq.~5.5.5]{DLMF}, applied at positive arguments, gives
		\[
		c_kR_k=\frac4{15}
		(k+\tfrac12)(k+\tfrac32),
		\qquad k\geq1.
		\]
		On the other hand, strict log-convexity of $\Gamma$ gives
		\[
		\Gamma(k+7/4)^2
		<\Gamma(k+3/2)\Gamma(k+2).
		\]
		Consequently,
		\[
		c_k<\frac4{15}(k+\tfrac12)(k+1),
		\qquad k\geq1.
		\]
		The same argument at $k=0$ gives $c_0<2/15$. Therefore
		\[
		c_k(R_k-1)>\frac{2k+1}{15},\qquad k\geq1.
		\]
		The zeroth term contributes $-c_0$, while the positive-index
		terms give
		\[
		\begin{split}
			\Delta(0)
			&>-\frac2{15}
			+\sum_{k\geq1}\frac{2k+1}{15}M_{2k}
			=\frac{X-3}{15}.
		\end{split}
		\]
		It remains to bound $X$ at the three limiting apertures.
		
		\smallskip\noindent\emph{The pair $(4,3)$.}
		For $t>1$, put $u=\cos\theta$ and then $v=\tan(\theta/2)$.
		This gives
		\[
		\begin{split}
			J(t)&=\frac1\pi\int_0^\pi
			\frac{d\theta}{t-\cos\theta}
			=\frac2\pi\int_0^\infty
			\frac{dv}{(t-1)+(t+1)v^2}
			=\frac1{\sqrt{t^2-1}}.
		\end{split}
		\]
		Since
		\[
		\frac{1-u^2}{t-u}
		=t+u+\frac{1-t^2}{t-u},
		\]
		the semicircle integral is
		\[
		g_4(t):=\mathcal I_4[(t-u)^{-1}]
		=2[t+(1-t^2)J(t)]
		=2(t-\sqrt{t^2-1}),
		\]
		with $g_4(1)=2$ by monotone convergence.
		
		Integrating first against $w_3(v)=1/2$ and taking partial
		fractions gives, with $z=\sqrt b$,
		\[
		\begin{split}
			X&=\mathcal I_4\left[
			\frac1{(1-au)^2-b^2}\right]
			=\frac{g_4(1)-g_4((1+b)/a)}{2ab}
			=\frac{2}{z(1-z)(1+z)^2}.
		\end{split}
		\]
		With $y=z^2$ and $z\leq(1+z^2)/2$,
		\[
		\begin{split}
			z(1-z)(1+z)^2
			&=(z+z^2)(1-z^2)
			\leq\frac{(1+3y)(1-y)}2
			=\frac23-\frac32(y-\tfrac13)^2
			\leq\frac23.
		\end{split}
		\]
		Hence $X\geq3$. It follows that
		$\Delta(0)>(X-3)/15\geq0$, and therefore
		$\Delta(0)>0$.
		
		\smallskip\noindent\emph{The pair $(5,2)$.}
		For the arcsine factor $w_2$, the preceding integral gives
		\[
		\mathcal I_2[(c-bv)^{-1}]
		=\frac1{\sqrt{c^2-b^2}},
		\qquad c>b>0.
		\]
		Differentiating in $c$ gives
		\[
		\mathcal I_2[(c-bv)^{-2}]
		=\frac{c}{(c^2-b^2)^{3/2}}.
		\]
		With
		\[
		F(u)=\{(1-au)^2-b^2\}^{-1/2},
		\qquad w_5(u)=\frac34(1-u^2),
		\]
		we obtain
		\[
		\begin{split}
			X&=\frac34\int_{-1}^1
			\frac{(1-u^2)(1-au)}
			{\{(1-au)^2-b^2\}^{3/2}}\,du
			=\frac3{4a}\int_{-1}^1(1-u^2)F'(u)\,du.
		\end{split}
		\]
		The boundary term vanishes at $u=-1$ and is
		$O((1-u)^{1/2})$ at $u=1$. Integration by parts therefore gives
		\[
		X=\frac3{2a}\int_{-1}^1uF(u)\,du.
		\]
		The change of variables $w=1-au$ yields
		\[
		\int_{-1}^1uF(u)\,du
		=\frac1{a^2}
		\left[
		\operatorname{arcosh}\frac wb-\sqrt{w^2-b^2}
		\right]_{w=b}^{w=2-b}.
		\]
		Since $\sqrt{(2-b)^2-b^2}=2\sqrt a$, writing $r=\sqrt a$
		gives
		\[
		X=\frac3{2a^3}
		\left(\operatorname{arcosh}\frac{2-b}{b}-2\sqrt a\right)
		=\frac{3(\operatorname{arctanh}r-r)}{r^6}.
		\]
		The limiting-aperture equation gives $r=2^{-1/5}$.
		The integer inequalities $3^5<2^8$ and $2^{14}<7^5$
		give
		\[
		r^2>\frac34,\qquad r<\frac78.
		\]
		
		For the integral that remains after taking out the first
		two terms of the geometric series, Cauchy-Schwarz gives
		\[
		\left(\int_0^1t^6\,dt\right)^2
		\leq
		\left(\int_0^1\frac{t^6}{1-r^2t^2}\,dt\right)
		\left(\int_0^1t^6(1-r^2t^2)\,dt\right).
		\]
		The two elementary integrals are $1/7$ and $1/7-r^2/9$.
		Thus
		\[
		\int_0^1\frac{t^6}{1-r^2t^2}\,dt
		\geq\frac1{7(1-7r^2/9)}.
		\]
		Consequently,
		\[
		\begin{split}
			\frac{\operatorname{arctanh}r-r}{r^3}
			&=\frac13+\frac{r^2}{5}
			+r^4\int_0^1\frac{t^6}{1-r^2t^2}\,dt
			>\frac13+\frac3{20}+\frac{27}{140}
			=\frac{71}{105}>\frac{343}{512}>r^3.
		\end{split}
		\]
		Since $71\cdot512-343\cdot105=337$, the formula for $X$ gives
		\[
		\begin{split}
			X-3
			&=\frac3{r^3}
			\left\{\frac{\operatorname{arctanh}r-r}{r^3}-r^3\right\}>\frac{3\cdot512}{343}
			\left(\frac{71}{105}-\frac{343}{512}\right)
			=\frac{337}{12005}.
		\end{split}
		\]
		Hence
		\[
		\Delta(0)>\frac{X-3}{15}>
		\frac{337}{180075}.
		\]
		
		\smallskip\noindent\emph{The pair $(6,1)$.}
		The second angular integral is the half-sum over $v=-1,1$.
		The Cauchy integral in the first variable is
		\[
		g_6(t)=\mathcal I_6[(t-u)^{-1}]
		=\frac43\{3t-2t^3+2(t^2-1)^{3/2}\},
		\qquad t\geq1.
		\]
		Indeed, $w_6(u)=4(1-u^2)w_4(u)/3$, and
		\[
		\frac{1-u^2}{t-u}
		=t+u+\frac{1-t^2}{t-u}.
		\]
		Since $\mathcal I_4[u]=0$, this gives
		\[
		g_6(t)=\frac43[t+(1-t^2)g_4(t)].
		\]
		Now $-g_6'(t)=\mathcal I_6[(t-u)^{-2}]$.
		The two values $v=1,-1$ correspond to
		$t=1,(1+b)/a$ in this formula. Differentiation is valid
		also at $t=1$ because $w_6(u)/(1-u)^2$ is integrable.
		For $z=\sqrt b$ the result is
		\[
		X=-\frac{g_6'(1)+g_6'((1+b)/a)}{2a^2}
		=\frac{4(1+z^2)}{(1-z)^2(1+z)^4}.
		\]
		
		The residual $15z-10z^3+3z^5-4$ of the last equation
		in \eqref{eqn:D-2} equals $-413/1024$ at $z=1/4$.
		Since its derivative is $15(1-z^2)^2>0$, its root satisfies
		$z>1/4$. The logarithmic derivative of
		$(1-z)^2(1+z)^4$ is
		\[
		-\frac2{1-z}+\frac4{1+z}
		=\frac{2(1-3z)}{1-z^2}.
		\]
		Its maximum on $[0,1]$ is therefore $\frac{4}{9}\left(\frac43\right)^4
		=\frac{1024}{729},$
		attained at $z=1/3$. Hence
		\[
		X>\frac{4(1+1/16)}{1024/729}
		=\frac{12393}{4096}
		=3+\frac{105}{4096}.
		\]
		It follows that
		\[
		\Delta(0)>\frac{X-3}{15}>\frac7{4096}.
		\]
		
		In all three cases, the estimates are for the normalized gap.
		On the minimal branch, the normalized gap agrees with
		$\Delta(0)$ by \eqref{eqn:2-9}. This completes the proof.
	\end{proof}
	
	\section*{Acknowledgments}
	C. Gui  and M. Zhao  were supported by the National Natural Science Foundation of China  Key Project (Grant No. 12531010).  C. Gui was also supported by  University of Macau research grants CPG2024-00016-FST, CPG2025-00032-FST,  CPG2026-00027-FST, MYRG-GRG2026-00139-FSC,  UMDF Professorial Fellowship of Mathematics, Macao SAR FDCT 0003/2023/RIA1 and Macao SAR FDCT 0024/2023/RIB1.  J. Wei is partially supported by GRF grant of HK RGC entitled "On critical and supercritical Fujita equations".   M. Zhao was also supported by the Sichuan Province Science and Technology Program (Grant No. 2025ZYD0157).
	
	\medspace
	
	\noindent\textbf{Declaration of generative AI and AI-assisted technologies.}
	The authors used ChatGPT (OpenAI) for numerical experiments,
	assistance in developing the sign for the analytic quantity $\Theta$, the monotonicity argument for its derivative, and precise
	estimates of terms in the spherical moment expansion. AI was also
	used in preparing the initial manuscript. The authors devised the
	proof strategy, critically revised and verified the mathematical
	arguments, and take full responsibility for the final manuscript.

	\enlargethispage{\baselineskip}
\end{document}